\documentclass[reqno,11pt]{amsart}
\pdfoutput=1

\usepackage[utf8]{inputenc}
\usepackage[italian,english]{babel}
\usepackage{amsfonts}
\usepackage{amssymb}
\usepackage{tikz}
\usepackage{svg}
\usepackage[right=3cm,bottom=2.5cm,footskip=30pt]{geometry}
\usepackage[autostyle]{csquotes}
\usepackage{color}
\usepackage{mathrsfs}
\usepackage{mathtools}
\usepackage{enumitem}
\usepackage{mathrsfs}
\usepackage{nicefrac}
\usepackage{multirow}
\usepackage{yfonts}

\usepackage{resmes} % simbolo per misure ristrette 

\usetikzlibrary{svg.path,arrows,calc,decorations.pathreplacing}
\tikzset{>=latex'}

\usepackage{todo}

\usepackage[toc]{appendix}
\usepackage{etoolbox}
\cslet{blx@noerroretextools}\empty
\usepackage[maxbibnames=9,giveninits=true,style=ext-alphabetic,backend=biber]{biblatex}
\usepackage{bibsettings}
\usepackage[colorlinks, citecolor=citegreen, linkcolor=refred,urlcolor=blue, unicode,psdextra,hypertexnames=false]{hyperref}
\usepackage{cleveref}
\crefname{enumi}{}{}
\crefname{enumii}{}{}
\expandafter\def\csname ver@etex.sty\endcsname{3000/12/31}

\usepackage{headings}
\usepackage{accents}
\usepackage{autonum}
\usepackage{gasymbols}
\usepackage{tcolorbox}

\usepackage[dvipsnames]{xcolor} % colori extra

\definecolor{citegreen}{rgb}{0,0.3,0}
\definecolor{refred}{rgb}{0.5,0,0}
\usepackage[equation=section]{theorems}

\author[M.~Fogagnolo]{Mattia Fogagnolo\orcid{0000-0002-5933-1344}}
\address{M.~Fogagnolo, Dipartimento di Matematica, Universit\`a di Padova, via Trieste 63, Padova, Italy}
\email{mattia.fogagnolo@unipd.it }

\author[G.~Gatti]{Giorgio Gatti\orcid{0009-0006-9006-3575}}
\address{G.~Gatti, Dipartimento di Matematica, Universit\`a di Padova, via Trieste 63, Padova, Italy}
\email{giorgio.gatti@math.unipd.it}

\author[A.~Pluda]{Alessandra Pluda\orcid{0000-0003-4714-4119}}
\address{A.~Pluda, Dipartimento di Matematica, Universit\`a di Pisa,
Largo Pontecorvo 5, Pisa, Italy}
\email{alessandra.pluda@unipi.it}

\title[Scalar curvature, IMCF for continuous metrics and applications]{Scalar curvature, Inverse Mean Curvature Flow for continuous metrics and applications}

\begin{document}

{
\begin{abstract}
We introduce a notion of scalar curvature lower bounds for $\CS^0$ three-dimensional metrics based on the Inverse Mean Curvature Flow (IMCF), and show that it is stable under local uniform convergence. We prove that continuous metrics with nonnegative scalar curvature in this sense satisfy an isoperimetric Penrose inequality. A by-product of the arguments also yields a lower semicontinuity result for the Willmore functional along smooth metrics that converge uniformly. As a foundational step toward these results, we extend the theory of weak IMCF to $\CS^0$ metrics, in particular providing a general  existence and uniqueness theorem for proper weak solutions in this setting. Part of the content of this paper was illustrated in our previous note \cite{fgp_nota}.
\end{abstract}  
\maketitle


\smallskip

\noindent \underline{\smash{Keywords}}: scalar curvature, nonsmooth metric, inverse mean curvature flow, Riemannian Penrose inequality, Willmore functional}

\section{Introduction}
In the last decades, a great amount of effort has been devoted to developing successful theories of metric spaces with suitable notions of curvature lower bounds. Sectional curvature lower bounds are encoded by the validity of Toponogov triangle comparison inequality: metric spaces fulfilling such inequality are known as Alexandrov spaces \cite{Alexandrov1957, burago-gromov-perelman}.  Ricci curvature lower bounds can instead be understood through transport inequalities \cite{lott-villani, sturm1, sturm2}, heat kernel estimates, and Bochner-type inequalities \cite{ambrosio-gigli-savare-duke, ambrosio-gigli-savare-ann-prob.}. These descriptions are now well known to be equivalent at a very general level (see also \cite{erbar-kuwada-sturm}), and provided the basis for the rich theory of CD and RCD metric measure spaces. 
The success and geometric relevance of such theories can be ascribed, fundamentally, to precompactness \cite{gromov-librooriginale} and stability properties of families of manifolds fulfilling such curvature bounds. Indeed, a sequence of manifolds with a uniform lower bound on the Ricci curvature subconverges in the Gromov-Hausdorff topology to a length space, that is endowed with the synthetic version of the same Ricci curvature lower bound, and similarly for sectional curvature.

\smallskip

For the time being, a comparably solid ground for a theory of scalar curvature bounds is not available, and in many aspects cannot even be hoped for:  sequences of metrics on the same manifold, sharing the same scalar curvature lower bound and with uniformly converging distances may display a limit distance induced by a metric that does not respect such scalar curvature bound \cites[Theorems 1.1, 1.2]{topping_theman}[Theorem 1.6]{kazaras_xu_scalar_lower_bounds}. 
On the other hand, when Riemannian metrics $\CS^0$ converge, Gromov surprisingly showed that scalar curvature bounds are inherited by the limit \cite{gromov-billiards} (see also \cite{chaoli-polyhedron} for major improvements over related techniques and problems). A Ricci flow proof of this theorem has subsequently been obtained \cite{bamler}, and a related Ricci flow notion of scalar curvature bounds for continuous metrics has been introduced and crucially shown to be stable for $\CS^0$-limits \cite{Paula1}. 
Roughly speaking, a continuous metric has a lower bound $k$ on the scalar curvature if there exists a local Ricci flow issuing with scalar curvature suitably controlled from below in terms of $k$.
We refer to a similar approach as intrinsic, as it involves evolving the ambient metric. 

\smallskip

The main aim of this paper is to put forth a novel, extrinsic approach to scalar curvature bounds for $\CS^0$-metrics on a smooth $3$-dimensional manifold $M$ based on the weak Inverse Mean Curvature Flow (IMCF) of a suitable class of initial sets $\Omega \subset M$.  
Such flow, introduced by Huisken and Ilmanen \cite{huisken_inversemeancurvatureflow_2001}, is given by the level set of a function $u$ satisfying (in a suitably weak sense that we are discussing below) the elliptic equation
\begin{align}
\label{eq:IMCF}
    \div\left( \dfrac{\nabla u}{\abs{\nabla u}}\right) = \abs{\nabla u }\quad
\end{align}
 {on $ M \smallsetminus \overline{\Omega} $,} together with the boundary conditions
\begin{equation}
\label{formula:IMCF bdry conditions}
        \begin{cases}
         u&=&0& \text{on $\partial \Omega$,}\\
         u&\to& +\infty &\text{as $d(x,\Omega)\to+\infty$}.
        \end{cases}
\end{equation}
A crucial relation  with scalar curvature bounds is unveiled \cite{geroch_energyextraction_1973, huisken_inversemeancurvatureflow_2001} by the derivative in time $t$ of the Hawking mass
\begin{equation}\label{eq:Hawking-mass}
    \ma_H(\Sigma_t) =\sqrt{\frac{\abs{\Sigma_t}}{16\pi}}\left(1-\frac{1}{16\pi}\int_{\Sigma_t}\H^2\dif\sigma\right)
\end{equation} 
along the flow $\Sigma_t =  \partial\{u \leq t\}$. In fact, when the $\Sigma_t$'s are connected, its derivative is bounded below, up to renormalization, by $|\Sigma_t|^{1/2}\int_{\Sigma_t} \mathrm{R}$, so lower bounds on the scalar curvature directly reflect on monotonicity properties of the Hawking mass along the IMCF.

As we show in \Cref{theorem: equivalence between R>0 and monotonicity},
such monotonicity properties of the Hawking mass, in fact, characterize scalar curvature bounds and can crucially be given sense in a purely $\CS^0$-metric, under any assumption ensuring that a suitable weak IMCF with connected level sets exist. In particular, we can give the following definition. 

\begin{definition}
\label{definition: scalar curvature lower bounds}
Let $M$ be a smooth, noncompact, oriented  $3$-manifold  with $H_2(M, \mathbb{Z}) = \{0\}$, and let $g$ be a complete $\CS^0$-Riemannian metric on $M$. Assume that \((M,g)\) 
satisfies a Euclidean isoperimetric inequality and let \(f \in \CS^0(M)\). We say that $(M, g)$ has \emph{scalar curvature bounded below by \(f\) in the sense of IMCF} if, for any bounded open set $\Omega \subset M$ with \(\Omega = \Omega^1\), connected boundary and continuous variational mean curvature $\varphi$, the solution $u$ to the IMCF of $\Omega$ is in $W^{1, 3}_{\mathrm{loc}}(M) \cap L^{\infty}_{\loc}(M)$ and for all \(t \geq 0\) it holds
\begin{equation}
\label{formula: scalar curvature lower bounds}
    32\pi\left(e^{t/2} -1\right) 
    - 
    \int_{\lbrace u< t\rbrace} e^{\frac{u}2} \abs{\nabla u}^3 d\mu
    -
    \int_0^t\int_{\lbrace u < s\rbrace} f e^{\frac{u}{2}}\abs{\nabla u}d\mu ds
    \geq 
    t\left(16\pi -\int_{\partial \Omega} \varphi^2d\sigma \right).
\end{equation}
\end{definition}
A set $E$ has variational mean curvature $\varphi$ (see \cite{massari74,,barozzi-gonzalez-tamanini,gonzales-massari-tamanini93,barozzi94}) if, roughly speaking, it minimizes 
\[
\mathrm{P}(E) - \int_E \varphi \, d\mu;
\]
if $\varphi \in \CS^0(M)$, we say that \(E\) has continuous variational mean curvature. It is the very same concept of Gromov's $\mu$-bubbles \cite{gromov96,gromov4lectures,ChodoshLi24}. We refer the reader to \Cref{subsection:mean curvatures} for the properties of variational mean curvature that we are exploiting. 
The assumption of a Euclidean isoperimetric inequality,
namely $\mathrm{P}(E) \geq c |E| ^{\frac{n-1}{n}}$ for any bounded $E \subset M$, guarantees the existence of a weak IMCF in the $\CS^0$-setting. It is part of \Cref{theorem: existence theorem}, discussed below. The topological assumption $H_2(M, \mathbb{Z}) = \{0\}$ is instead due to ensuring, in the smooth setting, the connectedness of the boundaries of $E_t$, which is important in the aforementioned consistency theorem. Our first main result concerns the stability of such IMCF-related notion of scalar curvature bound.
\begin{theorem}
    \label{theorem: stability of scalar curvature lower bounds}
    Let $M$ be a smooth, noncompact, oriented  $3$-manifold  with $H_2(M, \mathbb{Z}) = \{0\}$, and let \(g_k\) be a sequence of continuous Riemannian metrics on \(M\) with scalar curvature bounded below by continuous functions \(f_k \in \CS^0(M)\), in the sense of \Cref{definition: scalar curvature lower bounds}. Suppose that \(g_k \to g\) locally uniformly on \(M\), that the Riemannian manifolds \((M,g_k)\) satisfy a uniform Euclidean isoperimetric inequality, and that there exists a function \(f \in \CS^0(M)\) such that  
    \begin{align}
        (f_k-f)^- \xrightarrow[k \to \infty]{} 0 \quad \text{in }L^{3/2}_{\loc}(M).
    \end{align}
    Then, \(g\) has scalar curvature bounded below by \(f\) in the sense of \Cref{definition: scalar curvature lower bounds}.
\end{theorem}
Observe that, when $g$ and $g_k$ are smooth metrics, the above theorem recovers (a special case of) the original stability result of Gromov-Bamler \cite{gromov-billiards, bamler} in dimension $3$.
On the other hand, the global isoperimetric and topological assumptions we add are due to the global character of the IMCF. We are confident that, considering local IMCF cores issuing from a point, as in \cites[Definition 2.6.1]{Kai_thesis}[Section 4]{benatti-mari-rigoli-setti-xu}[Section 3]{antonelli_fogagnolo_nardulli_pozzetta_positivemass}, one can fully 
drop such global assumptions. The already substantial bulk of the article led us to postpone the localization issue. 
The scalar curvature lower bounds are assumed to converge in $L^{3/2}$ only, not necessarily uniformly: this improvement over Gromov-Bamler's assumptions was already observed in \cite{huang-lee23}, with the very same $3/2$ threshold, through a completely different Ricci flow argument. The sharpness of such a threshold then becomes a particularly interesting question.
We think that a main reason for interest in the above result consists in its purely $\CS^0$-nature: no smooth approximations are involved. In particular, it yields a stable notion of scalar curvature bounds in dimension $3$, based on an extrinsic curvature flow. It should be compared with \cite[Theorem 1.7]{Paula1}, which can be interpreted as an analogous result for intrinsic approaches to scalar curvature bounds. 
Nonsmooth notions of scalar curvature are introduced also in \cite{finster-scalar1,finster-scalar2}; we have not compared with these yet.

\smallskip

When a $\CS^0$-metric happens to be also Sobolev, the natural distributional notion of scalar curvature bounds has been first put forth by Geroch and Traschen \cite{geroch_traschen_rough}. Since then, such notion has been widely studied, and observed to support an expected positive mass Theorem, see \cite{lee_lefloch}. Our stability theorem implies that asymptotically flat $3D$ metrics with \emph{distributional scalar curvature lower bound given by $f$ have scalar curvature bounded from below by $f$ in the IMCF sense}. In fact, if $g \in \CS^0 \cap W^{1,3}(M)$ and asymptotically flat, with distributional scalar curvature bounded from below by $f \in \CS^0(M)$ (see \cite[Section 2.3]{hafemann_positive_mass_1} for details) then \cite[Section 3.1]{graf_hafemann_positive_mass_2}, in particular Lemma 3.2 and Proposition 3.3 there, implies that there exists a sequence of smooth metrics $g_k$ satisfying the assumption of \Cref{theorem: stability of scalar curvature lower bounds}. In particular, the limit $g$ has scalar curvature bounded from below in the IMCF-sense.

\smallskip

Ours is not the only extrinsic flow approach to $\CS^0$-scalar curvature stability: very recently, Mazurowski and Yao \cite{strs01, strs02} vastly improved over Gromov's original statement exploiting a new averaged version of the Hawking-type monotonicity for the Green's function put forth by Agostiniani-Mazzieri-Oronzio \cite{amo}.
The Green's function approach has undoubted technical advantages over the IMCF's approach, such as a much easier regularity theory, which builds on linearity and ellipticity, and a straightforward localized version. On the other hand, our IMCF interpretation of scalar curvature bounds, leads us to a couple of purely geometric $\CS^0$ by-products of our theory, that fully rests on the explicit connection with the Hawking mass.

\bigskip
 
The IMCF and the Hawking mass play key roles in Huisken-Ilmanen's proof of the Riemannian Penrose inequality.  In the smooth setting, the three dimensional version of such inequality \cite{bray_penrose_2001, huisken_inversemeancurvatureflow_2001} holds for smooth three dimensional metrics with nonnegative scalar curvature, that approaches the Euclidean flat metric at infinity sufficiently fast, and endowed with a minimal, outward minimizing boundary.
It reads
\begin{equation}\label{eq:RPI}
   \ma_{\ADM}\geq \sqrt{\frac{\abs{\partial M}}{16 \pi }},
\end{equation}
where  the $\ADM$ mass introduced by Arnowitt--Deser--Misner \cite{arnowitt_coordinateinvarianceenergyexpressions_1961} is defined as
\begin{equation}
\label{eq:adm}
    \ma_{\ADM} =  \lim_{r \to +\infty} \frac{1}{16\pi}\int_{\set{\abs{x}=r}} (\partial_i g_{ji} - \partial_{j} g_{ii}) \frac{x^j}{\abs{x}} \dif \sigma.
\end{equation}
In the purely $\CS^0$-setting, a replacement for the above quantity has been proposed by Huisken \cite{huisken_isoperimetricconceptmassgeneral_2009}. He defines the \emph{isoperimetric mass} of $(M, g)$ as
    \begin{equation}
    \label{eq:isopmass}
        m_{\mathrm{iso}} = \sup_{\{\Omega_j\}_{j \in \mathbb{N}}} \limsup_{j \to +\infty}\frac{2}{\Per(\Omega_j)} \left( |\Omega_j| - \frac{\Per(\Omega_j)^{3/2}}{6\sqrt{\pi}} \right),
    \end{equation}
    with the supremum taken over all exhaustions $\{\Omega_j\}_{j \in \mathbb{N}}$ of $M$ by bounded sets of finite perimeter. In the smooth asymptotically flat setting with nonnegative scalar curvature and outward minimizing boundary, 
\cref{eq:adm} and \cref{eq:isopmass} agree \cite{jauregui_lee_mass_lsc, benatti-fogagnolo-mazzieri}.
We show that $\CS^0$-metrics with nonnegative scalar curvature in the sense of IMCF, with an outward minimizing boundary of variational mean curvature vanishing on it, satisfy an isoperimetric Penrose inequality.
\begin{theorem}
    \label{theorem: isopenrose inequality}
    Let $(M,g)$ be an oriented $3$-dimensional continuous Riemannian manifold with $H_2(M, \mathbb{Z}) = \{0\}$ that satisfies a Euclidean isoperimetric inequality and has nonnegative scalar curvature in the sense of \Cref{definition: scalar curvature lower bounds}. Suppose further that there exists a bounded, strictly outward-minimizing open set $\Omega \subset M$ with connected boundary, and continuous variational mean curvature $\varphi \in \CS^0(M)$ vanishing on $\partial \Omega$. Then
    \begin{equation}
        \label{formula: isopenrose inequality}
        m_{\mathrm{iso}}(M,g) \geq \sqrt{\frac{\Per(\Omega)}{16\pi}}.
    \end{equation}
    \end{theorem}
    Observe that not even nonnegativity of the isoperimetric mass was known in the purely $\CS^0$-setting, let alone a Penrose inequality.  In this respect, we recall that any $\CS^0$-asymptotically flat metric has nonnegative isoperimetric mass, regardless of scalar curvature bounds \cite{jauregui_lee_unger_mass}. On the other hand, when asymptotic flatness is dropped, nonnegativity of the isoperimetric mass reveals its connection with  curvature lower  bounds: Yau \cite{yau_isoperimetric} showed that in any simply connected Cartan-Hadamard manifold with sectional curvature bounded away from zero, any domain $\Omega$ satisfies $\Per(\Omega) \geq c |\Omega|$, and these manifolds satisfy at the same time a Euclidean isoperimetric inequality \cite{hoffman_spruck_isop_ineq}. These two pieces of information immediately show that any such manifold (like e.g.\,the hyperbolic space form) has isoperimetric mass equal to $-\infty$. \Cref{theorem: isopenrose inequality} is thus the first positive mass theorem (originally due to Schoen-Yau for smooth asymptotically flat manifolds \cite{schoen_proof_1979, schoen_proof_1981}) for the isoperimetric mass in $\CS^0$ metrics beyond asymptotic flatness.

The above result, in particular, generalizes to continuous metrics Theorem 1.1 in \cite{benatti-fogagnolo-mazzieri}, which first showed the validity of \eqref{formula: isopenrose inequality} beyond the asymptotic flat setting. Of course, the assumptions of \Cref{theorem: isopenrose inequality} encompass the classical setting of asymptotically flat Riemannian manifolds with connected horizon boundary and nonnegative scalar curvature, as we detail in  \Cref{remark: isopenrose implies penrose}.
Moreover, by the discussion above on distributional scalar curvature, \Cref{theorem: isopenrose inequality} also provides a first Penrose inequality for asymptotically flat manifolds with continuous $W^{1,3}$-metrics of nonnegative distributional scalar curvature.

\smallskip

In addition to the isoperimetric mass defined in \eqref{eq:isopmass}, other quantities have been recently discovered to provide possible replacements for the isoperimetric mass in low regularity settings. Instances include suitable versions of the ADM mass \cite{paula-mass, mazurowski-yao-mass}, Huisken's \emph{coordinate} isoperimetric mass \cite{huisken_isoperimetricconceptmassgeneral_2009}, and $p$-isocapacitary masses \cite{jauregui_admmasscapacityvolumedeficit_2020, benatti-fogagnolo-mazzieri-sigma}. The relations among these quantities are not fully understood yet in genuinely $\CS^0$-settings, as well as the validity of positive mass theorems and Penrose inequalities, and constitute an active field of research. Recent advances are contained, in addition to the aforementioned papers,  in \cite{mazurowski-yao-mass,benatti2025equivalenceisocapacitarynotionsmass, benatti-fogagnolo-nuovo, paula-pmt, graf_hafemann_positive_mass_2}. 

\smallskip

We also point out that the rigidity statement for \Cref{theorem: isopenrose inequality} is not addressed in this paper, and establishing it with the very arguments contained here seems unlikely.

\medskip

A byproduct of the tools and techniques developed here is a first lower semicontinuity theorem for the Willmore functional of domains computed in terms of smooth metrics $g_k$ converging uniformly to a limit smooth metric $g$. 

    \begin{theorem}
    \label{theorem: Willmore lower semicontinuity for regular boundary}
    Suppose that \((M,g)\) is an oriented \(3\)-dimensional smooth Riemannian manifold with \(H_2(M, \mathbb{Z}) = \{0\}\) and \(\Omega\) a strictly outward minimizing open set with \(\CS^1\)-boundary. If 
    \begin{enumerate}
        \item there exists a sequence \(g_k\) of smooth Riemannian metrics on \(M\) that converge locally uniformly to \(g\) with \((M,g_k)\)  satisfying a uniform Euclidean isoperimetric inequality;
        \item there exists a sequence of open sets \(\Omega_k\) that converge strictly to \(\Omega\) in \((M,g)\), are equibounded with \(\mathrm{int}\left( \bigcap_{k \in \N} \Omega_k \right) \neq \emptyset\), and have connected \(\CS^1\)-boundary, \(L^2\)-distributional mean curvature with respect to \(g_k\), which satisfy
        \begin{align}
            \sup_{k \in \N} \int_{\partial \Omega_k} \H^2(g_k) d\sigma _k <+\infty;
        \end{align}
        \item there exists \(f \in \CS^0(M)\) for which
        \begin{align}
            (\sca(g_k)-f)^- \chi_{M \setminus\overline{\Omega}_k} \xrightarrow[k \to \infty]{} 0 \quad \text{in }L^{3/2}_{\loc}(M).
        \end{align}
    \end{enumerate}
    Then, \(\Omega\) has \(L^2\)-distributional mean curvature and it holds
    \begin{align}
        \label{formula: willmore lower semicontinuity for regular boundary}
        \int_{\partial\Omega} \H^2(g) d\sigma  \leq \liminf_{k \rightarrow \infty} \int_{\partial \Omega_k} \H^2(g_k) d\sigma _k.
    \end{align}
\end{theorem}
We interpret the above result as a boundary version of Gromov's $\CS^0$-stability of scalar curvature lower bounds, addressing the preservation of boundaries' mean curvature bounds under $\CS^0$-convergence of the ambient metric.
Quite surprisingly, a hypothesis on the scalar curvature like the one in $(c)$ is necessary for \Cref{theorem: Willmore lower semicontinuity for regular boundary} to hold. In fact, in \Cref{remark: necessity of scalar curvature condition} we exhibit a sequence of metrics that meet all the assumptions of \Cref{theorem: Willmore lower semicontinuity for regular boundary} except \((c)\), such that the Willmore lower semicontinuity fails.
Furthermore, we point out  that \Cref{theorem: Willmore lower semicontinuity for regular boundary} is a purely geometric abstract result that fully rests on the IMCF-description of scalar curvature bounds, which is indeed crucially related to evolution formulas for the mean curvature. We find inspiring analogy with Mondino-Semola's description of minimal boundaries for RCD spaces \cite{mondino_semola_minimal_boundaries}, where advanced (synthetic) comparison geometry for Ricci curvature is used in place of the Hawking mass monotonicity.

\medskip

Up to this point, we have focused on the geometric applications of our work. We now turn to describe the exquisitely analytic description of the main PDE tool: the weak IMCF for $\CS^0$ metrics. 
In the case of smooth ambient manifolds, solutions to \cref{eq:IMCF} are introduced and comprehensively developed by Huisken and Ilmanen \cite{huisken_inversemeancurvatureflow_2001}. A weak solution \(u\) is required to be in \(\Lip_{\loc}(M)\), satisfy the boundary conditions in \eqref{formula:IMCF bdry conditions}, and minimize the functional 
\begin{equation}\label{eq:funzionale-caso-lip}
    J^K_u(v)=\int_K \abs{\nabla v} + v \abs{\nabla u}d\mu
\end{equation}
for any compact set \(K \subset M \setminus \overline{\Omega}\) and all  \(v \in \Lip_{\loc}(M)\) that coincide with  \(u\) outside \(K\). 
Recognizing that a part of \(J\) is nothing but the area functional, it becomes natural to introduce an alternative formulation of a solution reminiscent of the notion of calibrations  (see \cite[Page 391]{huisken_inversemeancurvatureflow_2001}).
A locally Lipschitz function $u$  is a weak solution of the IMCF if there exists a measurable vector field $z$ such that
\begin{enumerate}[label={\normalfont{\color{blue}\arabic*)}}]
\item \label{it:r1} $\int_{M\setminus\overline{\Omega}} \left\langle\nabla \psi, z \right\rangle+\psi\abs{\nabla u}d\mu=0$ \quad for every $\psi\in \CS^1_c(M\setminus\overline{\Omega})$,
\item \label{it:r2}$\Vert z\Vert_{\infty}\leq 1$ \quad in $M$, 
\item \label{it:r3}$\left\langle z, \nabla u \right\rangle=\abs{\nabla u}$ \quad a.e. in $M\setminus \overline{\Omega}$.
\end{enumerate} 
Formally, it is easy to show that the existence of a calibrating vector field \(z\) implies the existence of a minimizer to \cref{eq:funzionale-caso-lip}.
Suppose indeed that there exists $z$ satisfying \ref{it:r1}, \ref{it:r2}, and \ref{it:r3}. Then, for any compact set \(K \subset M \setminus \overline{\Omega}\) and all $v$ regular enough with \(v = u\) outside \(K\) we get
\begin{align}
      \int_K \abs{\nabla u} + u\abs{\nabla u}d\mu
    \overset{\ref{it:r3}}{=}   
      \int_K \ip{z,\nabla u} + u\abs{\nabla u} d\mu
          \overset{\ref{it:r1}}{=}   
      \int_K \ip{z,\nabla v} + v\abs{\nabla u} d\mu
      \overset{\ref{it:r2}}{\leq} \int_K \abs{\nabla v} + v \abs{\nabla u}d\mu.
\end{align}
On the converse, one can prove that a minimizer of \cref{eq:funzionale-caso-lip} admits a calibration through functional analysis methods (see \cite[Lemma 2.3.4]{Kai_thesis}).
The calibrating field $z$ acts as an extension of the normal vector field $\nabla u/\abs{\nabla u}$ where $u$ is singular. If $z$ is regular enough, \ref{it:r1} together with \ref{it:r3} reads
\begin{equation}\label{formula:smooth-calibrated-IMCF}
    \div  z = \left\langle z, \nabla u \right\rangle=\abs{\nabla u}.
\end{equation}
When we can take \(z = {\nabla u}/{\abs{\nabla u}}\),  
\eqref{formula:smooth-calibrated-IMCF} becomes immediately the level set equation \cref{eq:IMCF}. 

The advantage of the alternative formulation \cref{formula:smooth-calibrated-IMCF} is that the equality can be interpreted in the sense of measures. This point of view has been recently explored in \cite{Mazon_Segura_Dirichlet_problem_related_to_lvlset-IMCF, Mazon_Segura_Non-homogeneus_elliptic_problem_lvlset-IMCF, Cabezas-Rivas_Moll_Solera_Anisotropic_IMCF} and makes extensive use of Anzellotti's pairing \cite{Anzellotti_pairing_between_measures_and_bounded_functions}. At this point, it is natural to lower the regularity of the solution \(u\) from locally Lipschitz to \(u \in \BV_{\loc}(M) \cap L^{\infty}_{\loc}(M)\) and pair it with a vector field \(z \in \dml(M)\), leading to the notion of pairing solutions (see \Cref{definition: pairing IMCF}). One can similarly pose the minimization problem \cref{eq:funzionale-caso-lip} in the very same class of \(u \in \BV_{\loc}(M) \cap L^{\infty}_{\loc}(M)\) extending the definition  à la Huisken-Ilmanen to \Cref{definition: variational IMCF}.
Crucially for our purposes, both definitions remain meaningful even when the Riemannian metric is merely $\CS^0$. 
The boundary conditions also admit a natural formulation in this setting: $u$ vanishes on $\partial\Omega$ in the sense of traces, and the condition at infinity is replaced by requiring the sublevel sets to be compact. Conventionally, we refer to a solution satisfying both requirements as a \emph{proper} IMCF (see both \Cref{definition: variational IMCF,definition: pairing IMCF}, and \Cref{remark: boundary conditions for weak IMCFs}). In fact, on $\CS^0$-Riemannian manifolds satisfying a Euclidean isoperimetric inequality, we show that proper variational and calibrated solutions coincide and we obtain  the following existence and uniqueness result.

\begin{theorem}[Existence and uniqueness of IMCF in \(\CS^0\)-Riemannian manifolds]
    Let \((M,g)\) be a continuous Riemannian manifold satisfying a Euclidean isoperimetric inequality and \(\Omega \subset M\) an open bounded set of finite perimeter with   \((n-1)\)-dimensional boundary, i.e.\text{\,\(\haus^{n-1}(\partial \Omega \setminus \partial^*\Omega) =0\).}
    Then, there exists a unique proper solution 
    \(u \in \BV_{\loc}(M) \cap L^{\infty}_{\loc}(M)\)  to the IMCF of \(\Omega\).  Furthermore, the jump set of \(u\) is negligible.
    \end{theorem}
Our existence result is obtained by smooth approximations both of the metric with smooth metrics and of the domain \(\Omega\) with smooth sets   (see \Cref{remark: density of smooth metrics} and \Cref{theorem: strict approximation from inside}, respectively). Therefore, our proof relies on the compactness \Cref{theorem: compactness theorem}, which rests on uniform $L^1$-gradient bounds 
and $L^\infty$ bounds for the approximating IMCF's.
The former are essentially built into the very formulation of the weak IMCF, while the latter,  established in \Cref{theorem: uniform estimate along a sequence}, combine a Harnack inequality with a novel barrier argument.
The properness of the limiting solution is substantially obtained by the $\CS^0$ stability of Xu's main properness estimate \cite{properness_IMCF_kaixu}.
Finally, uniqueness of solutions is mainly built on a global comparison principle for variational solutions
(\Cref{corollary: uniqueness for variational imcf}), which is arguably the most significant result of \Cref{section: inverse}.

\subsection{Structure of the paper}
\Cref{section:preliminaries} contains the background notions of continuous Riemannian manifolds, divergence-measure fields, $\BV$ functions, Sobolev functions, sets of finite perimeter, and Anzellotti's pairing. There we list also several properties of sets (boundaries, weak mean curvature, and outward minimality).
In \Cref{section: inverse} we prove relevant properties of pairing solutions, of variational solutions and of their level sets.  
\Cref{section:existence} is devoted to the existence of inverse mean curvature flow in \(\CS^0\)-Riemannian manifolds.  In \Cref{section:scalar-curvature-lower bounds} we prove the equivalence for smooth metrics of traditional scalar curvature lower bounds and those in the sense of \Cref{definition: scalar curvature lower bounds}. \Cref{section: stability}, \Cref{section: isopenrose} and \Cref{section: Willmore lsc} contain, respectively, the proofs of \Cref{theorem: stability of scalar curvature lower bounds}, \Cref{theorem: isopenrose inequality} and \Cref{theorem: Willmore lower semicontinuity for regular boundary}. In the Appendix, we recall the Harnack-type inequality for the IMCF and show that the Harnack constant remains stable under local uniform convergence of the metrics.

 \subsection{Acknowledgments} We are grateful to Virginia Agostiniani, Luca Benatti, Camillo Brena, Paula Burkhardt-Guim, Esther Cabezas-Rivas, Emanuele Caputo, Luca Gennaioli, Eduardo Hafemann, Robert Haslhofer, Gerhard Huisken, Man-Chun Lee, Lorenzo Mazzieri, Marco Pozzetta, Fabian Rupp, Felix Schulze, Peter Topping and Ivan Y. Violo  for their interest and very fruitful interactions. M. F. is supported by the STARS project “DEFORM” of the University of Padova.  All authors are members of GNAMPA - INdAM and partially supported by the project “ANGELS”  funded by GNAMPA - INdAM.

\section{Preliminaries}\label{section:preliminaries}

In this section, we first introduce the setting of continuous Riemannian manifolds, followed by a detailed overview of the tools from (geometric) measure theory constantly employed in the rest of the paper. To avoid lengthening the manuscript further, we focus here only on the definitions of density points, divergence-measure fields, $\BV$ functions, Sobolev functions, sets of finite perimeter, and Anzellotti's pairing, referring to \cite{gatti26} for all the related proofs.  Although the adaptation to our specific setting is delicate yet necessary, expert readers will find it very natural and can proceed directly to the rest of the section. We then turn to a more geometric part of the preliminaries, covering isoperimetric inequalities and several properties of sets (boundaries, weak mean curvature, and outward minimality).

\begin{tcolorbox}[
colframe=black!10!white,
colback=black!10!white]
Unless otherwise specified, 
\begin{itemize}
    \item $M$ is a connected, smooth, noncompact $n$-manifold, with \(n \geq 2\), without boundary and equipped with a complete $\CS^0$-Riemannian metric $g$;
    \item  \(U \subset M\) is an open set;
    \item \(\{g_k\}\) is a sequence of smooth metrics convering locally uniformly to a metric \(g\). To keep the notation light,  we add a subscript or superscript \(k\) to denote quantities computed with respect to the metric \(g_k\) and no additional notation when the quantities are computed with respect to \(g\);
    \item we use the symbol \(\omega_n\) for the Lebesgue measure of the ball of radius \(1\) in \(\R^n\).
\end{itemize}
\end{tcolorbox}

\subsection{Continuous Riemannian manifolds}\hfill

A continuous Riemannian manifold \((M,g)\) is
a smooth manifold \(M\) equipped with a continuous Riemannian metric \(g\). On \((M,g)\), we define the metric-induced distance 
\begin{align}
    d_g(x,y) = \inf\left\lbrace \left. \int_0^1 \abs{\gamma'}dt  \ \right\rvert \ \gamma:[0,1]\to M \text{ piecewise \(\CS^1\) with }\gamma(0) =x, \, \gamma(1) = y \right \rbrace.
\end{align}
The resulting metric space \((M,d_g)\) is a length space and its topology coincides with the manifold topology of \(M\), see \cite[Theorem 4.11,Proposition 4.1]{Lenght_structures_continuous_manifold_Burtscher}. For \(m \in \N\), we denote by \(\haus^m\) the \(m\)-dimensional Hausdorff measure of \((M,d_g)\), while for \(m = n\) we also use \(\mu\).\\
To compare different metrics we use the following notion of closeness, present also in \cite{Bandara_rough_metrics}: for \(\lambda > 0\), two continuous Riemannian metrics \(g\) and \(h\) on \(M\) are \(\lambda\)-close on \(U\) if
    \begin{align}
         \label{formula: lambda-closeness}
         \frac{1}{(1+\lambda)^2} \leq \frac{g(v,v)}{h(v,v)} \leq (1+\lambda)^2
         \quad \text{ for all \(v \in T_xM \setminus \lbrace0\rbrace\) and all \(x \in U\)}.
    \end{align}
\begin{remark}
    \label{remark: density of smooth metrics}
    Smooth metrics are dense in continuous Riemannian metrics on \(M\) with respect to \(\lambda\)-closeness: for any continuous Riemannian metric \(g\) on \(M\) and any \(\lambda >0\), there exists a smooth metric \(g_\lambda\) such that \(g\) and \(g_\lambda\) are \(\lambda\)-close on \(M\), see \cite[Proposition 4.9]{Lenght_structures_continuous_manifold_Burtscher}.
\end{remark}

If two metrics are \(\lambda\)-close, we can explicitly compare their distances and Hausdorff measures. The next lemma summarizes Lemmas 2.8, 2.9 and 2.10 of \cite{gatti26}.

\begin{lemma}
    \label{lemma: comparisons for close metrics}
Let $g, h$ be continuous Riemannian metrics on $M$, $\lambda$-close on $U$ for some $\lambda > 0$. Then:
    \begin{enumerate}
        \item for all \(x\in U\) and \(r>0\) such that \(B^g_{3r}(x) \cup B^h_{3r}(x) \subset U\), the identity map 
        \[
        id:(B^g_r(x)\cap B^h_r(x), d_g) \to (B^g_r(x)\cap B^h_r(x), d_h)
        \]
        is \((1+\lambda)\)-biLipschitz;
        \item for all \(x \in U\) and \(r > 0\) such that \(B^g_r(x) \subset U\), it holds
        \begin{align}
            \label{formula: inclusione palle}
            B^h_{r/(1+\lambda)}(x) \subset B^g_r(x) \subset B^h_{(1+\lambda)r}(x);
        \end{align}
        \item for all \(m \in \N\), it holds
        \begin{align}
            \label{formula: hausdorff measure comparison}
            (1+\lambda)^{-m}\haus^m_h \resmes U 
            \leq 
            \haus^m_g \resmes U 
            \leq 
            (1+\lambda)^m\haus^m_h \resmes U.
        \end{align}
    \end{enumerate}
\end{lemma}

A sequence of continuous Riemannian metrics \(g_k\) converges uniformly on \(U\) (resp.\,locally uniformly) to another continuous Riemannian metric \(g\) if for all \(\varepsilon > 0\), the metrics $g_k$ and $g$ are $\varepsilon$-close on $U$ (resp.\ on every bounded open set $W \subset \subset U$) for all  $k$ sufficiently large.

\medskip

\subsection{Measure theory on \(\CS^0\)-Riemannian manifolds}

We now present several standard objects of measure theory (density points, divergence-measure fields, BV functions, sets of finite perimeter, Anzellotti's pairing) adapted to our setting of $\CS^0$-manifolds.

\subsubsection{Density points}\hfill

For any measurable set \(E \subset M\), we can find \enquote{good representatives}, in a measure-theoretic sense, for the set and its complement through the notion of density points.

\begin{definition}
    \label{definition: density points}
    Let \(E \subset M\) be a measurable set. For any \(t \in [0,1]\) we define the set \(E^t\) of points of density \(t\) for \(E\) as the set of all points \(x \in M\) for which 
    \begin{align}
        \lim_{\rho \to 0^+} \frac{\mu\left({E \cap B_\rho(x)}\right)}{\mu\left({B_\rho(x)}\right)} = t.
    \end{align}
    The sets \(E^1\) and \(E^0\) are called, respectively, the measure-theoretic interior and exterior of \(E\) and \(\partial^*E = M \setminus \left(E^0\cup E^1\right)\) is called the essential boundary of \(E\).
\end{definition}

The measure-theoretic interior and exterior of a set, along with its essential boundary, encode qualitative geometric information and
do not depend on the chosen metric (see \cite[Lemma 2.17]{gatti26}). In particular, by applying Lebesgue's differentiation Theorem in local coordinates it follows that the essential boundary is always negligible.

\subsubsection{Divergence-measure fields}

\begin{definition}[Distributional divergence]
\label{definition: divergence-measure fields}
The distributional divergence of a vector field \(X \in L^{\infty}_{\loc}(TU)\) is the linear operator \(\div X : \CS^1_c(U) \to \R\) defined for any \(\psi\in \CS^1_c(U)\) by  
\begin{align}
    \ip{\div X, \psi } = - \int _{U} d\psi (X) d\mu.
\end{align}
A vector field \(X \in L_{\loc}^{\infty}(TU)\) is a divergence-measure field on \(U\) if \(\div X\) extends to a continuous linear operator on \(\CS^0_c(U)\). In addition, if \(X \in L^{\infty}(TU)\) and \(\abs{\div X}\) is a finite Radon measure on \(U\), we say that \(X\) is a bounded divergence-measure field on \(U\). We denote by \(\dml(U)\) (resp.\,\(\dm(U)\)) the space of all (bounded) divergence-measure fields on \(U\).
\end{definition}

Divergence-measure fields admit a weak notion of normal trace across countably rectifiable sets, despite their low regularity. Consider first the simpler case of the normal trace on a regular boundary (see \cite[Proposition 3.2]{Ambrosio_Crippa_Maniglia_Traces_and_fine_properties} and \cite[Proposition 3.9]{gatti26}): if \(X \in \dml(U)\) and \(\Omega \subset \subset U\) is an open set with \(\CS^1\)-boundary, there exists \([X, \nu_{\partial \Omega}]\in L^{\infty}(\partial \Omega, \haus^{n-1})\) such that 
\begin{align}
    \int_\Omega d\psi(X) d\mu + \int_\Omega \psi d\div X = - \int_{\partial \Omega} \psi [X, \nu_{\partial \Omega}]d\haus^{n-1}
    \quad
    \text{for all }\psi \in \CS^1_c(U).
\end{align}
The function \([X, \nu_{\partial \Omega}]\) is the weak normal trace of \(X\) on \(\partial \Omega\) and generalizes the pairing between \(X\) and the inner normal vector \(\nu_{\partial \Omega}\). From this, following \cite[Section 3]{gatti26}, the notion of weak normal traces is generalized to any oriented countably rectifiable set. Before listing the properties of weak normal traces, we recall what is an orientation for countably rectifiable sets (see \cite[Section 2.2.5]{gatti26} for a brief overview on countably rectifiable sets in manifolds).

\begin{definition}
    \label{definition: oriented countably rectifiable sets}
    Let \(\Gamma \subset M\) be a countably rectifiable set and \(\lbrace \Gamma_i\rbrace_{i \in \N}\) a family of disjoint Borel subsets of \(\Gamma\), each contained in  an embedded \(\CS^1\)-hypersurface \(\Sigma_i\) and satisfying 
    \begin{align}
        \haus^{n-1}\left(\Gamma \setminus \bigcup_{i \in \N} \Gamma_i\right) = 0.
    \end{align}
    An orientation for \(\Gamma\) is a Borel vector field \(\nu:\Gamma \to TM\) which satisfies 
    \begin{align}
        \nu(x) \bot_g { T_x\Sigma_i} \quad \text{and} \quad \abs{\nu(x)}_g=1 \quad \text{for \(\haus^{n-1}\)-a.e. }x\in \Gamma_i \text{ for all }i \in \N.
    \end{align}
    The notion of orientation does not depend on the chosen covering \(\lbrace \Gamma_i\rbrace_{i \in \N}\) and there are infinitely many possible orientations on any given countably rectifiable set with \(\haus^{n-1}(\Gamma)>0\). 
\end{definition}

\begin{proposition}
    \label{proposition: properties of weak normal traces}
    Let \(\Gamma \subset U\) be a countably rectifiable set and \(\nu:\Gamma \to TM\) an orientation for \(\Gamma\). The inner and outer weak normal traces of a vector field \(X \in \dm(U)\) are the functions \([X, \nu]^+,[X, \nu]^-: \Gamma \to \R\) uniquely defined, up to an \(\haus^{n-1}\)-negligible set, by the following property: for any open set \(\Omega \subset \subset U\) with \(\CS^1\)-boundary it holds 
    \begin{equation}
        [X, \nu_{\partial \Omega}] 
        =
        \left\lbrace 
        \begin{aligned}
            &[X,\nu]^+  \quad \text{\(\haus^{n-1}\)-a.e. in }\partial \Omega \cap \Gamma \cap\lbrace \nu = \nu_{\partial \Omega}\rbrace, \\
            -&[X, \nu]^- \quad \text{\(\haus^{n-1}\)-a.e. in }\partial \Omega \cap \Gamma \cap\lbrace \nu = -\nu_{\partial \Omega}\rbrace. \\
        \end{aligned}
        \right.
    \end{equation}
    Moreover, we have \(\abs{\div X} \ll \haus^{n-1}\), the identity
    \begin{align}
        \label{formula: decomposition of divergence across rectifiable set}
        \div X \resmes \Gamma= \left( [X, \nu]^+ -[X, \nu]^- \right) \haus^{n-1} \resmes \Gamma,
    \end{align}
    and for any pair of open sets \(V \subset \subset W \subset \subset U\) the following estimate holds
    \begin{align}
    \label{formula: L infinity estimate for the weak normal trace on rectifiable sets}
    \norm{ [X, \nu]^\pm }_{ L^{\infty}(\Gamma \cap V, \haus^{n-1})}
    \leq
    \norm{X}_{L^{\infty}(TW)}.
    \end{align}
\end{proposition}

\subsubsection{BV functions on manifolds}\hfill

Starting from divergence-measure fields, we define the set of test vector fields
\begin{align}
    \mathrm{Test}(U) 
    = 
    \left\lbrace X\in \Gamma^0_c(TU)\cap \dm(U)\, \lvert \,\div X = f\mu \text{ with }f\in L^{\infty}(U) \right\rbrace.
\end{align}
The set \(\mathrm{Test}(U)\) is dense in \(\Gamma^0_c(TU)\) with respect to the uniform norm \cite[Corollary 3.5]{gatti26}. Test vector fields enjoy an integration-by-parts formula (not guaranteed for fields in \(\Gamma^1_c(TU)\)):
 \begin{equation}
          \int_U d\psi (X) d\mu = -\int_U \psi \div X d\mu \quad \text{for all }\psi \in \CS^1_c(U).
 \end{equation}
 We use test vector fields to define the total variation measure of functions, thus functions of bounded variation, generalizing the classical definition from Euclidean space (see also \cite{gatti26}).

\begin{definition}[$\BV$ functions]
    \label{definition: BV functions via differential}
    The distributional gradient of a function \(u \in L^1_{\loc}(U)\) is the linear operator \(D u: \mathrm{Test}(U) \to \R\) defined for any \(X \in \mathrm{Test}(U)\) by
    \begin{align}
    \label{formula: distributional differential}
        \ip{D u, X} = - \int_U u \div X d\mu.  
    \end{align}
    The total variation of \(u \in L^1_{\loc}(U)\) is the Borel measure defined on open sets \(W \subset \subset U\) by
     \begin{align}
    \label{formula: definition of total variation}
        \abs{D u}(W) = \sup \left\lbrace \abs{\ip{Du, X}} \, \lvert \, X \in \mathrm{Test}(U) \cap \Gamma^0_c(TW) \text{ with }\norm{X}_{L^{\infty}(TW)}\leq 1 \right\rbrace.
    \end{align}
   A function \(u \in L^1_{\loc}(U)\) has locally bounded variation in \(U\) if its total variation \(\abs{Du}\) is a Radon measure on \(U\). In addition, if \(u \in L^1(U)\) and \(\abs{D u}\) is a finite Radon measure on \(U\), we say that \(u\) has bounded variation in \(U\). We denote by \(\BV(U)\) (resp. \(\BV_{\loc}(U)\)) the space of functions of (locally) bounded variation on \(U\).
\end{definition}

Let \(h\) be another continuous Riemannian metric on \(M\). Put \(\theta = d\mu_g/d\mu_h\), by \cite[Lemma 3.17]{gatti26} for any \(u \in L^1_{\loc}(U)\) and \(X \in \mathrm{Test}(U,g)\) it holds
    \begin{align}
         \ip{D^g u, X} = \ip{D^h u, \theta X}.
    \end{align}
Then, if \(g\) and \(h\) are \(\lambda\)-close on \(U\) for some \(\lambda > 0\) it holds \(\BV(U,g) = \BV(U,h)\) and by \eqref{formula: hausdorff measure comparison} we have the estimate
        \begin{align}
        \label{formula: comparison for total variation measures}
        (1+\lambda)^{-n-1}\abs{D^hu} 
        \leq
        \abs{D^gu}
        \leq
        (1+\lambda)^{n+1}\abs{D^h u}
        \quad
        \text{as measures on }U.
        \end{align}
In particular, on any bounded open set we can always find a \(\lambda>0\) for which \(g\) and \(h\) are \(\lambda\)-close there, hence the set \(\BV_{\loc}(U)\) does not depend on the (continuous) metric.\\

 The distributional gradient of a function \(u \in \BV_{\loc}(U)\) extends to a continuous linear operator on \(\Gamma_c^0(TU)\) and we can uniquely represent it as the product of a unit vector field and the total variation measure, as shown in \cite[Proposition 4.2]{gatti26}.

\begin{proposition}
    \label{proposition: representation for Du}
    Given \(u \in \BV_{\loc}(U)\), there exists a Borel vector field \(\nu_u:U \to TM\) with \(\abs{\nu_u} = 1\) at \(\abs{D u}\)-a.e. point in \(U\), unique up to a set of zero \(\abs{D u}\)-measure, such that for all \(X \in \Gamma_c^0(TU)\) it holds
    \begin{align}
        \label{formula: representation for Du}
        \ip{Du, X} = \int_U g(X, \nu_u) d\abs{Du}.
    \end{align}
\end{proposition}

There are two natural notions of convergence associated to BV functions:
\begin{itemize}
    \item \emph{Weak convergence}: a sequence $(u_k)_{k \in \mathbb{N}} \subset \BV(U)$ converges weakly to $u \in \BV(U)$ if $u_k \to u$ in $L^1(U)$ and $D u_k \rightharpoonup^* D u$ weakly-* in the sense of measures;
    \item \emph{Strict convergence}: a sequence $(u_k)_{k \in \mathbb{N}} \subset \BV(U)$ converges strictly to $u \in \BV(U)$ if it converges weakly to \(u\) and $\abs{D u_k}(U) \to \abs{D u}(U)$.
\end{itemize}

One of the main advantages of using BV functions, instead of \((1,1)\)-Sobolev functions, is the availability of a compactness theorem. 

\begin{theorem}[Compactness]
    \label{Theorem: compactness for BV functions}
    Let \(u_k\) be a sequence of functions in \(\BV_{\loc}(U)\) satisfying
    \begin{align}
        \sup_k \left\lbrace\norm{u_k}_{L^1(W)} + \abs{Du_k}(W)\right\rbrace <+\infty 
        \quad 
        \text{for all open sets \(W \subset \subset U\)}.
    \end{align}
    Then, there exists a subsequence \(u_{k_l}\) and a function \(u \in \BV_{\loc}(U)\) such that \(u_{k_l}\) converges to \(u\) weakly in \(\BV(W)\) for all \(W \subset \subset U\). 
\end{theorem}

To describe the local behavior of functions of bounded variation, we introduce the notions of approximate limits and approximate jump points.

\begin{definition}[Approximate limit]
    \label{definition: approximate limit point}
    A function \(u \in L^1_{\loc}(U)\) has an approximate limit \(z \in \R\) at the point \(x \in U\) if
    \begin{align}
        \lim_{\rho \rightarrow 0^+}\, \dashint_{B_{\rho}(x)} \abs{u - z}d\mu = 0.
    \end{align}
\end{definition}

When it exists, the approximate limit of \(u\) at a point \(x\) is unique, and we denote it by \(\overline{u}(x)\). The set \(S_u\) of points where \(u\) does not have an approximate limit is called the approximate discontinuity set of \(u\).  By Proposition 5.2 \((a)\) in \cite{gatti26}, \(S_u\) is a Borel set, \(\mu(S_u) = 0\), and the function \(\overline{u}\) coincides with \(u\) a.e. in \(U\). 

\begin{definition}[Approximate jump points,{ \cite[Definition 5.3]{gatti26}}]
\label{definition: approximate jump points} 
    A function \(u \in L^1_{\loc}(U)\) has an approximate jump point at \(x \in U\) if there exist distinct values \(z^+, z^- \in \R\), and a unit vector \(\nu\in T_xM \) such that for every open set \(\Omega \subset U\) with 
    \(\CS^1\) boundary around \(x\) whose inner normal vector at \(x\) is \(\nu\),
    we have
     \begin{align}
     \label{formula: approximate jump point}
      \lim_{\rho \to 0^+} \dashint_{B_\rho(x) \cap \Omega} \abs{u -z^+}d\mu = 0
       \quad \text{and} \quad 
     \lim_{\rho \to 0^+} \dashint_{B_\rho(x) \setminus \Omega} \abs{u-z^-}d\mu = 0.
    \end{align}
\end{definition}

The jump set \(J_u\) of \(u\) is the set of all approximate jump points of \(u\). Immediately from the definition \(J_u \subset S_u\).
For all  \(x \in J_u\) we identify the jump triples
\[
\left(z^+,\, z^-,\, \nu\right) \sim \left(z^-,\, z^+,\,- \nu\right),
\] 
because they represent traversing the same interface in two opposite directions.\\

The Federer--Vol'pert Theorem characterizes the local structure of $\BV$ functions by showing that $\mathcal{H}^{n-1}$-a.e.\ point of discontinuity is an approximate jump point. This structure extends to Riemannian manifolds, as shown in  \cite[Theorem 5.7]{gatti26}.

\begin{theorem}
    \label{theorem: federer vol'pert in manifolds}
        For any \(u \in \BV_{\loc}(U)\), the sets \(S_u\) and \(J_u\) are countably rectifiable with \(\haus^{n-1}(S_u \setminus J_u) = 0\). Moreover, there exists a Borel vector field \(\nu_u: U \to TM\) for which \(Du= \nu_u\abs{Du}\) and two Borel functions \(u^+, u^-: J_u \to \R\), with \(u^+ > u^-\), such that:
        \begin{enumerate}
            \item   \(\nu_{u\lvert J_u}\) is an orientation for \(J_u\),
            \item \((u^+(x), u^-(x), \nu_u(x))\) is a jump triple for all \(x \in J_u\),
            \item \(\abs{Du} \resmes J_u =  \abs{u^+ - u^-} \haus^{n-1}\resmes J_u \).
        \end{enumerate}
\end{theorem}

 Theorem \ref{theorem: federer vol'pert in manifolds} allows one to define traces of $\BV$ functions on oriented rectifiable sets.

\begin{proposition}
\label{proposition: traces on rectifiable sets}
        Let \(\Gamma \subset U\) be a countably rectifiable set and \(\nu\) an orientation for \(\Gamma\).
        For any function \(u\in\BV_{\loc}(U)\), we define two functions \(u_{\Gamma}^+, u_{\Gamma}^-:\Gamma \setminus \lbrace \nu = 0\rbrace \to \R \) by assigning 
        \begin{align}
            (u^+_{\Gamma}(x), u^-_{\Gamma}(x)) = 
            \left\lbrace 
            \begin{aligned}
               ( \overline{u}(x), \overline{u}(x)) \quad &\text{if }x \in \Gamma \setminus S_u,\\
                (u^+(x), u^-(x)) \quad &\text{if }x\in \Gamma \cap J_u \text{ and }g(\nu_u(x), \nu(x))>0,\\
                (u^-(x),u^+(x)) \quad &\text{if }x\in \Gamma \cap J_u \text{ and }g(\nu_u(x), \nu(x))<0,\\
                (0,0) \quad &\text{otherwise.}
            \end{aligned}
            \right.
        \end{align}
        In the above, \(\nu_u, u^+,u^-\) are the vector field and the two functions given by Theorem \ref{theorem: federer vol'pert in manifolds}.\\
        Then, \(u^+_{\Gamma}, u^-_{\Gamma}\) are, respectively, the interior/exterior trace of \(u\) on \((\Gamma, \nu)\) in the following sense: at \(\haus^{n-1}\)-a.e. point \(x \in \Gamma\) it holds that for any open set \(\Omega \subset U\) with $\CS^1$ boundary around $x$ whose inner unit normal at $x$ is $\nu(x)$,
    \begin{align}
        \label{formula: traces on rectifiable sets}
        \lim_{\rho \rightarrow 0^+} \dashint_{B_{\rho}(x) \cap \Omega} \abs{u - u_{\Gamma}^+(x)} d\mu = 0
        \quad \text{and} \quad 
        \lim_{\rho \rightarrow 0^+} \dashint_{B_{\rho}(x) \setminus \Omega} \abs{u - u^-_{\Gamma}(x)} d\mu = 0.
    \end{align}
     Moreover, the restriction of the total variation measure of \(u\) to \(\Gamma\) satisfies
    \begin{align}
        \label{formula: trace of Du on rectifiable sets}
        \abs{D u} \resmes \Gamma = \abs{u_{\Gamma}^+ - u_{\Gamma}^-} \haus^{n-1}\resmes \Gamma.
    \end{align}
\end{proposition}

  As a consequence of \Cref{theorem: federer vol'pert in manifolds} we obtain a representative (the precise representative) which captures the local behavior of \(u\) on (almost all of) the approximate discontinuity set \(S_u\).

\begin{definition}[Precise representative]
    For any \(u \in \BV_{\loc}(U)\), the precise representative of \(u\) is the Borel function  $u^* \colon U \setminus (S_u \setminus J_u) \to \mathbb{R}$ defined by
   \begin{equation}
     u^*(x) =  \left\{
        \begin{aligned}
        &\overline{u}(x) \quad &\text{if }x\in U \setminus S_u, \\
        &\frac{u^+(x) + u^-(x)}{2} \quad &\text{if }x\in J_u.\\
        \end{aligned}
      \right.
    \end{equation}
As observed in \cite[Definition 5.13]{gatti26}, \(u^*\) is independent of the choice of metric $g$.
\end{definition}

We decompose the total variation $\abs{D u}$ 
into its jump part $\abs{D u}^j$ and diffuse part $\abs{D u}^d$:
\begin{align}
    \label{formula: jump part of Du}
    \abs{D u}^j &:= \abs{D u} \resmes J_u = (u^+ - u^-) \mathcal{H}^{n-1} \resmes J_u, \\
    \label{formula: diffuse part of Du}
    \abs{D u}^d &:= \abs{D u} \resmes (U \setminus J_u) = \abs{D u} - \abs{D u}^j.
\end{align}

We state the chain rule formula for Lipschitz functions.

\begin{proposition}[Chain rule, {\cite[Theorem 5.16]{gatti26}}]\label{proposition: chain rule}
Let $u \in \BV_{\loc}(U)$ and $f \in \Lip(\mathbb{R})$. Then $f \circ u \in \BV_{\loc}(U)$ and its total variation measure satisfies
\begin{align}
    \label{formula: chain rule for the diffuse part}
    \abs{D (f \circ u)}^d &= \abs{f'(\overline{u})} \abs{D u}^d, \\
    \label{formula: chain rule for the jump part}     
    \abs{D (f \circ u)}^j &= \abs{f(u^+) - f(u^-)} \mathcal{H}^{n-1} \resmes J_u.
\end{align}
In particular, we have the measure estimate $\abs{D(f \circ u)} \le \Lip(f) \abs{D u}$ on $U$.
\end{proposition}

\subsubsection{Sobolev functions}\hfill

\begin{definition}
\label{definition: Sobolev functions}
For \(1\leq p \leq +\infty\), a function \(u \in \BV_{\loc}(U)\) belongs to the Sobolev space \(W^{1,p}_{\loc}(U)\) if \(\abs{Du} \ll\mu\) and \(\abs{\nabla u} = d\abs{Du}/d\mu\) belongs to \(L^{p}_{\loc}(U)\). In addition, if \(u, \abs{\nabla u} \in L^p(U)\) then \(u\) belongs to the Sobolev space \(W^{1,p}(U)\).
\end{definition}

We can define the weak gradient of a function \(u \in W^{1,p}_{\loc}(U)\) as \(\nabla u = \nu_u \abs{\nabla u} \in L^{p}_{\loc}(TU)\), where \(\nu_u\) is the vector field given by \Cref{proposition: representation for Du}. Then, by combining \eqref{formula: distributional differential} and \eqref{formula: representation for Du} we see that for any \(X \in \mathrm{Test}(U)\) it holds
\begin{align}
    -\int_U  u \div X d\mu = \int_U g(\nabla u, X) d\mu.
\end{align}
This is the integration-by-parts property classically used to define Sobolev functions in \(\R^n\). The following compactness result for Sobolev functions is a direct generalization of \Cref{Theorem: compactness for BV functions}.

\begin{lemma}
\label{lemma: Sobolev compactness}
    For \(1<p\leq +\infty\), let \(u_k\) be a sequence of functions in \(W^{1,p}_{\loc}(U)\) satisfying
    \begin{align}
        \sup_k \left\lbrace\norm{u_k}_{L^p(W)} + \norm{\nabla u_k}_{L^p(TW,g)} \right\rbrace <+\infty 
        \quad 
        \text{for all open sets \(W \subset \subset U\)}.
    \end{align}
    Then, there exists a subsequence \(u_{k_l}\) and a function \(u \in W^{1,p}_{\loc}(U)\) such that \(u_{k_l}\) converges to \(u\) weakly in \(W^{1,p}(W)\) for all \(W \subset \subset U\). 
\end{lemma}

\subsubsection{Sets of finite perimeter}\hfill

\begin{definition}[Perimeter]
\label{definition of perimeter}
    Let \(E \subset M\) be a measurable set. The perimeter of \(E\) with respect to \(g\) is the Borel measure \(\Per(E; \, \cdot\, )\) on \(M\) defined on open sets \(U \subset M\) by
    \begin{align}
    \label{definition: perimeter of a set}
        \Per(E; U) = \abs{D\chi_E} (U).
    \end{align}
    We say that \(E\) has (locally) finite perimeter in \(U\) if \(\Per(E;\, \cdot\, )\resmes U\)
    is a finite Radon measure (resp. Radon measure) on \(U\). When \(U = M\), we only say that \(E\) has (locally) finite perimeter and write \(\Per(E) := \Per(E;M)\) for simplicity.
\end{definition}

In complete analogy with BV functions, for a sequence of sets \(\Omega_k\subset M\) we say that 
\begin{itemize}
    \item the sequence \(\Omega_k\) \emph{weakly converges} to a set of finite perimeter  \(\Omega\)
if $\chi_{\Omega_k} \to \chi_{\Omega}$ in $L^1(M)$ and $D \chi_{\Omega_k} \rightharpoonup^* D \chi_{\Omega}$ weakly-* in the sense of measures.
    \item  the sequence \(\Omega_k\)  \emph{converges strictly} to a set of finite perimeter  \(\Omega\) if it converges weakly to \(\Omega\) and \(\Per(\Omega_k) \rightarrow\Per(\Omega)\).
\end{itemize}

A fundamental tool for BV functions is the coarea formula, which we recall below.

\begin{theorem}[Coarea formula, {\cite[Theorem 4.13]{gatti26}}]\label{theorem: coarea formula}
    Let \(U \subset M\) be an open set. For any function \(u \in L^1_{\loc}(U)\) we have
    \begin{align}
    \label{formula: coarea formula}
        \abs{D^gu}(U) 
        =
        \int_{- \infty}^{+\infty} \Per_g\left(\lbrace u < t\rbrace; U\right)dt.
    \end{align}
    In particular, when \(\abs{D^gu}(U) <+\infty\), the set \(\lbrace u < t \rbrace\) has finite perimeter in \(U\) for a.e. \(t\in \R\). Furthermore, for any Borel set \(B \subset U\) and any function \(f\in L^1(U, \abs{D^gu})\) we have
    \begin{align}
        \label{formula: general coarea formula}
        \int_B f d\abs{D^gu}
        =
        \int^{+\infty}_{-\infty} \int_B f d \Per_g\left(\lbrace u < t\rbrace; \,\cdot\,\right) dt.
    \end{align}
\end{theorem} 

Among the most celebrated results for sets with finite perimeter, we have De Giorgi’s and Federer's structure Theorems. The versions that we recall below come from the combination of Theorem 4.14 and Corollary 5.8 in \cite{gatti26}.

\begin{theorem}
    \label{theorem: De Giorgi theorem}
    Let \(E \subset M\) be a set with finite perimeter in an open set \(U\subset M\). Then \(\partial^*E\cap U\) is countably rectifiable, \(\nu_{\partial^*E}:=\nu_{\chi_{E}\lvert U}\) is an orientation for \(\partial^*E\cap U\) and 
    \[
    \label{formula: De Giorgi theorem}
    \abs{D \chi_E} \resmes U = \haus^{n-1}\resmes \partial^*E \cap U.
    \]
    Moreover, it holds that \(J_{\chi_E} \subset E^{1/2}\) and \(\haus^{n-1}((\partial^*E \setminus E^{1/2})\cap U) =0\).
\end{theorem}

Theorem \ref{theorem: De Giorgi theorem} and \cref{formula: coarea formula} give a sharp dimensional lower bound for the total variation measure.

\begin{corollary}
    \label{corollary: total variation << haus n-1}
    If \(u \in \BV_{\loc}(U)\), then \(\abs{Du} \ll \haus^{n-1}\). 
\end{corollary}

We can also use \Cref{theorem: De Giorgi theorem} to replicate the proof of \cite[Theorem 16.3]{Sets_of_finite_perimeter_Maggi} and obtain the following identities relating set operations between sets of finite perimeter.

\begin{lemma}
    \label{lemma: set operations for finite perimeter sets}
    Let \(E,F \subset M\) be two sets of finite perimeter with \(\haus^{n-1}(\partial^*E \cap \partial^*F) = 0\), then
    \begin{align}
            \Per(E \cap F) &= \Per(E; F^1) + \Per(F; E^1), \label{formula: decomposition of perimeter of intersection}\\
             \Per(E \setminus F) 
            &= \Per(E; F^0) +\Per(F; E^1) \label{formula: decomposition of perimeter of difference},\\
            \Per(E\cup F) &=  \Per(E; F^0) + \Per(F; E^0) \label{formula: decomposition of perimeter of union}.
        \end{align}
\end{lemma}

We always orient the essential boundary \(\partial^*E\) of a  set of finite perimeter \(E\) using the vector field \(\nu_{\partial^*E}\) given by \Cref{theorem: De Giorgi theorem}. When \(\partial E\) is \(\CS^1\), this corresponds to choosing the continuous inner normal vector field. Under this convention, we denote the interior and exterior traces of a function \(u \in \BV_{\loc}(U)\) on \((\partial^*E, \nu_{\partial^*E})\), as defined in \Cref{proposition: traces on rectifiable sets}, with the notations \(\tr_{\partial^* E}^+ u\) and \(\tr_{\partial ^*E}^- u\) respectively. In this particular case, the condition \eqref{formula: traces on rectifiable sets} simplifies.

\begin{proposition}[Boundary traces, {\cite[Corollary 5.12]{gatti26}}]
\label{proposition: traces on boundaries}
    Let \(E \subset M\) be a set with finite perimeter in \(U\) and \(u \in \BV_{\loc}(U)\) a function. Two functions \(f^+, f^-: \partial^*E \cap U \to \R\) are, respectively, the interior and exterior trace of \(u\) on \(\partial^*E\) if and only if it holds at \(\haus^{n-1}\)-a.e. point \(x \in \partial^*E \cap U\) that 
    \begin{align}
        \label{formula: traces on boundaries}
        \lim_{\rho \rightarrow 0^+} \dashint_{B_{\rho}(x) \cap E} \abs{u - f^+(x)} d\mu = 0
        \quad \text{and} \quad 
        \lim_{\rho \rightarrow 0^+} \dashint_{B_{\rho}(x) \setminus E} \abs{u - f^-(x)} d\mu = 0.
    \end{align}
\end{proposition}

\subsubsection{Anzellotti's pairing}\hfill

\begin{definition}[Anzellotti's pairing]
\label{definition: Anzellotti pairing}
Let \(X\) be a vector field in  \(\dml(U)\) and \(u\) a function in \(\BV_{\loc}(U)\) with \(u^* \in L^1_{\loc}(U, \div X)\). Anzellotti's pairing measure is the linear operator \((X,Du): \CS^1_c(U) \to \R\) defined for any \(\psi \in \CS^1_c(U)\) by
    \begin{align}
        \label{equation: Anzellotti pairing definition}
        \ip{(X, Du), \, \psi} = - \int_U u^* \psi d(\div X) - \int_U u d\psi(X) d\mu. 
    \end{align}
\end{definition}

Anzellotti's pairing measure extends uniquely to a continuous linear operator on \(\CS^0_c(U)\), see \cite[Lemma 6.4]{gatti26}, so it can be identified with a Radon measure on \(U\), hence justifying the name. In particular, \((X, Du)\) is absolutely continuous with respect to \(\abs{D u}\) and for all open sets \(W \subset \subset U\) it satisfies 
    \begin{align}
    \label{formula: estimate for anzellotti pairing measure}
        \abs{(X, Du)} \leq \norm{X}_{L^{\infty}(TW)} \abs{Du} \quad \text{as measures on \(W\)}.
    \end{align}
To work with Anzellotti's pairing measure, the following Leibniz-type rules are always useful.

\begin{proposition}[Leibniz-type rules]
\label{proposition: Leibniz formulas}
For any vector field $X \in \dml(U,g)$ and any function $u \in \BV_{\loc}(U) \cap L^{\infty}_{\loc}(U)$, the product field $uX$ belongs to $\dml(U)$ and satisfies
\begin{equation}
\label{formula: Leibniz formula for BV times DM}
    \div(uX) = u^* \div X + (X, D u) \quad \text{as measures on } U.
\end{equation}
Moreover, for any \(f \in \CS^1_c(U) \) the pairing between \(f u\) and \(X\) satisfies 
\begin{align}
\label{formula: Leibniz formula for BV times C1}
    (X, D(f u)) = f (X, Du) + udf(X)\mu \quad \text{as measures on }U.
\end{align}
\end{proposition}
\begin{proof}
 The fact that \(uX \in \dml(U)\) and the identity \eqref{formula: Leibniz formula for BV times DM} were established in Corollary 6.6 of \cite{gatti26}. To prove the other identity, we observe that it follows from the definitions of precise representative, approximate limit and approximate jump point that the continuity of \(f\) ensures \((fu)^* = fu^*\). Then, for any \(\psi \in \CS^1_c(U)\) we can compute
    \begin{align}
        \ip{(X, D(fu)), \psi} 
        &=
        -\int_U \psi (fu)^*d\div X - \int_U fud\psi(X)d\mu
        \\
        &=
        -\int_U \psi f  u^*d\div X - \int_U ud(\psi f )(X)d\mu + \int_U u \psi df(X)d\mu\\
        &=
        \ip{(X, Du), \psi f} + \int_U u \psi df(X)d\mu = \int_U \psi (f d(X, Du)+udf(X)d\mu).
    \end{align}
    The measures \((X, D(fu))\) and \(f(X, Du) + udf(X)\mu\) coincide as distributions, thus they must coincide as measures too.
\end{proof}

We decompose the measure $(X, D u)$ into a jump part $(X, D u)^j$ and a diffuse part $(X, D u)^d$:
\begin{align}
    \label{formula: jump part of (X,Du)}
    (X, D u)^j &:= (X, D u) \resmes J_u, \\
    \label{formula: diffuse part of (X,Du)}
    (X, D u)^d &:= (X, D u) \resmes (U \setminus J_u) = (X, D u) - (X, D u)^j.
\end{align}
From Proposition 6.8 and Corollary 6.14 of \cite{gatti26}, we have an explicit characterization for the jump part
\begin{align}
    \label{formula: decomposition of Anzellotti on Ju}
    (X, Du)^j = \frac{(u^+-u^-)}{2}([X, \nu_u]^+ + [X,\nu_u]^-) \haus^{n-1} \resmes J_u.
\end{align}\\
Through Anzellotti's pairing measure, it is possible to write a general Gauss-Green formula for BV functions and divergence-measure fields. This result was established for \(\R^n\) in Theorem 5.1 of \cite{Crasta_DeCicco_Anzellotti_pairing_theory_and_Gauss_Green} and extended to continuous Riemannian manifolds in Theorem 6.15 of \cite{gatti26}.

\begin{theorem}[Gauss-Green]
 Let \(u\in \BVL{U}\), \(X \in \dml(U)\) and \(\Omega \subset \subset U\) a set of finite perimeter. The following Gauss-Green formulas hold:
     \begin{equation}\label{gauss green formula}
         \int_{\Omega^1} u^* d(\div X) + \int_{\Omega^1} d(X, Du) =-  \int_{\partial^*\Omega} \tr^+_{\partial^* \Omega} u [X, \nu_{\partial^*\Omega}]^+ d\haus^{n-1},
    \end{equation}
    \begin{equation}
        \label{gauss green formula con traccia esterna}
         \int_{\Omega^1 \cup \partial^* \Omega} u^* d(\div X) + \int _{\Omega^1 \cup \partial^*\Omega} d(X,Du) = -\int_{\partial^*\Omega} \tr^-_{\partial^* \Omega} u [X, \nu_{\partial^*\Omega}]^- d\haus^{n-1}.
    \end{equation}
\end{theorem}

\subsubsection{DBV functions}\hfill

A function \(u \in \BV_{\loc}(U)\) has negligible jump set when \(\haus^{n-1}(J_u)=0\). We use \(\DBV_{\loc}(U)\) to denote the set of functions \(u \in \BV_{\loc}(U)\) with negligible jump set. 

\begin{tcolorbox}[
colframe=black!10!white,
colback=black!10!white]
Functions \(u \in \DBV_{\loc}(U)\) will always be identified with their precise representative \(u^*\).
\end{tcolorbox}

When \(u \in \DBV_{\loc}(U)\), it follows from Theorem \ref{theorem: federer vol'pert in manifolds} that \(\haus^{n-1}(S_u) = 0\). Then, the definition of precise representative tells us that for \(\haus^{n-1}\)-a.e. point \(x \in U\) it holds
\begin{align}
    \lim_{\rho \to 0^+} \dashint_{B_\rho(x)} \abs{u -u(x)} d\mu = 0.
\end{align}
Moreover, Theorem \ref{theorem: federer vol'pert in manifolds} \((c)\) also shows that \(u \in \DBV_{\loc}(U)\) is equivalent to \(\abs{Du}^j = 0\).\\
We list a series of properties of $\mathrm{DBV}$ functions that we use in future sections.

\begin{lemma} 
\label{lem: consequences of D^ju = 0}
    Let \(v \in \DBV_{\loc}(U)\cap L^{\infty}_{\loc}(U)\). 
    \begin{enumerate}
        \item For any \(f \in \Lip(\R) \) we have \(f(v) \in \DBV_{\loc}(U)\cap L^{\infty}_{\loc}(U)\) and
        \begin{align}
            \label{formula: chain rule in DBV}
            \abs{D(f(v))} = \abs{f'(v)}\abs{Dv}.
        \end{align}
        \item For any \(f \in \Lip(\R)\) and any vector field \(X \in \dml(U)\) we have
        \begin{align}
             \label{formula: chain rule for anzellotti pairing in DBV}
             (X, D(f(v))) = f'(v)(X, Dv).
        \end{align}
        \item For all \(t \in \R\), if \(\lbrace v < t\rbrace\) has locally finite perimeter then it holds that
        \begin{align}
             v= t \quad \text{\(\haus^{n-1}\)-a.e. in }\partial^*\lbrace v < t\rbrace.
        \end{align}
        The same holds on \(\lbrace v \leq t \rbrace\), \(\lbrace v > t\rbrace\), and \( \lbrace v \geq t\rbrace\). 
        \item For all \(t \in \R\), it holds \(\abs{Dv}\resmes \lbrace v = t\rbrace = 0. \)
    \end{enumerate}
\end{lemma}
\begin{proof}
     Statements \((a)\), \((b)\) and \((c)\) are derived, respectively, from Theorem 5.16, Proposition 6.13 and Lemma 5.9 of \cite{gatti26}.
      Item \((d)\) follows from \((c)\). In fact, since for almost every \(s \in \R\) the set \(\lbrace v < s \rbrace\) has locally finite perimeter by \Cref{theorem: coarea formula}, from \((c)\) we get that
      \begin{align}
          \haus^{n-1}(\partial^* \lbrace v < s\rbrace \cap \lbrace v = t\rbrace) = 0 \quad \text{for a.e. }s\in \R. 
      \end{align}
      Then, it is enough to combine the coarea formula \eqref{formula: general coarea formula} and \eqref{formula: De Giorgi theorem} to show that
      \begin{align}
          \abs{Dv}(\lbrace v  = t\rbrace) 
          = 
          \int^{+\infty}_{-\infty} \Per(\lbrace v < s\rbrace; \lbrace v=t\rbrace) ds 
          = 
          \int^{+\infty}_{-\infty} \haus^{n-1}(\partial^*\lbrace v < s\rbrace \cap \lbrace v=t\rbrace) ds 
          = 0.
      \end{align}
      As \(\abs{Dv}\) is a positive measure, this implies \(\abs{Dv} \resmes \lbrace v=t\rbrace = 0.\)
\end{proof}

\subsection{Isoperimetric inequalities}

\begin{definition}
    \label{definition: isoperimetric inequality}
    The Riemannian manifold \((M,g)\) satisfies a Euclidean isoperimetric inequality if there exists a constant \(\kst_{iso}(g)>0\) such that for all bounded measurable sets \(E \subset M\) it holds 
    \begin{align}
        \Per(E) \geq \kst_{iso}(g) \vert E\vert^{\frac{n-1}{n}}.
    \end{align}
        Furthermore, we say that a sequence  \((M,g_k)\) of Riemannian manifolds with  continuous Riemannian metrics \(g_k\) satisfies a uniform Euclidean isoperimetric inequality if there exists \(\kst>0\) such that \(\kst_{iso}(g_k) \geq \kst\) for all \(k \in \N\).
\end{definition}

    We can show the validity of a local relative isoperimetric inequality and a local Euclidean isoperimetric inequality by comparing \((M,g)\) with Euclidean space. 

\begin{proposition}
    \label{proposition: local isoperimetric inequalities}
    If \(U\) is bounded, then for all \(\varepsilon >0\) there exist a constant \(\kst_{rel, \varepsilon}(U)>0\) and a radius \(r_0 > 0\) such that for all bounded measurable sets \(E \subset M\) and for all \(x \in U\) it holds
    \begin{align}
    \label{formula: relative isoperimetric inequality}
        \Per(E; B_{(1+\varepsilon)r}(x)) &\geq \kst_{rel, \varepsilon}(U)\min\left\lbrace \vert E\cap B_r(x)\vert , \vert B_r(x) \setminus E\vert \right\rbrace^{\frac{n-1}{n}} \quad \text{ for all } 0 < r \leq r_0.
    \end{align}
    Moreover, there exists a constant \(\kst_{iso}(U)>0\) such that for all measurable sets \(E \subset U\) 
    \begin{align}
    \label{formula: local isoperimetric inequality}
        \Per(E)&\geq \kst_{iso}(U) \vert E\vert^{\frac{n-1}{n}}.
    \end{align}
\end{proposition}
\begin{proof}
   Suppose first that the metric \(g\) is smooth. In this case,
   \cite[Lemma 1.46]{Isop_ineq_manifolds_ritore} gives the inequality \eqref{formula: relative isoperimetric inequality} with \(\varepsilon=0\). We proceed to prove \cref{formula: local isoperimetric inequality}.   We cover \(U\) with a finite family of geodesic balls \(\lbrace B_{r_0}(x_i)\rbrace_{i = 1, \ldots, N }\) and let \(v_0 = \frac{1}{2} \min_{i = 1, \ldots, N}\vert B_{r_0}(x_i)\vert\). 

\medskip
   
 \textit{Case 1: \(E \subset U\) measurable set with \(\vert E\vert \leq v_0\).}  For all \(i = 1, \ldots N\)  we can use \cref{formula: relative isoperimetric inequality}  to compute 
   \begin{align}
        \Per(E) \geq \Per(E; B_{r_0}(x_i) )
        \geq 
        \kst_{rel}(U) \min\lbrace \vert E\cap B_{r_0}(x_i)\vert , \vert B_{r_0}(x_i)    \setminus E\vert\rbrace^{\frac{n-1}{n}} 
        \\
        \geq 
        \kst_{rel}(U) \min\lbrace \vert E\cap B_{r_0}(x_i)\vert , v_0  \rbrace^{\frac{n-1}{n}} 
        =
       \kst_{rel}(U)  \vert E\cap B_{r_0}(x_i)\vert^{\frac{n-1}{n}} .
   \end{align}
   Since for at least one index \(i \in \lbrace 1, \ldots, N\rbrace\) it must hold \(\vert E\cap B_{r_0}(x_i)\vert  \geq \vert E\vert /N\), we have 
   \begin{align}
        \Per(E)
        \geq
        \frac{C_{rel}(U)}{N^{\frac{n-1}{n}}}  \vert E\vert^{\frac{n-1}{n}}.
   \end{align}

 \textit{Case 2: \(E \subset U\) measurable set with \(\vert E\vert \geq v_0\).} Define
   \begin{align}
       m = \inf \left \lbrace \Per(E) \, \lvert \,  E \subset U  \text{ measurable with } \vert E\vert \geq v_0 \right\rbrace
   \end{align}
   and take a minimizing sequence \(E_k\). By Theorem \ref{Theorem: compactness for BV functions}, there exists a set of finite perimeter \(E_{\infty} \subset M\) such that, up to a subsequence, \(E_k \to E_{\infty}\) weakly. Then, \(\vert E_\infty\vert  \geq v_0\) and the lower semicontinuity of the perimeter gives us 
   \begin{align}
       m \leq \Per(E_\infty) \leq \liminf _{k \to \infty} \Per(E_k) = m.
   \end{align}
   If \(m = 0\), then by \cite[Lemma 3.21 (d)]{gatti26} the function \(\chi_{E_\infty}\) must be constant in \(M\). This is not possible since \(\chi_{E_\infty} = 0\) outside of \(U\) and \(\vert E_\infty\vert  \geq v_0> 0\). Then \(m > 0\) and 
   \begin{align}
       \Per(E) \geq m \geq \frac{m}{\vert U\vert^{\frac{n-1}{n}}} \vert E\vert^{\frac{n-1}{n}}.
   \end{align}

We have \cref{formula: local isoperimetric inequality} for all measurable sets \(E \subset U\) with  \(\kst_{iso}(U) = \min \lbrace \kst_{rel}(U)/N^{\frac{n-1}{n}} , m/\vert U\vert^{\frac{n-1}{n}}\rbrace \).\\
Finally, both inequalities can be transferred to continuous metrics using \Cref{lemma: comparisons for close metrics}, up to an arbitrarily small enlargement of \(B_r(x)\) on the left hand side of \eqref{formula: relative isoperimetric inequality} resulting from the application of \eqref{formula: inclusione palle}.
\end{proof}

\begin{definition}
The  isoperimetric profile \(\text{ip}(V,g)\)
of a Riemannian manifold is the quantity
    \begin{align}
            \text{ip}(V,g) = \inf\lbrace \Per(E) \, |\, E\subset\subset M\text{ has finite perimeter, }\vert E\vert = V\rbrace.
    \end{align} 
\end{definition}

\begin{remark}\label{remark: condizioni kai}
    It is immediate to check that a Riemannian manifold \((M,g)\) with \(\kst_{iso}(g)>0\) has Euclidean volume growth and satisfies
    \begin{align}
        \label{formula: properness condition kai}
           \liminf_{V \rightarrow +\infty} \text{ip}(V,g) 
           = +\infty 
           \quad 
           \text{and}
           \quad 
           \int_0^{V_0} \frac{dV}{\text{ip}(V,g)}
           < + \infty \quad \text{for some }V_0>0.
    \end{align}
\end{remark}

\subsection{Geometric properties of sets: boundary, curvature, and outward minimizers}
\label{subsection:mean curvatures}

\subsubsection{Sets with \((n-1)\)-dimensional boundary}

\begin{definition}
    \label{definition: n-1 dimensional boundary}
    We say that a set of finite perimeter \(E\) has \((n-1)\)-dimensional boundary if it is open, \(E = E^1\) and 
    \begin{align}
        \label{equation: n-1 dimensional boundary condition}
        \haus^{n-1}(\partial E \setminus \partial^*E) =0.
    \end{align}
\end{definition}

Sets with an \((n-1)\)-dimensional boundary can be approximated from the inside by sets with a smooth boundary in strict convergence, which is not the case for general sets of finite perimeter.

\begin{theorem}
    \label{theorem: strict approximation from inside}
    Suppose that \(E\subset M\) is a bounded set with \((n-1)\)-dimensional boundary and \(U \subset \subset E\) is an open set. Then, there exists a sequence of open sets \(\Omega_k\) with smooth boundary which converges strictly to \(E\) and satisfies  \(U \subset \subset \Omega_k \subset \subset E\) for all \(k \in \N\).
\end{theorem}
\begin{proof}
    This result corresponds to  \cite[Theorem 1.1]{strict_approximation_schmidt}.
There, the theorem is formulated for sets of finite perimeter in \((\R^n, g_e)\). However, as already pointed out in the discussion preceding \cite[Theorem 2.21]{Mazzieri_Fogagnolo_Minimising_hulls}, the proof relies on local arguments and can be adapted to Riemannian manifolds. The smoothness of \(g\) is not essential for the adaptation, continuity is sufficient if one uses the results from \cite[Section 4]{gatti26}. 
\end{proof}

\subsubsection{Variational mean curvature}

\begin{definition}[Variational mean curvature]
        \label{definition: variational mean curvature}
        Given a bounded set \(E\) of finite perimeter, an open set \(A\) and a function \(\varphi \in L^1_{\loc}(M)\), we say that \(\varphi\) is a variational mean curvature for \(E\) in \(A\) if for all bounded sets \(F \subset M\) such that \(F \Delta E \subset  \subset A\) it holds
        \begin{align}
        \label{formula: variational mean curvature}
            \Per(E) - \int_{E} \varphi d\mu \leq \Per(F) - \int_{F} \varphi d\mu.
        \end{align}
        If \(A\) is an open neighborhood of \(\partial E\) and \(\varphi \in L^p_{\loc}(M)\) for some \(1\leq p \leq \infty\) (resp. \(\varphi \in \CS^0(M)\)), we say that \(E\) has \(L^p\)-variational mean curvature (resp. continuous variational mean curvature).
\end{definition}

In general, the existence of a variational mean curvature does not give any information on the structure or regularity of a set.
In fact, it was shown in \cite{barozzi-gonzalez-tamanini} that any set of finite perimeter in \(\R^n\) has \( L^1\)-variational mean curvature. However, as soon as a set has \(L^n\)-variational mean curvature, its boundary becomes a topological submanifold of \(\R^n\) outside of a set of Hausdorff dimension at most \(n-8\), see \cite{Regularity_for_mean_curvature_Paolini} and \cite{regularity_quasiminimizers_ambrosio_paolini}. This regularity remains valid in our setting, as we show in this section. To start, we provide two-sided density estimates on boundary points.

\begin{proposition}
\label{proposition: two sided density estimates}
  Let \(E\) be a bounded set of finite perimeter admitting a variational mean curvature \(\varphi \in L^n_{\loc}(M)\) in an open set \(A\), 
  and \(B = B_R(x_0)\) a geodesic ball for which \(E \subset \subset B\). Then \(\partial^*E \cap A = \partial E^1\cap A\) and at any \(x \in \partial E^1\cap A\) the following two-sided density estimates hold
  \begin{align}
  \label{formula: two sided density estimates}
      0<
      \frac{C_{iso}(B)^n}{2^nn^n\omega_n} 
      \leq
      \liminf_{r \to 0^+} \frac{\abs{B_r(x) \cap E}}{\abs{B_r(x)}} 
      \leq
      \limsup_{r \to 0^+} \frac{\abs{B_r(x) \cap E}}{\abs{B_r(x)}}
      \leq 
      1- \frac{C_{iso}(B)^n}{2^nn^n\omega_n}<1,
  \end{align}
  where \(C_{iso}(B)\) is the constant from \eqref{formula: local isoperimetric inequality}.\\
  In particular, if \(A\) is an open neighborhood of \(\partial E^1\) then \(E^1\) has \((n-1)\)-dimensional boundary.\\
  Additionally, if \(\varphi \in L^{p}_{\loc}(M)\) for some \(p > n\) we define for all \(0<\varepsilon <1\)  
  \begin{align}
      r_\varepsilon 
      =
      \min\left\lbrace R, (\varepsilon {C_{iso}(B)})^{\frac{p}{p-n}}{C_A(B)^{-\frac{1}{n}}}\left(\norm{\varphi}_{L^{p}(B)} + 1\right)^{-\frac{p}{p-n}}
      \right\rbrace,
  \end{align}
  where \(C_A(B)\) is the Ahlfors constant of \(B\), see \Cref{definition: local geometric constants}, and we follow the convention that \(\frac{p}{p-n}=1\) if \(p = \infty\). Then, for any \(x \in \partial E^1 \cap A\) and any \(0 < r < r_\varepsilon\) it holds that
  \begin{equation}
  \label{formula: two sided estimates}
      \begin{aligned}
      B_r(x) \cap E \subset \subset A \cap B &\implies \abs{B_r(x) \cap E}^{\frac{1}{n}} \geq \frac{(1-\varepsilon)}{2n}C_{iso}(B)r,\\
      B_r(x) \setminus E \subset \subset A \cap B &\implies \abs{B_r(x) \setminus E}^{\frac{1}{n}} \geq \frac{(1-\varepsilon)}{2n}C_{iso}(B)r.
  \end{aligned}
  \end{equation}
\end{proposition}

\begin{proof}
   Let \(B= B_R(x_0)\) be a geodesic ball for which \(E \subset \subset B\), up to substituting \(A\) with \(A \cap B\) we can suppose that \(A\) is bounded and contained inside of \(B\). Observe that a point \(x\in M\) belongs to the topological boundary of \(E^1\) if and only if it satisfies
   \begin{align}
   \label{proof: topological boundary condition}
       \abs{B_r(x) \cap E} > 0 
       \quad \text{and} \quad
       \abs{B_r(x) \setminus E} > 0 
       \quad \text{for all }r>0.
   \end{align}
   In fact, for any given \(r > 0\) at most one of the two conditions above can fail and if the first one fails we have \(x \in \mathrm{int}(E^0)\), while if the second one fails we have \(x \in \mathrm{int}(E^1)\). In particular, this shows that \(\partial^*E \subset \partial E^1\). Suppose then that a point \(x\in A\) satisfies \eqref{proof: topological boundary condition}, we derive two sided density estimates for \(E\) in \(x\), from which it will follow that \(x\notin E^1 \cup E^0\). For all \(0 < r < \delta_{\cap}\), for some \(\delta_{\cap}\) small enough, the intersection \(B_r(x)\cap E\) is compactly contained inside \(B\cap A\) and thus \(E \setminus B_r(x)\) is a valid competitor for \eqref{formula: variational mean curvature}, from which we get 
        \begin{align}
            \Per(E) - \int_{E} {\varphi}d\mu 
            \leq 
            \Per(E \setminus B_r(x)) -\int_{E \setminus B_r(x)} {\varphi}d\mu.
        \end{align}
        By applying the coarea formula to the function \(d_g(x,\, \cdot\,)\), one can see that for a.e. \(r > 0\) it must hold 
        \(\haus^{n-1}(\partial^* B _r \cap \partial ^* E) = 0.\)
        For all such values of \(r>0\), the decomposition \eqref{formula: decomposition of perimeter of difference} gives us
        \begin{align}
            \Per(E \setminus B_r(x))
            = 
            \Per(E; B^0_r(x)) + \Per(B_r(x); E^1) 
            \stackrel{\eqref{formula: De Giorgi theorem}}{=} 
            \Per(E) - \Per(E; B_r(x)^1)  + \Per(B_r(x); E^1).
        \end{align}
        Then, we can use the above to show that for a.e. \(0 < r < \delta_{\cap}\) it holds
        \begin{align}
        \label{proof: density estimates 1}
            \Per(E; B_r(x)^1) -\int_{E \cap B_r(x) } {\varphi}d\mu 
            \leq 
            \Per(B_r(x); E^1). 
        \end{align}
        By applying \eqref{formula: local isoperimetric inequality} in \(B\) to \(E \cap B_r(x)\) and then \eqref{formula: decomposition of perimeter of intersection}, we find that for a.e. \(r > 0\) it holds
        \begin{align}
            C_{iso}(B)\abs{E \cap B_r(x)}^{\frac{n-1}{n}}
            \leq
            \Per (E \cap B_r(x)) 
            {=} 
             \Per(E; B_r(x)^1)+\Per(B_r(x); E^1).
        \end{align}
        We can plug this into \eqref{proof: density estimates 1} to get that
        \begin{align}
        \label{proof: density estimates 2}
            \left(C_{iso}(B) - \norm{{\varphi}}_{L^n(B_r(x)\cap E)}\right) \abs{E \cap B_r(x)}^{\frac{n-1}{n}}
            \leq 2 
            \Per (B_r(x); E^1).
        \end{align}
        Since \(\norm{{\varphi}}_{L^n(B_r(x))} \to 0\) as \(r\to 0^+\), for each \(0 < \varepsilon < 1\) we can find a radius \( \overline{r}_\varepsilon > 0\) such that for all \(0 < r < \overline{r}_\varepsilon\) it holds
        \[
        \norm{{\varphi}}_{L^n(B_r(x)\cap E)} \leq \varepsilon C_{iso}(B).
        \]
        Then, for a.e. \(0 < r <  \min\lbrace \delta_{\cap}, \overline{r}_\varepsilon\rbrace\) the estimate \eqref{proof: density estimates 2} becomes
        \begin{align}
        \label{proof: density estimates 2.5}
           (1-\varepsilon)C_{iso}(B)\abs{E\cap B_r(x)}^{\frac{n-1}{n}}
            \leq 2 \Per (B_r(x); E^1).
        \end{align}
        Setting \(L(r) = \abs{E^1\cap B_r(x)} = \abs{E \cap B_r(x)}\), the coarea formula, combined with \(\abs{\nabla d_g(x,\, \cdot\, )}\leq 1\), shows that \(L'(r) \geq \Per (B_r(x); E^1)\) for a.e. \(r > 0\). So, by integrating \eqref{proof: density estimates 2.5} we find that for all \(0  < r < \min\lbrace \delta_{\cap}, \overline{r}_\varepsilon\rbrace\) it holds
        \begin{align}
        \label{proof: density estimates 3}
            \abs{E \cap B_r(x)}^{\frac{1}{n}} 
            \geq 
            \frac{(1-\varepsilon)}{2n}C_{iso}(B)r.
        \end{align}
        Notice that in order to do this we need to know that \(L(r) > 0\) for all \(r > 0\), which is true in our case because \(x \in \partial E^1\).  It can be checked that \(\abs{B_r(x)} = \omega_nr^n + o(r^n)\) as \(r \to 0^+\), see for example \cite[Corollary 2.11]{gatti26}, so \eqref{proof: density estimates 3} gives us that
        \begin{align}
            \liminf_{r \to 0^+} \frac{\abs{E \cap B_r(x)}}{\abs{B_r(x)}} \geq 
            \frac{C_{iso}(B)^n}{2^nn^n\omega_n} > 0,
        \end{align}
        thus \(x \notin E^0\).\\
        In the same way, there exists \(\delta_\setminus > 0\) such that \(B_r(x) \setminus E \subset \subset A \cap B\) for all \(0 < r <\delta_{\setminus}\), so for these radii we can take \(E\cup B_r(x)\) as a competitor for \eqref{formula: variational mean curvature} and use that \(\abs{B_r(x) \setminus E}>0\) for all \(r > 0\) to derive from \eqref{formula: decomposition of perimeter of difference} and \eqref{formula: decomposition of perimeter of union} that for all \(0 < r < \min\lbrace \delta_\setminus, \overline{r}_\varepsilon\rbrace\) it holds
        \begin{align}
        \label{proof: density estimates 4}
             \abs{B_r(x) \setminus E}^{\frac{1}{n}} \geq 
            \frac{(1-\varepsilon)}{2n}C_{iso}(B)r.
        \end{align}
        From this estimate, it follows that
        \begin{align}
            \limsup_{r \to 0^+} \frac{\abs{B_r(x) \cap E}}{\abs{B_r(x)}} \leq 
            1-\frac{C_{iso}(B)^n}{2^nn^n\omega_n} < 1,
        \end{align}
        and thus \(x \notin E^1\).\\
        
        Suppose now that \(\varphi\in L^{p}_{\loc}(M)\) for some \(p>n\), our goal is to estimate \(\overline{r}_\varepsilon\) explicitly. It follows from \Cref{definition: local geometric constants} and \Cref{remark: geometric constants are finite} that there exists a constant \(C_A(B)>0\) such that for all \(y \in B\) and \(0< r \leq R\), where \(R\) is the radius of \(B\), it holds
        \begin{align}
            C_A(B)^{-1} r^{n} \leq \abs{B_r(y)} \leq C_A(B)r^n.
        \end{align}
        We can use the above inequality to estimate how fast \(\norm{\varphi}_{L^n(B_r(x))}\) converges to \(0\):
        \begin{align}
            \norm{{\varphi}}_{L^n(B_r(x)\cap E)} 
            \leq 
           \norm{\varphi}_{L^{p}(B_r(x)\cap E)}\abs{B_r(x)}^{\frac{p-n}{np}}
            \leq 
            (\norm{\varphi}_{L^{p}(B)} + 1) C_A(B)^{\frac{p-n}{np}}r^{\frac{p-n}{p}}
        \end{align}
        if \(0< r \leq R\), where we follow the convention that \(\frac{p-n}{p}=1\) if \(p = \infty\).
         Then, we have that 
         \begin{align}
             \overline{r}_\varepsilon
             \geq 
             {r}_\varepsilon
             =
              \min\left\lbrace R, (\varepsilon {C_{iso}(B)})^{\frac{p}{p-n}}{C_A(B)^{-\frac{1}{n}}}\left(\norm{\varphi}_{L^{p}(B)} + 1\right)^{-\frac{p}{p-n}}
      \right\rbrace,
         \end{align}
        and thus the density estimates \eqref{proof: density estimates 3} and \eqref{proof: density estimates 4} hold, respectively, for all \(0 < r < \min\lbrace \delta_\cap, {r}_\varepsilon\rbrace\) and all \(0 < r < \min\lbrace \delta_\setminus, r_\varepsilon\rbrace\).
\end{proof}

 By working in local coordinate charts, we can establish regularity for sets with \(L^n\)-variational mean curvature.

\begin{theorem}
    \label{theorem: regularity Theorem for variational mean curvature}
    Let \(E\) be a bounded set of finite perimeter and \(\varphi \in L^{n}_{\loc}(M)\) a variational mean curvature for \(E\) in an open set \(A\). For all \(\alpha \in (0,1)\), \(\partial E^1 \cap A\) is a locally flat \(\CS^{0,\alpha}\)-surface outside of a singular set \(S\) of Hausdorff dimension at most \(n-8\) in the following sense: if \(p \in (\partial E^1\cap A) \setminus S\), there exists an open neighborhood \(U\) of \(p\) in \(M\), a Euclidean ball \( B \subset \R^n\) centered at the origin and a \(\CS^{0,\alpha}\)-homeomorphism \(\phi: U \to B\) which satisfies
        \begin{align}
        \label{formula: locally flat condition}
            \phi(\partial E^1\cap U) = \lbrace x_n = 0\rbrace \cap B, \, \phi (U\cap E^1) = \lbrace x_n <0 \rbrace \cap B, \, \phi(U \setminus \overline{E^1}) = \lbrace x_n >0\rbrace\cap B.
        \end{align}
\end{theorem}
\begin{proof}
    Choose a point \(x \in \partial E^1 \cap A\) and let \(V\subset A\) be an open neighborhood of \(x\) which supports a smooth chart \(\phi_0: V \to B_1^{g_e}\) with \(\phi_0(x) = 0\) and \({\phi_{0}}_*g(0) = g_e\). We identify \(g\) with the pushforward metric \({\phi_0}_*g\), \(\varphi\) with the composition \(\varphi \circ \phi_0^{-1}\) and the set \(E\) with \(\phi_0(E\cap V) \cap B^{g_e}_{1/2}\). Notice that \(E\) is a set of finite perimeter in \((B_1^{g_e}, g)\) because \(\phi_0(E\cap V)\) and \(B^{g_e}_{1/2}\) are sets of finite perimeter in \((B_1^{g_e}, g)\), so \(E\) is also a set of finite perimeter in \((B_1^{g_e}, g_e)\) by \Cref{formula: comparison for total variation measures}, and thus in \((\R^n, g_e)\).
    We aim to prove that there exists a continuous function \(\Lambda:[0,1/2] \to [0,+\infty)\) with \(\lim_{\rho \to 0^+}\Lambda(\rho) = 0\) such that for all \(0 < \rho <1/2\) and all \(B^{g_e}_r(y) \subset B^{g_e}_{\rho}\) it holds
    \begin{align}
    \label{proof: regularity for vmc, euclidean minimal condition}
        \Per_{g_e}(E) \leq \Per_{g_e} (F) + \Lambda (\rho) r^{n-1} \quad \text{for all \(F \subset \R^n\) with \(F\Delta E \subset B^{g_e}_r(y)\)}.
    \end{align}
    In fact, provided that \eqref{proof: regularity for vmc, euclidean minimal condition} is valid, for each \(\delta > 0\) we can find \(0< \overline{\rho} <1/2\) so that \(\Lambda(\overline{\rho})\) is small enough to use \cite[Theorem 1.1, Remark 1.2]{flatness_for_quasimin_Novaga}. These results show that \(\partial E^1\cap B^{g_e}_{\overline{\rho}}\) is \(\delta\)-Reifenberg flat in \(B_{\overline{\rho}}^{g_e}\), in the sense of their Definition 2.2, around each point \(p\) outside of a singular set \(S\) of Hausdorff dimension at most \(n-8\). Then, for \(\delta\) small enough, depending on \(n\) and \(\alpha \in (0,1)\), we can use Reifenberg's Topological Disk Theorem, as stated in \cite[Theorem 1.1]{Reifenberg_with_holes}, to obtain a homeomorphism \(\phi\) from a neighborhood \(U\) of \(p\) into a Euclidean ball which satisfies \eqref{formula: locally flat condition}.\\

    To prove \eqref{proof: regularity for vmc, euclidean minimal condition}, we first observe that it is equivalent to
    \begin{align}
    \label{proof: regularity for vmc, euclidean minimal condition 2}
        \Per_{g_e}(E; B_r^{g_e}(y)) \leq \Per_{g_e} (F; B_r^{g_e}(y)) + \Lambda (\rho) r^{n-1} \quad \text{for all \(F \subset \R^n\) with \(F\Delta E \subset \subset B^{g_e}_r(y)\)}.
    \end{align}
    In fact, when \(F\Delta E \subset \subset B_r^{g_e}(y)\) it holds
    \[
    \Per(E)- \Per(F) = \Per(E; B_r^{g_e}(y)) - \Per(F; B_r^{g_e}(y)),
    \]
    and if \(F\Delta E \subset B_r^{g_e}(y)\), then for all \(\varepsilon>0\) small enough it holds \(F\Delta E \subset \subset B_{r+\varepsilon}^{g_e}(y) \subset B_{\rho+\varepsilon}^{g_e}\), so \eqref{proof: regularity for vmc, euclidean minimal condition} follows from the continuity of \(\Lambda\). Now, fix a radius \(0< \rho < 1/2\), a ball \(B_r^{g_e}(y) \subset B_{\rho}^{g_e}\) and a measurable set \(F \subset \R^n\) with \(F\Delta E \subset \subset B_r^{g_e}(y)\). The variational mean curvature condition \eqref{formula: variational mean curvature} tells us that
    \begin{align}
        \Per_g(E) - \int_E \varphi d\mu_g \leq \Per_g(F) - \int_F \varphi d\mu_g,
    \end{align}
    which is equivalent to 
    \begin{align}
        \Per_g(E; B_r^{g_e}(y)) - \int_{E\cap B_r^{g_e}(y)} \varphi d\mu_g \leq \Per_g(F; B_r^{g_e}(y)) - \int_{F\cap B_r^{g_e}(y)} \varphi d\mu_g,
    \end{align}
    and from this we obtain the estimate 
    \begin{align}
    \label{proof: vmc regularity 1}
         \Per_g(E; B_r^{g_e}(y)) 
         \leq 
          \Per_g(F; B_r^{g_e}(y)) + \int_{E\Delta F} \abs{\varphi} d\mu_g.
    \end{align}
    Since \(g(0) = g_e\), it is possible to find an increasing continuous function \(\lambda(\rho) : [0,1/2] \to [0,+\infty)\) with \(\lambda(0) = 0\) such that \(g\) and \(g_e\) are \(\lambda(\rho)\)-close on \(B_{\rho}^{g_e}\). The combination of \eqref{formula: hausdorff measure comparison} and \eqref{formula: De Giorgi theorem} gives us the following estimates 
    \begin{align}
        (1+\lambda(\rho))^{-n}\mu_{g_e} \resmes B_r^{g_e}(y)
        \leq\
        &\mu_g \resmes B_r^{g_e}(y)  
        \leq
        (1+\lambda(\rho))^n\mu_{g_e} \resmes B_r^{g_e}(y), 
        \\
        (1+\lambda(\rho))^{-(n-1)}\Per_{g_e}(F; B_r^{g_e}(y))
        \leq 
        \ &\Per_{g}(F; B_r^{g_e}(y))
        \leq
         (1+\lambda(\rho))^{n-1}\Per_{g_e}(F; B_r^{g_e}(y)),
    \end{align}
    which we can plug into \eqref{proof: vmc regularity 1} to obtain
    \begin{align}
    \label{proof: vmc regularity 2}
        \Per_{g_e}(E; B_r^{g_e}(y)) 
         \leq 
         (1+\lambda(\rho))^{2(n-1)} \Per_{g_e}(F; B_r^{g_e}(y)) 
         +
         (1+\lambda(\rho))^{2n-1}\int_{E\Delta F} \abs{\varphi} d\mu_{g_e}.
    \end{align}
    Define \(\eta(\rho) = \norm{\varphi}_{L^n(B^{g_e}_\rho, g_e)}\), \(\eta\) is continuous and \(\lim_{\rho \to 0^+} \eta(\rho)= 0\). We can estimate the volume term using H\"{o}lder's inequality
    \begin{align}
        \int_{E\Delta F} \abs{\varphi} d\mu_{g_e}
        \leq 
        \int_{B^{g_e}_r(y)} \abs{\varphi} d\mu_{g_e} 
        \leq
        \norm{\varphi}_{L^n(B^{g_e}_r(y), g_e)} \omega_n^{\frac{n-1}{n}} r^{n-1}
        \leq
        \eta(\rho) \omega_n^{\frac{n-1}{n}} r^{n-1}, 
    \end{align}
    Put \(c_1(\rho) = (1+\lambda(\rho))^{2n-1}\omega_n^{\frac{n-1}{n}}\), we can plug the above inequality into \eqref{proof: vmc regularity 2} to get 
    \begin{align}
        \label{proof: vmc regularity 3}
        \Per_{g_e}(E; B_r^{g_e}(y)) 
         \leq 
         (1+\lambda(\rho))^{2(n-1)} \Per_{g_e}(F; B_r^{g_e}(y)) 
         +
         c_1(\rho) \eta(\rho)r^{n-1}.
    \end{align}
    Next, we want to find an upper bound for the perimeter of \(E\) in \(B^{g_e}_r(y)\). Let \(0 < s < r\) and consider \(G = E \cup B^{g_e}_s(y)\), we observe that it is a valid competitor for \(E\) in \eqref{proof: vmc regularity 3}. We can estimate the perimeter of \(G\) with
    \begin{align}
        \Per_{g_e}(G; B_r^{g_e}(y)) 
        &=
        \Per_{g_e}(G; B_r^{g_e}(y) \setminus \overline{B}_s^{g_e}(y))  + \haus^{n-1}(\partial^*G \cap \partial B_s^{g_e}(y)) 
        \\
        &\leq 
        \Per_{g_e}(G; B_r^{g_e}(y) \setminus \overline{B}_s^{g_e}(y))  + n\omega_{n}s^{n-1} 
        =
        \Per_{g_e}(E; B_r^{g_e}(y) \setminus \overline{B}_s^{g_e}(y))  + n\omega_{n}s^{n-1}, \label{formula: vmc regularity 3.1}
    \end{align}
    and the perimeter of \(E\) with 
    \begin{align}
        \Per_{g_e}(E; B_s^{g_e}(y)) 
        \leq
        \Per_{g_e}(E; \overline{B}_s^{g_e}(y)) 
        =
        \Per_{g_e}(E; B_r^{g_e}(y)) - \Per_{g_e}(E; B_r^{g_e}(y) \setminus \overline{B}_s^{g_e}(y)). \label{formula: vmc regularity 3.2}
    \end{align}
    Define \(\kappa(\rho) = (1+\lambda(\rho))^{2(n-1)} -1\), it is continuous and \(\lim_{\rho \to 0^+}\kappa(\rho) = 0\). We can combine \eqref{formula: vmc regularity 3.1} and \eqref{formula: vmc regularity 3.2} with \eqref{proof: vmc regularity 3} to obtain that 
    \begin{align}
        \Per_{g_e}(E; B_s^{g_e}(y))
        \leq 
        \kappa(\rho)
        \Per_{g_e}(E; B_r^{g_e}(y) \setminus \overline{B}_s^{g_e}(y))  + (1+\kappa(\rho))n\omega_{n}s^{n-1}
        + c_1(\rho) \eta(\rho)r^{n-1}.
    \end{align}
    Put \(c_2(\rho) = (1+\kappa(\rho))n\omega_n + c_1(\rho) \eta(\rho)\), in the limit \(s \to r^-\) we can conclude that 
    \begin{align}
    \label{proof: vmc regularity 3.4}
        \Per_{g_e}(E; B_r^{g_e}(y))
        \leq 
        c_2(\rho) r^{n-1}.
    \end{align}
    Finally, define \(\Lambda:[0,1/2]\to [0,+\infty)\) as \(\Lambda(\rho) = \kappa(\rho)c_2(\rho) + c_1(\rho)\eta(\rho) \), by construction \(\Lambda\) is a continuous function with \(\lim_{\rho \to 0^+} \Lambda(\rho) = 0\). If \(\Per_{g_e}(F; B^{g_e}_r(y)) \leq \Per_{g_e}(E; B^{g_e}_r(y))\) we can plug \eqref{proof: vmc regularity 3.4} into \eqref{proof: vmc regularity 3} to obtain 
    \begin{align}
         \Per_{g_e}(E; B_r^{g_e}(y)) 
         \leq
         \Per_{g_e}(F; B_r^{g_e}(y)) + \Lambda(\rho)r^{n-1}.
    \end{align}
    If \(\Per_{g_e}(E; B^{g_e}_r(y)) \leq \Per_{g_e}(F; B^{g_e}_r(y))\) instead, then the above is trivially true. In conclusion, we have established the validity of \eqref{proof: regularity for vmc, euclidean minimal condition 2} for all \(0<\rho <1/2\) and all \(B^{g_e}_r(y) \subset B_\rho^{g_e}(0)\) for a continuous \(\Lambda\) with \(\lim_{\rho \to 0^+} \Lambda(\rho) = 0\), which concludes the proof.
\end{proof}

When the metric is smooth, we can improve the regularity of the boundary of sets that admit an \(L^{\infty}\)-variational mean curvature through \cite[Theorem 1.3]{huisken_inversemeancurvatureflow_2001}. 

\begin{theorem}
    \label{theorem: smooth regularity for variational mean curvature}
    Assume \(g\) is smooth. Let \(E\) be a bounded set of finite perimeter admitting an \(L^{\infty}\)-variational mean curvature \(\varphi \in L^{\infty}_{\loc}(M)\) in an open set \(A\). Then, \(\partial E^1 \cap A\) is a \(\CS^{1,\alpha}\)-surface for all \(0< \alpha \leq 1/2\) outside of a set of Hausdorff dimension at most \(n-8\).
\end{theorem}

\begin{remark}
    \label{remark: regularity gives variational mean curvature}
    Conversely to \Cref{theorem: smooth regularity for variational mean curvature}, the regularity of  \(\partial E\) can ensure the existence of a regular variational mean curvature for \(E\):
    \begin{enumerate}
        \item If \(g\) is smooth and \(\partial E\) is \(\CS^l\), with \(l \geq 2\), then \(E\) admits a \(\CS^{l-2}\)-variational mean curvature in an open neighborhood of \(\partial E\) (see \cite[Lemma 2.7]{fgp_nota}).
        \item If \((M,g) = (\R^n, g_e)\), any set with \(\CS^{1,\alpha}\)-boundary admits a variational mean curvature in \(L^p(\R^n)\) for all \(1 \leq p < \frac{1+\alpha}{1-\alpha}\) (see \cite[Theorem 1.2]{Variational_mean_curvatures_schmidt_schutt}). 
    \end{enumerate}
\end{remark}

\subsubsection{Distributional mean curvature}\hfill

For smooth metrics, the most widespread weak notion of mean curvature is distributional mean curvature, defined here following \cite[Remark 17.7]{Sets_of_finite_perimeter_Maggi}.

\begin{definition}[Distributional mean curvature]
    \label{definition: distributional mean curvature}
    Assume \(g\) is smooth. The distributional mean curvature of a bounded set of finite perimeter \(E\) is the linear operator \({\H_E}: \Gamma^1_c(TM) \to \R\) defined for any \(X \in \Gamma^1_c(TM)\) by
    \begin{align}
        \ip{\H_E, X} = \int_{\partial^*E} \div_E X d\haus^{n-1},
    \end{align}
    where \(\div_E X = \div X -g(\nu_{\partial^*E}, \nabla_{\nu_{\partial^*E}} X)\) is the tangential divergence of \(X\) on \(\partial ^*E\).
    For every \(1\leq p \leq \infty\), we say that \(E\) has \(L^p\)-distributional mean curvature if there exists a function \(\H \in L^p(\partial^*E, \haus^{n-1})\) such that for any \(X \in \Gamma^1_c(TM)\) it holds
    \begin{align}
    \label{formula: distributional mean curvature}
        \ip{\H_E, X} = -\int_{\partial^*E} g(X, \H\nu_{\partial^*E}) d\haus^{n-1}. 
    \end{align}
    If \(\H \in \CS^0(\partial^*E)\), we say that \(E\) has continuous distributional mean curvature.
\end{definition} 

When \(\partial E\) is \(\CS^2\) the divergence Theorem shows that \(E\) has continuous distributional mean curvature that coincides with its classical mean curvature, while when \(\partial E\) is \(\CS^{1,1}\), then Rademacher's Theorem shows that \(E\) still has \(L^{\infty}\)-distributional mean curvature. However, as soon as \(\partial E\) is only \(\CS^{1,\alpha}\), the distributional mean curvature of \(E\) might not even be a Radon measure.\\

Conversely, the existence of a distributional mean curvature often improves the boundary regularity of the set; a well known example of this mechanism is Allard's regularity Theorem, see \cite[Section 5]{gmt_lectures_simon} for a presentation of it.
A simpler, yet useful example: if a set has \(L^p\)-distributional mean curvature and \(\CS^1\)-boundary, then standard elliptic estimates show that its boundary also has second order Sobolev regularity. We record this fact below for future use, together with an indication about its proof.

\begin{lemma}
\label{lemma: sobolev regularity for C1 + H}
    Assume \(g\) is smooth. Let \(E\) be a bounded set of finite perimeter with \(L^{p}\)-distributional mean curvature, for some \(1<p<\infty\), and \(\CS^1\)-boundary around a point \(x\in \partial E\). Then, \(\partial E\) is a \(\CS^1 \cap W^{2,p}\)-surface around \(x\).
\end{lemma}
\begin{proof}
    Let $\partial E \cap B$ be the graph of a function $u$ for a sufficiently small ambient ball $B= B_r(x)$, so that $u$ is a distributional solution to the quasilinear PDE in a domain of $\mathbb{R}^{n-1}$ of the form
    \[
    -\mathrm{div} A(x, u(x), \nabla u(x)) = f + B(x, u(x), \nabla u(x)),
    \]
    with $f \in L^p$. Then, one shows as usual that, for any chosen direction $e$ the difference quotients $u_h(x) = h^{-1}( u(x + h e) - u(x))$ weakly solve equations of the form
    \[
    - \mathrm{div} (a_h \nabla u_h) = \mathrm{div} B_h.
    \]
    Due to $C^1$ regularity of $u$, the coefficients $a_h$ are uniformly continuous in $h$, while the $B_h$ have $L^p$ bounds that are uniform in $h$. Elliptic estimates (see e.g. \cite[Theorem 1]{auscher-qafsaoui} for a result that is strong enough to cover our situation) then yield a $W^{1, p}$ bound on $u_h$ that is again uniform in $h$. This implies $u \in W^{2, p}$.
\end{proof}

The notions of variational mean curvature and distributional mean curvature are mostly independent of each other. The only link between them is that if a set \(E\) has continuous variational mean curvature \(\varphi\), then it also has continuous distributional mean curvature \(\H = \varphi_{\lvert \partial^*E}\) (see \cite[Remark 17.11]{Sets_of_finite_perimeter_Maggi}). By combining this observation with \Cref{theorem: smooth regularity for variational mean curvature} and \Cref{lemma: sobolev regularity for C1 + H}, we obtain the following regularity statement for sets with variational mean curvature.

\begin{corollary}
    \label{corollary: regularity for continuous variational mean curvature}
    Assume \(g\) is smooth. Let \(E\) be a bounded set of finite perimeter with continuous variational mean curvature. Then, \(E\) has continuous distributional mean curvature and \(\partial E^1\) is a \(\CS^{1,\alpha}\cap W^{2,p}\)-surface for all \(0 < \alpha \leq 1/2\) and all \(1 \leq p < \infty\) outside of a set of Hausdorff dimension at most \(n-8\).
\end{corollary}

\medskip

A consequence of the classical compactness theorem for varifolds is the following compactness result for sets with \(L^p\)-distributional mean curvature.

\begin{proposition}
    \label{proposition: compactness for distributional mean curvature}
    Assume \(g\) is smooth. Let \(E_k\) be a sequence of equibounded sets of finite perimeter converging strictly to a set \(E\). If, for all \(k \in \N\), \(E_k\) has \(L^p\)-distributional mean curvature with \(p>1\) and 
    \begin{align}
        \sup_{k \in \N} \int_{\partial^*E_k} \abs{\H_k}^pd\haus^{n-1} <+\infty, 
    \end{align}
    then \(E\) has \(L^p\)-distributional mean curvature in \(M\) and
    \begin{align}
        \int_{\partial^*E} \abs{\H}^pd\haus^{n-1}
        \leq 
        \liminf_{k \to \infty} \int_{\partial^*E_k} \abs{\H_k}^pd\haus^{n-1}.
    \end{align}
\end{proposition}
\begin{proof}
    Up to passing to a subsequence of \(E_k\), we can suppose that
    \begin{align}
        \lim_{k \to \infty} \int_{\partial^*E_{k}} \abs{\H_{k}}^pd\haus^{n-1} 
        = 
        \liminf_{k \to \infty} \int_{\partial^*E_k} \abs{\H_k}^pd\haus^{n-1}.
    \end{align}
    Since \(E_k \to E\) strictly, the combination of \Cref{theorem: De Giorgi theorem} and Proposition 1.80 of \cite{ambrosiofuscopallara_BVfunctions_2000} tells us that \(\haus^{n-1}\resmes\partial^*E_k \to \haus^{n-1} \resmes \partial^* E\) weakly\(^*\) as measures. Then, we can apply Theorem A.6 of \cite{BPP_monotonicity_formulas}, which is a restatement of Allard's compactness Theorem for the manifold setting, to find that there exists a measurable vector field \(\H: \partial^*E \to TM\) with \(\abs{\H}\in L^p(\partial^*E, \haus^{n-1})\), such that for all \(X \in \Gamma^1_c(TM)\) it holds
    \begin{align}
        \ip{\H_E, X} = -\int_{\partial^*E} g(X, \H) d\haus^{n-1},
    \end{align}
    and 
    \begin{align}
         \int_{\partial^*E} \abs{\H}^pd\haus^{n-1}
        \leq 
        \liminf_{k \to \infty} \int_{\partial^*E_k} \abs{\H_k}^pd\haus^{n-1}.
    \end{align}
    Note that Theorem A.6 of \cite{BPP_monotonicity_formulas} was only stated for \(p = 2\), but its proof works for all \(p > 1\). Lastly, we can use the results of Section 5.8 in \cite{MCF_Brakke}, or in alternative \cite[Theorem 4.8, Remark 4.9]{varifolds_menne}, to show \(\H = \H\nu_{\partial^*E}\) with \(\H \in L^p(\partial^*E, \haus^{n-1})\), which allows us to conclude that \(E\) has \(L^p\)-distributional mean curvature.
\end{proof}

\subsubsection{Outward minimizing sets}

\begin{definition}[Outward minimizing sets]
    \label{definition: outward minimizing set}
    Let \(E \subset M\) be a bounded set of finite perimeter. We say that \(E\) is outward minimizing if for every bounded set \(F \subset M\) such that \(E \subset F\) it holds  \(\Per(E) \leq \Per(F)\). Moreover, \(E\) is strictly outward minimizing if it is outward minimizing and whenever \(\Per(E) = \Per(F)\) for some bounded set \(F\) with \(E \subset F\), it holds \(\abs{F\setminus E} =0\).
\end{definition}

\begin{definition}[Strictly outward minimizing hull]
    \label{definition: strictly outward minimizing hull}
    Let \(E \subset M\) be a bounded set of finite perimeter. The strictly outward minimizing hull \(E^*\) of \(E\) is the measure-theoretic interior of any minimizer of the problem 
    \begin{align}
        \label{equation: minimization problem for the outward minimizing hull}
        \inf \left\lbrace \abs{F}\,|\, E \subset F \subset M \text{ and \(F\) is bounded and strictly outward minimizing} \right\rbrace.
    \end{align} 
\end{definition}

\begin{remark}
    \label{remark: properties of outward mimizing sets/hulls} 
Note that:
    \begin{enumerate}
        \item a countable intersection of bounded and strictly outward minimizing sets is bounded and strictly outward minimizing, therefore the infimum in \eqref{equation: minimization problem for the outward minimizing hull} is actually a minimum whenever the class of competitors is not empty;
        \item the intersection \(F_1 \cap F_2\) of two 
        minimizers \(F_1, F_2\) of \eqref{equation: minimization problem for the outward minimizing hull} is a minimizer. Thus \(F_1 \Delta F_2\) must have zero measure and  \(F_1, F_2\), and \(F_1\cap F_2\) have the same measure-theoretic interior;
        \item if \(F\) is outward minimizing, then \(F^1\) is open by \cite[Proposition 2.5]{Mazzieri_Fogagnolo_Minimising_hulls}.
    \end{enumerate}
    Then, the strictly outward minimizing hull of a set is well-defined, open, and it exists as soon as the set is contained in a bounded and strictly outward minimizing set. In particular, it always exists when \((M,g)\) satisfies a Euclidean isoperimetric inequality, see \cite[Theorem 1.1]{Mazzieri_Fogagnolo_Minimising_hulls}.
\end{remark}

\section{Inverse mean curvature flow for continuous Riemannian metrics}\label{section: inverse}

We generalize the notions of inverse mean curvature flow to \(u \in \BV_{\loc}(M) \cap L^{\infty}_{\loc}(M)\).

\medskip

Fix a candidate solution \(u \in \BV_{\loc}(M) \cap L^{\infty}_{\loc}(M)\). For all  bounded sets of finite perimeter \(K\) with \(\haus^{n-1}\left((K^1\cup \partial^*K)\setminus (M\setminus\overline{\Omega}) \right)=0\) and for all \(v \in \BVL{M}\) we define 
    \begin{align}
         J_u^K(v)  = \lvert Dv \rvert (K^1\cup \partial^*K) + \int_{K^1 \cup \partial^*K} v^* d \lvert Du\rvert.
    \end{align}
We still denote the functional with the symbol $J_u^K$ as it is the natural generalization of \cref{eq:funzionale-caso-lip} to the current weaker setting.

\medskip

In the entire section,
unless otherwise specified, 
    \(\Omega \subset M\) is
a bounded open set of finite perimeter with \((n-1)\)-dimensional boundary.

\begin{definition}[Variational solution to IMCF]
 \label{definition: variational IMCF}
    A nonnegative function \(u \in \BV_{\loc}(M) \cap L^{\infty}_{\loc}(M)\) is a  variational solution to the IMCF of \(\Omega\) if it satisfies the minimization problem
    \begin{align}
    \label{equation: variational IMCF}
        J_u^{K}(u) \leq J^{K}_u(v),
    \end{align}
     for any bounded set of finite perimeter \(K\) with \(\haus^{n-1}\left((K^1\cup \partial^*K)\setminus (M\setminus\overline{\Omega}) \right)=0 \) and all competitors \(v \in \BV_{\loc}(M) \cap L^{\infty}_{\loc}(M) \) such that \(v = u\) a.e. outside \(K\), together with the conditions 
    \begin{equation}
    \label{equation: boundary condition for variational IMCF}
        \left\{ 
        \begin{aligned}
        & u= 0 \quad \text{a.e. in } \Omega,\\
        &\tr^-_{\partial \Omega} u =0, \\
        &\lbrace u < t\rbrace^1 \;\text{bounded for all}\,  t > 0.\\
        \end{aligned}   \right.
    \end{equation}
\end{definition} 

Given an open set \(W\), a function \(u \in \BVL{M}\) is a variational solution { of \eqref{eq:IMCF}} in \(W\) if \eqref{equation: variational IMCF} holds for any bounded set of finite perimeter \(K\) with \(\haus^{n-1}\left((K^1\cup \partial^*K)\setminus W \right)=0 \) and all \(v \in \BVL{M}\) such that \(v = u\) a.e. outside \(K\). Similarly, it is a variational supersolution (resp. subsolution) if it holds only for competitors \(v \geq u\) (resp. \(v \leq u\)) a.e. in \(W\).

\begin{definition}[Pairing solution to IMCF]
\label{definition: pairing IMCF}
    A nonnegative function \(u \in \BV_{\loc}(M) \cap L^{\infty}_{\loc}(M)\) is a  \emph{pairing solution} to the IMCF of \(\Omega\) if there exists a vector field \(z \in \dml(M)\), called the calibration field, such that \(\norm{z}_{\infty} \leq 1\) and the couple \((u,z)\) satisfies 
    \begin{align}
        \div z = \left(z ,Du \right) = \abs{Du} \quad \text{as measures in } M \setminus \overline{\Omega}, \label{formula: calibrated IMCF}
    \end{align}
    together with the conditions
    \begin{equation}
    \label{equation: boundary condition for pairing IMCF}
        \left\{ 
        \begin{aligned}
        & u=0,\,z= 0 \quad \text{a.e. in } \Omega,\\
        &\tr^-_{\partial \Omega} u =0, \\
        &\lbrace u < t\rbrace^1 \;\text{bounded for all}\;  t > 0.\\
        \end{aligned}   \right.
    \end{equation}
\end{definition}

    As before, given an open set \(W\), a function \(u \in \BVL{M}\) is a pairing solution  of \eqref{eq:IMCF} in \(W\) if there exists a vector field \(z \in \dml(M)\) such that \(\norm{z}_{\infty} \leq 1\) and the couple \((u,z)\) satisfies \cref{formula: calibrated IMCF} in \(W\). Similarly, it is a pairing supersolution (resp. subsolution) if 
    \begin{equation}\label{equation: pairing super/sub solutions}
    \div z \le (z,Du) = \abs{Du} \quad \Big(\text{resp. } \div z \ge (z,Du) = \abs{Du}\Big) \quad \text{as measures in } W.
    \end{equation}

\begin{remark}
\label{remark: boundary conditions for weak IMCFs}
We clarify the meaning of the conditions \cref{equation: boundary condition for variational IMCF,equation: boundary condition for pairing IMCF}.

\begin{enumerate}
    \item   The regularity conditions on \(\partial\Omega\) maintain the geometric picture of ``evolving of an \((n-1)\)-dimensional surface'' for our level set flow. Moreover, they ensure that we know the behavior of \(u\) on the whole manifold: the sets \(\Omega, \partial^*\Omega, M \setminus \overline{\Omega}\) form a partition of \(M\) up to an \(\haus^{n-1}\)-null set and the conditions \cref{equation: boundary condition for pairing IMCF,equation: boundary condition for variational IMCF} give information about \(u\) on all three sets. Without the hypothesis that \(\Omega\) has \((n-1)\)-dimensional boundary, the set \(\partial \Omega \setminus \partial^*\Omega\) might even have positive \(\haus^n\)-measure and we would not know anything about the behavior of \(u\) there. 
       \item   The conditions $u=0$ and $z=0$ in the interior of \(\Omega\) are convenient later. In the literature, solutions are taken negative inside \(\Omega\), or defined only outside \(\Omega\) and extended to \(0\) inside when needed \cite{huisken_inversemeancurvatureflow_2001,Mazon_Segura_Non-homogeneus_elliptic_problem_lvlset-IMCF}. 
    \item The condition \(\lbrace u < t\rbrace^1\) bounded for all \( t > 0\) replaces the more intuitive but not well-posed condition 
    \begin{align}
        u(x) \rightarrow+\infty \quad \text{as } d(x, \Omega) \rightarrow+\infty.
    \end{align}
    When a function satisfies this condition, it is \emph{proper}. Under our naming convention, solutions to the IMCF are always proper. The reason behind this choice is that properness is necessary and sufficient for uniqueness, see \cite[Pages 373-374, Theorem 2.2]{huisken_inversemeancurvatureflow_2001} and \cite[Theorem 6.1]{Mazon_Segura_Non-homogeneus_elliptic_problem_lvlset-IMCF}.
\end{enumerate}
   \end{remark}

\subsection{Properties of pairing solutions to the IMCF}\label{subse:proprietàpairing}\hfill

In this section, \(u \in \BVL{M}\) is a pairing solution to the IMCF of \(\Omega\) and \(z \in \dml(M)\) is its corresponding vector field. 

\medskip

We adapt to our setting properties of pairing solutions already established for the Euclidean background in \cite{Mazon_Segura_Dirichlet_problem_related_to_lvlset-IMCF,Mazon_Segura_Non-homogeneus_elliptic_problem_lvlset-IMCF,Cabezas-Rivas_Moll_Solera_Anisotropic_IMCF}: the structure of the measures \(\abs{Du}, (z, Du), \div z\) and the comparison principle, which ensures uniqueness of pairing solutions to the IMCF.

\begin{lemma}
\label{lemma: pairing solutions are DBV}
    Let \(W\) be an open set and  \(v \in \BVL{M}\) a pairing solution of \eqref{eq:IMCF} in \(W\). Then, \(v \in \DBV_{\loc}(W)\).
\end{lemma}
\begin{proof}
 It can be shown by repeating the proof of \cite[Lemma 3.3]{Cabezas-Rivas_Moll_Solera_Anisotropic_IMCF}, using \eqref{formula: decomposition of divergence across rectifiable set}, Theorem \ref{theorem: federer vol'pert in manifolds} \((c)\) and \eqref{formula: decomposition of Anzellotti on Ju} for the restrictions, respectively,  of \(\div z\), \(\abs{Dv}\) and \((z, Dv)\) to \(J_v\).
\end{proof}

\begin{corollary}
\label{corollary: D^ju = 0}
The solution \(u\) belongs to \(\DBV_{\loc}(M)\cap L^{\infty}_{\loc}(M)\).
\end{corollary}
\begin{proof}
    We already know from \Cref{lemma: pairing solutions are DBV} that \(\haus^{n-1}(J_u \cap (M \setminus\overline{\Omega})) = 0\). The first boundary condition in \eqref{equation: boundary condition for pairing IMCF} ensures that \(\abs{Du} \resmes \Omega = 0\), while the combination of the second one, \eqref{formula: trace of Du on rectifiable sets} and \Cref{proposition: traces on boundaries} gives  \(\abs{Du} \resmes \partial \Omega = 0\). From this, we can conclude that \(\haus^{n-1}(J_u \cap (\Omega \cup \partial \Omega))=0\) and thus \(u \in \DBV_{\loc}(M)\).
\end{proof}

Since $u$ has negligible jump set, 
by combining equation \eqref{formula: calibrated IMCF} with \Cref{lem: consequences of D^ju = 0}, we can transfer the properties of \(\abs{Du}\) to the measures \(\div z\) and \((z, Du)\).

\begin{corollary} \label{corollary: consequences of D^ju = 0} For all \(t >0\), for all nondecreasing functions \(f \in \Lip(\R)\) we have
    \begin{enumerate}[label=(\roman*)]
        \item  \(\div z\resmes \lbrace u = t\rbrace = 0 \),
        \item  \((z, D(f\circ u)) = \abs{D(f\circ u)} \quad \text{as measures in }M \setminus\overline{\Omega}\).
    \end{enumerate}
\end{corollary}
\begin{proof}
    The statement \((i)\) follows directly from applying \cref{formula: calibrated IMCF} to the item \((d)\) of \Cref{lem: consequences of D^ju = 0}, noting that \(\haus^{n-1}(\lbrace u = t\rbrace\cap \overline{\Omega})= 0\) due to \(u \in \DBV_{\loc}(M)\) and \eqref{equation: boundary condition for pairing IMCF}. Item \((ii)\) follows from
    \begin{align}
         (z, D(f\circ u)) \overset{\eqref{formula: chain rule for anzellotti pairing in DBV}}{=}  f'(u) (z, Du) \overset{\eqref{formula: calibrated IMCF}}{=}   f'(u) \abs{Du} \overset{\eqref{formula: chain rule in DBV}}{=}  \abs{D(f\circ u)} \quad \text{as measures in }M \setminus\overline{\Omega}.\qedhere
    \end{align}
\end{proof}

 We establish a comparison principle for pairing solutions of IMCF, which gives uniqueness as an immediate consequence.

\begin{proposition}[Pairing comparison]\label{proposition: comparison principle for pairing imcf}
Let \(\varphi_1,\varphi_2 \in L^{\infty}(\partial \Omega)\) with \(\varphi_2 \leq \varphi_1\) \(\haus^{n-1}\)-a.e. in \(\partial \Omega\). Suppose that \(u_1\) (resp. \(u_2\)) is a nonnegative pairing supersolution (resp. subsolution) of \eqref{eq:IMCF} in $M \setminus \overline{\Omega}$ and that for $i=1,2$
    \begin{equation}
    \left\{ 
        \begin{aligned}
        &\tr^-_{\partial \Omega} u_i =\varphi_i, \\
        &\lbrace u_i < t\rbrace^1 \;\text{bounded for all}\;  t > 0,\\
        &\abs{Du_i}^j= 0.
        \end{aligned}   \right.
    \end{equation}
Then \(u_2 \leq u_1\) a.e. in \(M \setminus \overline{\Omega}\).
\end{proposition}
\begin{proof}
 We can replicate the proof of \cite[Theorem 3.6]{Cabezas-Rivas_Moll_Solera_Anisotropic_IMCF} using \eqref{formula: chain rule for anzellotti pairing in DBV} and Corollary \ref{corollary: consequences of D^ju = 0} \((ii)\), whose proof also works for super/subsolutions  of \eqref{eq:IMCF} with negligible jump set.
\end{proof}

 \subsection{Properties of variational solutions to the IMCF}\label{subsection:proprietà-variational}\hfill
 
 Let \(u \in \BVL{M}\) be a variational solution of \eqref{eq:IMCF} in an open set \(W\). We observe that if \(u\) has negligible jump set, then the measure $\lvert Du\rvert \resmes W$ does not see \((n-1)\)-dimensional sets, see \cite[Lemma 3.76]{ambrosiofuscopallara_BVfunctions_2000}, thus for all \(v \in \BVL{M}\) we have  
    \begin{align}
         J_u^K(v)  = \lvert Dv \rvert (K^1\cup \partial^*K) + \int_{K^1} v^* d \lvert Du\rvert.
    \end{align}

\begin{proposition}
    \label{proposition: min is variational solution}
    Let \(W \subset M\) be an open set and \(u\) be a variational solution  of \eqref{eq:IMCF} in \(W\) with negligible jump set. Then, for all \(t > 0\) the function \(u_t=\min\lbrace u, t\rbrace\) is a variational solution of \eqref{eq:IMCF} in \(W\) with negligible jump set.
\end{proposition}
\begin{proof}
    For any \(t > 0\), we can apply \Cref{lem: consequences of D^ju = 0} \((a)\) and \((d)\) to get that \(u_t \in \DBVL{M}\) and that the restriction \(\abs{Du} \resmes \lbrace u = t\rbrace\) is the zero measure. \\
    Let \(K\) be a bounded set of finite perimeter for which \(\haus^{n-1}((K^1\cup\partial^*K) \setminus W)=0\) and $v$ be a competitor for $u_t$ in \Cref{equation: variational IMCF}. 
    Without loss of generality, we can suppose that \(v \leq t\), otherwise we can consider as a better competitor  \(v_t = \min\lbrace v, t\rbrace\): it still holds \(v_t = u_t\) a.e. outside of \(K\) and 
    \begin{align}
        \abs{Dv_t}(K^1\cup \partial^*K) + \int_{K^1} v^*_t d\abs{Du_t} 
        \leq
        \abs{Dv}(K^1\cup \partial^*K) +\int_{K^1} v^* d\abs{Du_t}.
    \end{align}
    The function \(\tilde v := v +(u-t)^+\) belongs to \(\BVL{M}\), again by \Cref{lem: consequences of D^ju = 0} \((a)\), and it coincides with \(u\) a.e. outside of \(K\), so it is a competitor for \(u\) in \eqref{equation: variational IMCF}, hence
    \begin{align}
        \abs{Du}(K^1) +\int_{K^1} u d\abs{Du} 
        \leq
       \abs{D\tilde v}(K^1\cup \partial^*K) + \int_{K^1} \tilde v^* d\abs{Du}.  \label{proof: min(u,t) is sol step 1}
    \end{align}
    From the subadditivity of the total variation and \eqref{formula: chain rule in DBV}
    \begin{align}
        \abs{D\tilde v}
        \leq
        \abs{Dv} + \abs{D(u-t)^+} = \abs{Dv} + \chi_{\lbrace u>t\rbrace}\abs{Du}, \label{proof: min(u,t) is sol step 2}
    \end{align}
    while the fact that \(\abs{Du}\resmes \lbrace u = t\rbrace =0\) combined with \(v \leq t\) gives us 
    \begin{align}
        \int_{K^1} \tilde v^* d\abs{Du} 
        &= 
        \int_{K^1 \cap \lbrace u < t\rbrace} v^* d\abs{Du} + \int_{K^1 \cap \lbrace u > t\rbrace} (v^* + u -t) d\abs{Du}
        \\
        &\leq 
        \int_{K^1 \cap \lbrace u < t\rbrace} v^* d\abs{Du} + \int_{K^1 \cap \lbrace u > t\rbrace} u d\abs{Du}. \label{proof: min(u,t) is sol step 3}
    \end{align}
    Then, we plug \eqref{proof: min(u,t) is sol step 2} and \eqref{proof: min(u,t) is sol step 3} into \eqref{proof: min(u,t) is sol step 1} and obtain 
    \begin{align}
         \abs{Du}(K^1 \cap \lbrace u < t\rbrace)
         +
        \int_{K^1 \cap \lbrace u < t\rbrace} u d\abs{Du}
        \leq
        \abs{Dv}(K^1\cup \partial^*K) +  \int_{K^1 \cap \lbrace u < t\rbrace} v^* d\abs{Du},
    \end{align}
    which, since \(\abs{Du_t} = \chi_{\lbrace u<t\rbrace}\abs{Du}\) by \eqref{formula: chain rule in DBV}, translates into
    \begin{align}
      \abs{Du_t}(K^1) +\int_{K^1} u_t d\abs{Du_t} 
        \leq
       \abs{Dv}(K^1 \cup \partial^*K) +\int_{K^1} v^* d\abs{Du_t}.
     \qedhere \end{align}
  \end{proof}

We aim for a comparison theorem in the spirit of \cite[Uniqueness Theorem 2.2 (i)]{huisken_inversemeancurvatureflow_2001}. However, their proof relies crucially on the minimizers of \cref{eq:funzionale-caso-lip}  being continuous functions. We can replace this property with the request that the jump sets of the minimizers are negligible, but we still need to carefully rework the steps of their proof in our setting.

\begin{proposition}[Local comparison of variational solutions]
\label{proposition: comparison principle for the variational imcf}
    Let \(u_1,u_2 \in \BVL{M}\) be, respectively, a {nonnegative}  variational supersolution and a variational subsolution of \eqref{eq:IMCF} in an open set \(W \subset M\), with negligible jump sets. Suppose that \(\lbrace u_2 > u_1 \rbrace\) is bounded with finite perimeter and satisfies 
    \begin{align}
        \label{equation: comparison principle condition}
        \haus^{n-1}((\lbrace u_2 > u_1\rbrace^1 \cup \partial^*\lbrace u_2 > u_1\rbrace) \setminus W) = 0.
    \end{align}
    Then \(u_2(x) \leq u_1(x)\) at \(\haus^{n-1}\)-a.e. \(x \in W.\)
\end{proposition}
\begin{proof}
   Notice that it is enough to prove that \(u_2 \leq u_1\) a.e. in \(W\), as this implies also that  \( u_2 \leq u_1\) for \(\haus^{n-1}\)-a.e. point in \(W\) since \(u_1\) and \(u_2\) have negligible jump sets.\\

Fix \(\varepsilon > 0\) and assume that \(u_1\) is an \(\varepsilon\)-strict supersolution  of \eqref{eq:IMCF} in \(W\): 
    \begin{align}
    \label{equation: variational supersolution equation}
         \abs{Du_1}(K^1) + \int_{K^1} u_1d\abs{Du_1} + \varepsilon\int_{K^1} (v^*-u_1)d\abs{Du_1}
        \leq \abs{Dv}(K^1\cup \partial^*K) + \int_{K^1} v^* d\abs{Du_1}.
    \end{align}
for any bounded set \(K\) with finite perimeter and  \(\haus^{n-1}((K^1 \cup \partial^*K) \setminus W)=0\) and 
for all competitors \(v \in \BVL{M}\) such that \(v \geq u_1\) a.e. in \(W\) and \(v = u_1\) a.e. outside of \(K\).

\medskip

Take \(K = \lbrace u_2 > u_1\rbrace \). By \Cref{lem: consequences of D^ju = 0} \((a)\), \((u_2-u_1)^+\) belongs to \(\BVL{M}\)  and it is zero outside of \(K\), hence \(v_1= u_1 + (u_2-u_1)^+ = u_2 + (u_2-u_1)^-\) is a competitor of $u_1$ for \cref{equation: variational supersolution equation}.
Similarly, \(v_2= u_2 - (u_2-u_1)^+\) is a competitor of $u_2$ for \eqref{equation: variational IMCF}.

 Moreover, since both \(u_1\) and \(u_2\) have negligible jump set we also have \(\abs{D(u_2-u_1)}^j=0\). Then, we can apply \Cref{lem: consequences of D^ju = 0} \((a)\) to \((u_2-u_1)^+\) to show that \(\abs{D(u_2-u_1)^+}^j =0\) and \eqref{formula: chain rule in DBV} to \(( u_2 - u_1)^-\) to obtain the estimate
    \begin{align}
        \abs{Dv_1} 
        \leq
        \abs{Du_2} + \abs{D(u_2-u_1)^-}
        = 
        \abs{Du_2} + \chi_{\lbrace u_2<u_1\rbrace} \abs{D(u_2-u_1)}.
    \end{align}
    In other words, we have shown that \(v_1\) has negligible jump set and
    \begin{align}
        \abs{Dv_1}\resmes \lbrace u_2 \geq u_1\rbrace \leq \abs{Du_2} \resmes \lbrace u_2 \geq u_1\rbrace.
    \end{align}
    Since \(\lbrace u_2 > u_1\rbrace^1 \subset \lbrace u_2 \geq u_1\rbrace\) up to an \(\haus^{n-1}\)-negligible set, 
    \begin{align}
        \abs{Dv_1} (K^1 \cup \partial^* K) 
        = 
        \abs{Dv_1}(K^1)
        \leq 
        \abs{Du_2}(K^1).
    \end{align}
    Then, by plugging \(v_1\) into \cref{equation: variational supersolution equation} and noticing that \(v_1 = u_2\) on \(K^1\), we can conclude that
    \begin{align}
        \abs{Du_1}(K^1) + \int_{K^1} u_1d\abs{Du_1} + \varepsilon\int_{K^1} (u_2-u_1)d\abs{Du_1} 
        \leq 
        \abs{Du_2}(K^1) + \int_{K^1} u_2 d\abs{Du_1}.
    \end{align} 

    \medskip
    
    Next, we show that this inequality holds with \(K\) in place of \(K^1\). Since \(u_1, u_2 \in \DBV_{\loc}(M)\), it holds that
    \[
    \haus^{n-1}\left(\lbrace u_2 > u_1\rbrace \cap \lbrace u_2 > u_1\rbrace^0\right) = 0,
    \]
    so \(K \subset K^1 \cup \partial^*K\) and we obtain
    \[
    \abs{Du_i}(K \setminus K^1) \leq \abs{Du_i}(\partial^*K) = 0.
    \] 
    On the other hand, \(K^1 \setminus K = \lbrace u_2 > u_1 \rbrace^1 \setminus \lbrace u_2 >u_1\rbrace\subset \lbrace u_2 =u_1\rbrace\), thus 
    \begin{align}
        \int_{K} (u_2-u_1)d\abs{Du_1}
        =
        \int_{K^1 \cap K} (u_2-u_1)d\abs{Du_1}
        =
        \int_{K^1} (u_2-u_1)d\abs{Du_1},
    \end{align}
    and we can apply \Cref{lem: consequences of D^ju = 0} \((d)\) to get
    \begin{align}
        \abs{\left(\abs{Du_1}  - \abs{Du_2}\right)\resmes(K^1 \setminus K)} 
        \leq 
        \abs{D(u_1-u_2)} \resmes (K^1 \setminus K) \leq \abs{D(u_1-u_2)} \resmes \lbrace u_1 = u_2 \rbrace = 0.
    \end{align}
    This allows us to conclude that
    \begin{align}
        \abs{Du_1}(K) -\abs{Du_2}(K)
        =
        \abs{Du_1}(K \cap K^1) -\abs{Du_2}(K^1 \cap K)
        =
        \abs{Du_1}(K^1) -\abs{Du_2}(K^1).
    \end{align}
    To sum up, by taking \(v_1 = u_1 + (u_2-u_1)^+\) as a test function for \(u_1\) in \eqref{equation: variational supersolution equation}  we find the estimate 
    \begin{align}
        \abs{Du_1}(K) + \int_{K} u_1d\abs{Du_1} + \varepsilon\int_{K} (u_2-u_1)d\abs{Du_1} 
        \leq 
        \abs{Du_2}(K) + \int_{K} u_2 d\abs{Du_1}. \label{proof: variational uniqueness estimate 1}
    \end{align}
    Similarly, by taking \(v_2 = u_2 -(u_2-u_1)^+\) as a test function for \(u_2\) we find the estimate
    \begin{align}   
       \abs{Du_2}(K)+ \int_{K} u_2 d\abs{Du_2} \leq \abs{Du_1}(K) + \int_{K} u_1d\abs{Du_2}. \label{proof: variational uniqueness estimate 2}
    \end{align}
   Combining \eqref{proof: variational uniqueness estimate 1} and \eqref{proof: variational uniqueness estimate 2}, we get 
    \begin{align}
        \int_{K} (u_2-u_1)d\abs{Du_2} - (1-\varepsilon) \int_{K} (u_2-u_1)d\abs{Du_1}
        \leq 0. \label{proof: variational uniqueness estimate 3}
    \end{align}

\medskip
    
To proceed, we refine this estimate. For almost all \( s \geq 0 \) the set \(K_s = \lbrace u_2>u_1+s\rbrace\)  is bounded, has finite perimeter and satisfies \(\haus^{n-1}((K^1_s \cup \partial ^*K_s) \setminus W) = 0\) since \((K^1_s \cup \partial ^*K_s )\subset (K^1 \cup \partial ^*K)\). For all such \(s \geq 0\), we can take \(v_s = u_1 + (u_2-s-u_1)^+ \) as a test function in \eqref{equation: variational IMCF} for \(u_1\) and reasoning as we did before for \eqref{proof: variational uniqueness estimate 1} we obtain
    \begin{align}
        \abs{Du_1}(K_s)
        +
        \int_{K_s} u_1 d\abs{Du_1} 
        \leq 
        \abs{D u_2}(K_s) 
        + 
        \int_{K_s} (u_2 -s) d\abs{Du_1}
        \quad 
        \text{for a.e. }s\ge 0.
    \end{align}
    After integrating this estimate over all \(s \geq 0\) and manipulating its terms, we get
    \begin{align}
        \int_{-\infty}^{+\infty} \int_M  \chi_{\lbrace u_2 -u_1 > s > 0\rbrace} d\abs{Du_1} ds 
        \leq
        \int_{-\infty}^{+\infty} 
        \left(
        \int_M\chi_{\lbrace u_2 -u_1 > s > 0\rbrace}\left(
       d\abs{Du_2} + (u_2 - u_1 -s) d\abs{Du_1}\right)
        \right)ds.
    \end{align}
    Since the integrands are nonnegative, we can apply the Fubini-Tonelli Theorem to find
    \begin{align}
        \int_{\lbrace u_2>u_1\rbrace} (u_2-u_1) d\abs{Du_1}
        \leq
        \int_{\lbrace u_2>u_1\rbrace} (u_2-u_1)d\abs{D u_2} 
        + 
        \int_{\lbrace u_2>u_1\rbrace} \frac{(u_2-u_1)^2}{2}  d\abs{Du_1} .\label{proof: variational uniqueness estimate 4}
    \end{align}

\medskip
    
    Now we can plug \eqref{proof: variational uniqueness estimate 4} into \eqref{proof: variational uniqueness estimate 3} and get
    \begin{align}
        \int_K -\frac{(u_2 - u_1)^2}{2}  d\abs{Du_1} + \varepsilon\int_K (u_2 - u_1)d\abs{Du_1} \leq 0.
    \end{align}
    If \(u_2  \leq \varepsilon + u_1\) a.e.\,in \(W\), the above inequality tells us that \(\abs{Du_1}(K) = 0\), which can be plugged back into \eqref{proof: variational uniqueness estimate 2} to show that \(\abs{Du_2}(\lbrace u_2 > u_1\rbrace) = 0\) as well. In particular, we also obtain \(\abs{D(u_2-u_1)}(K)=0\), which can be combined with \eqref{formula: general coarea formula} to find
    \begin{align}
        0 
        = 
        \abs{D(u_2-u_1)}(K) 
        =
        \int_{-\infty}^{+\infty} \Per(K_s; K ) ds
        = 
        \int_0^{+\infty } \Per(K_s; K)ds.
    \end{align}
    By  \Cref{lem: consequences of D^ju = 0} \((c)\), we have that \(u_2-u_1 = s\) for \(\haus^{n-1}\)-a.e. point in \(\partial^*K_s\) and for almost all \(s \geq 0 \), so the essential boundaries \(\partial^*K_s\) are contained inside \(K\), up to an \(\haus^{n-1}\)-negligible set, and we can apply Theorem \ref{theorem: De Giorgi theorem} to show that
    \begin{align}
        \Per (K_s)
        =
        \haus^{n-1}(\partial^*K_s) 
        =
        \haus^{n-1}(\partial^*K_s \cap K) 
        =
        \Per(K_s; K) 
        = 
        0
        \quad \text{ for a.e. }s\geq 0.
    \end{align}
    All \(K_s\) are contained inside a bounded region of \(M\), so we can apply the local isoperimetric inequality \eqref{formula: local isoperimetric inequality} to see that we must also have \(\abs{K_s} = 0\) for a.e. \(s \geq 0\), hence by approximation also \(\abs{K} = \abs{\lbrace u_2 > u_1\rbrace} = 0\) and we can conclude that \(u_2 \leq u_1\) a.e. in \(W\).\\
    
    Now we drop the assumption that \(u_2 \leq \varepsilon + u_1\) a.e.\,in \(W\). If \(\abs{\lbrace u_2 > u_1 \rbrace} > 0\), we can find a constant \(c > 0\) such that the function \(\tilde{u}_2 = u_2 - c \) satisfies \(\tilde{u}_2  \leq  \varepsilon + u_1\) a.e.\,on \(W\), \(\abs{\lbrace \tilde{u}_2 > u_1 \rbrace} > 0\) and this set has finite perimeter. Since \(\tilde{u}_2\) is still a subsolution of \eqref{eq:IMCF} in \(W\), this would contradict what we just proved, so we must have \(\abs{\lbrace u_2 >u_1\rbrace} = 0\).\\
    
    Now we drop the assumption that \(u_1\) is a strict supersolution, as defined in \eqref{equation: variational supersolution equation}. Still, for all \(0 < \varepsilon < 1\) the function \(u_1^{\varepsilon} = {u_1}/(1-\varepsilon)\) is a strict supersolution  of \eqref{eq:IMCF} in \(W\). We can always find a constant \(0 \leq c_{\varepsilon } \leq \varepsilon\) such that the set \(K_{\varepsilon}:=\lbrace u_2 > u_1^{\varepsilon} + c_{\varepsilon} \rbrace \) has finite perimeter, and, since \(K_{\varepsilon} \subset \lbrace u_2 > u_1 \rbrace \), it also holds that \(K_{\varepsilon}\) is a bounded set with \(\haus^{n-1}((K_{\varepsilon}^1 \cup \partial^*K_\varepsilon) \setminus W)= 0\). Then, we can apply the previous step to \(u_1^{\varepsilon}\) and \(u_2\) to show that \(u_2 \leq u_1^{\varepsilon} +c_{\varepsilon}\) a.e.\,on \(W\) and finally obtain \(u_2 \leq u_1\) a.e. on \(W\) as \(\varepsilon \rightarrow 0^+\).
\end{proof}

The main interest of the local comparison lies in the following global comparison principle, which guarantees the uniqueness of variational solutions with negligible jump set.

\begin{proposition}
    \label{corollary: uniqueness for variational imcf} 
    Let \(\Omega_2\) be a bounded open set with finite perimeter and \((n-1)\)-dimensional boundary, let \(U\) be a bounded open set with \(\Omega_2 \subset U\) and let \(u_2\) be a nonnegative variational solution of \eqref{eq:IMCF} on \(U \setminus \overline{\Omega}_2\) with negligible jump set and 
    \begin{equation}
        \left\{ 
        \begin{aligned}
        & u_2 = 0 \quad \text{a.e. in } \Omega_2,\\ 
        &\tr^-_{\partial \Omega_2} u_2 =0. \label{formula: uniqueness bdry condition}\\
        \end{aligned}   \right.
    \end{equation}
    For any open set \(\Omega_1 \subset \Omega_2\) and any nonnegative variational solution \(u_1\) of \eqref{eq:IMCF} on \(U \setminus\overline{\Omega}_1\) with negligible jump set and any \(t > 0\) for which \(\lbrace u_1 < t \rbrace^1 \subset \subset U\), it holds \(u_2 \leq u_1\) at \(\haus^{n-1}\)-a.e. point on \(\lbrace u_1 <t\rbrace\). 
\end{proposition}

\begin{proof}
    For all \(s >0\), define \(E_{1,s} = \lbrace u_1 < s\rbrace^1\) and \(E_{2,s}=\lbrace u_2 < s\rbrace^1\) and \(W = U \setminus \overline{\Omega}_2\). If \(W = \emptyset\), then \(u_2 = 0 \leq u_1\) at \(\haus^{n-1}\)-a.e.\,in \(U\) because of \eqref{formula: uniqueness bdry condition}. Suppose then that \(W \neq \emptyset\), since \(\Omega_1 \subset \Omega_2\) both \(u_1\) and \(u_2\) are solutions of \eqref{eq:IMCF} in \(W\), but we cannot directly apply Proposition \ref{proposition: comparison principle for the variational imcf} because the condition \eqref{equation: comparison principle condition} might not be satisfied. To make up for this, we define for all \(\delta > 0\) the functions \(u_2^{\delta} = \min\lbrace u_2,t \rbrace - \delta\), which, by Proposition \ref{proposition: min is variational solution}, are still solutions of \eqref{eq:IMCF} in \(U \setminus \overline{\Omega}_2\) with negligible jump set.\\
    
    Since \(u_2^{\delta} \leq t-\delta\), we have \(\lbrace u_2^{\delta}\geq u_1\rbrace \subset \overline{E_{1,t}} \setminus E_{2,\delta/2}\), so \(\lbrace u_2^{\delta} > u_1\rbrace\) is bounded. Observe also that for almost all \(\delta > 0\) the set \( \lbrace u_2^{\delta} > u_1\rbrace  = \lbrace \min\lbrace u_2,t\rbrace -u_1 > \delta \rbrace \) has finite perimeter by \Cref{theorem: coarea formula}, so in order to apply Proposition \ref{proposition: comparison principle for the variational imcf} we need the condition \eqref{equation: comparison principle condition} to be satisfied for such values of \(\delta > 0\).
   Up to an \(\haus^{n-1}\)-negligible set, \Cref{lem: consequences of D^ju = 0} \((c)\) gives us the following inclusions
   \begin{align}
       \lbrace u_2^\delta > u_1\rbrace^1 \cup \partial^*\lbrace u_2^\delta > u_1\rbrace 
       \subset
       \lbrace u_2^\delta \geq u_1\rbrace 
       \subset \overline{E_{1,t}} \setminus E_{2,\delta/2}.
   \end{align}
    From the combination of \eqref{formula: uniqueness bdry condition} and the regularity of \(\Omega_2\), we also have that \(\overline{\Omega}_2 \subset E_{2,\delta/2} \) for all \(\delta >0\), up to an \(\haus^{n-1}\)-negligible set, so 
    \begin{align}
    \haus^{n-1}\left(\left(\lbrace u_2^\delta > u_1\rbrace^1 \cup \partial^*\lbrace u_2^\delta > u_1\rbrace\right)  \setminus W \right)
        &\leq 
        \haus^{n-1}\left(( \overline{E_{1,t}} \setminus E_{2,\delta/2}) \setminus W \right)
        \\
        &\leq 
        \haus^{n-1}\left( \overline{E_{1,t}} \setminus U \right)
        +
        \haus^{n-1}\left( \overline{\Omega}_2 \setminus E_{2,\delta/2}\right)
        = 
        0.
    \end{align}
    We can now apply \Cref{proposition: comparison principle for the variational imcf} to \(u_1\) and \(u_2^\delta\) for almost all \(\delta > 0\) to show that \(u_2^\delta \leq u_1\) \(\haus^{n-1}\)-a.e. on \(W\), from which we deduce, as \(\delta\to0^+\), that \(\min\lbrace u_2,t\rbrace \leq u_1 \) \(\haus^{n-1}\)-a.e. on \(W\). Then, since \(u_2 = 0\) \(\haus^{n-1}\)-a.e. in \(\overline{\Omega}_2\), we conclude that \(u_2 \leq u_1\) \(\haus^{n-1}\)-a.e. on \(\lbrace u_1 < t\rbrace\).
\end{proof} 

\begin{corollary}
    \label{corollary: uniqueness of the variational IMCF}
    A solution to the variational IMCF of \(\Omega\) with negligible jump set is unique. 
\end{corollary}
\begin{proof}
    Suppose that \(u_1, u_2 \in \DBVL{M}\) are solutions to the variational IMCF of \(\Omega\). Since \(\lbrace u_i < t\rbrace^1\) is bounded for all \(t > 0\), we can find an increasing sequence of bounded open sets \(\lbrace U_k\rbrace_{k \in \N}\) that exhaust \(M\) and satisfy \(\lbrace u_1 <k\rbrace^1 \cup \lbrace u_2 < k \rbrace^1 \subset \subset U_k\) for all \(k \in \N\). Then, we can apply \Cref{corollary: uniqueness for variational imcf} on each of the \(U_k\) to find that \(u_1 = u_2\) at \(\haus^{n-1}\)-a.e. point in \(M\).
\end{proof}

\subsection{Equivalence of the two formulations}\label{section:equivalence}\hfill

A natural question at this stage is whether the two formulations are equivalent,  and if they are implied by the formulation of \cite{huisken_inversemeancurvatureflow_2001}. We begin addressing this in the following lemma.
 \begin{lemma}
     \label{Lemma: pairing implies variational}
     Let \(W\) be an open set and $u$ a pairing solution of \eqref{eq:IMCF} in $W$. Then, $u$ is a variational solution of \eqref{eq:IMCF} in $W$ with \(u \in \DBV_{\loc}(W)\).
 \end{lemma}
 \begin{proof}
 The fact that \(u \in \DBV_{\loc}(W)\) was already established in \Cref{lemma: pairing solutions are DBV}, so we only need to prove that \eqref{formula: calibrated IMCF} implies \eqref{equation: variational IMCF} in \(W\).  Let $K$ and $v$ be a set and a competitor in \eqref{equation: variational IMCF} for the open set \(W\). Combining  \eqref{formula: calibrated IMCF}  with the fact that $\abs{Du}$ and $\div z$ are absolutely continuous with respect to \(\haus^{n-1}\), we get 
     \begin{align}
         \int_{K^1 \cup \partial^*K} v^*d\abs{Du} 
         = 
         \int_{K^1 \cup \partial^*K} v^* d(\div z).
     \end{align}
 This equality allows us to apply Gauss-Green formula \eqref{gauss green formula con traccia esterna} to get
 \begin{align}
     \int_{K^1 \cup \partial^*K} v^*d\abs{Du} + \int_{K^1 \cup \partial^*K} d(z, Dv) 
     =
     -\int_{\partial^*K} \tr^-_{\partial^*K}v [z,\nu_{\partial^*K}]^- d \haus^{n-1}, \\
      \int_{K^1 \cup \partial^*K} u^*d\abs{Du} + \int_{K^1 \cup \partial^*K} d(z, Du) 
      =
      -\int_{\partial^*K} \tr^-_{\partial^*K} u [z,\nu_{\partial^*K}]^- d \haus^{n-1}.
 \end{align}
Since \(u = v\) a.e. outside \(K\), the exterior traces \(\tr^-_{\partial^*K}u, \tr^-_{\partial^*K}v\) coincide \(\haus^{n-1}\)-a.e. on \(\partial^*K\) by \Cref{proposition: traces on boundaries}, so the two boundary integrals are the same and we have equality of the two left-hand sides. Thanks to  \eqref{formula: calibrated IMCF}, the size condition on the field $z$ and \cref{formula: estimate for anzellotti pairing measure} we conclude
     \begin{align}
          &\int_{K^1 \cup \partial^*K} u^*d\abs{Du} + \int_{K^1 \cup \partial^*K} \abs{Du}    \overset{\eqref{formula: calibrated IMCF}}{=}  \int_{K^1 \cup \partial^*K} u^*d\abs{Du} + \int_{K^1 \cup \partial^*K} d(z, Du)\\
          =  &\int_{K^1 \cup \partial^*K} v^*d\abs{Du} + \int_{K^1 \cup \partial^*K} d(z, Dv) \leq \int_{K^1 \cup \partial^*K} v^*d\abs{Du} + \int_{K^1 \cup \partial^*K} d\abs{Dv}.\qedhere
     \end{align}
\end{proof}

When the metric is smooth, we show that a weak solution \(u\) to the IMCF in the sense of \cite{huisken_inversemeancurvatureflow_2001} is also a pairing solution, and thus a variational solution by Lemma \ref{Lemma: pairing implies variational}.

\begin{lemma}
    \label{lemma: HI solutions are pairing}
    Assume that \(g\) is smooth. Let \(W\) be an open set with \(\CS^1\) boundary and \(u\in\CS(\overline{W}) \cap  \Lip_{\loc}(W)\) a minimizer of \eqref{eq:funzionale-caso-lip} in \(W\).
    Then, the function \(u\) extended to \(0\) outside \(W\) is a pairing solution of \eqref{eq:IMCF} in \(W\).
\end{lemma}
\begin{proof}
    To start, we can apply \cite[Lemma 2.3.4]{Kai_thesis} (see also its Definition 2.3.1) to find a vector field \(z \in \dml(W)\) with \(\norm{z}_\infty \leq 1\) such that 
    \begin{align}
        \div z = g(z, \nabla u)\mu = \abs{\nabla u} \mu \quad \text{as measures on }W. 
    \end{align}
    Since \(u\in \Lip_{\loc}(W)\), it is straightforward to check that \(\abs{\nabla u} \mu = \abs{Du}\) and \(g(z, \nabla u)\mu = (z, Du)\), so the pair \((u,z)\) satisfies \eqref{formula: calibrated IMCF} on \(W\). To see that \(u\) is a pairing solution to the IMCF on \(W\), we only need to show that \(u\) can be extended to a function in \(\BVL{M}\) and \(z\) to a vector field in \(\dml(M)\).
    We can use that \(\partial W\) is \(\CS^1\) to apply \cite[Lemma 2.2.2 (i)]{Kai_thesis} and obtain that for all bounded open sets \(V \subset W\) it holds \(u \in \BV(V)\). Then, we can apply \cite[Theorem 3.87]{ambrosiofuscopallara_BVfunctions_2000} in local coordinate charts to show that the function 
    \begin{equation}
        \tilde u 
        = 
        \left \lbrace
        \begin{aligned}
            u \quad &\text{on }W,\\ 
            0 \quad &\text{on }M \setminus \overline{W},\\ 
        \end{aligned}
        \right.
    \end{equation}
    is an extension of \(u \in \BVL{M}\). Notice that \(u \in \CS(\overline{W})\) ensures that \(\tilde u\) is locally bounded. 
    For the vector field \(z\), on any bounded open set \(V \subset W\) we can combine \(\div z = \abs{Du}\) on \(W\) and \(u \in \BV(V)\) to show that \(z \in \dm(V)\). Then, for all such \(V\) with \(\CS^1\)-boundary \cite[Corollary 3.10]{gatti26} shows that the vector field 
    \begin{equation}
         z_V  =
        \left \lbrace
        \begin{aligned}
            z \quad &\text{on }V,\\
            0 \quad &\text{on }M \setminus\overline{V},
        \end{aligned}
        \right.
    \end{equation}
    belongs to \(\dm(M)\). Consider now the vector field
    \begin{equation}
         \tilde z  =
        \left \lbrace
        \begin{aligned}
            z \quad &\text{on }W,\\
            0 \quad &\text{on }M \setminus\overline{W}.
        \end{aligned}
        \right.
    \end{equation}
    Since \(\partial W\) is \(\CS^1\), for any bounded open set \(U \subset M\) we can find a bounded open set \(V \subset W\) with \(\CS^1\)-boundary such that \(W \cap U = V \cap U\). Then, on \(U\) it holds that \(\tilde z = z_V\) and thus \(\tilde z \in \dm(U)\). From the generality of \(U\), we can conclude that \(\tilde z \in \dml(M)\), which concludes the proof.
\end{proof}

On the one hand, in view of \Cref{Lemma: pairing implies variational} any pairing solution to the IMCF of $\Omega$ is also a variational solution with negligible jump set. On the other hand, variational solutions to the IMCF of $\Omega$ with negligible jump set are unique by \Cref{corollary: uniqueness of the variational IMCF}. Hence, if we consider only variational solutions of this type, the two formulations are equivalent as soon as a pairing solution exists. 

\medskip

From now on, we always work with pairing solutions and use the variational formulation when convenient. For simplicity, we also drop the adjective pairing/variational and we refer to $u$ simply as a solution to the IMCF. When we consider solution in the sense of \cite{huisken_inversemeancurvatureflow_2001}, the hypotheses of \Cref{lemma: HI solutions are pairing} are always satisfied and thus we can treat them  as pairing solutions.

\subsection{Properties of the sublevel sets}\label{subsection_proprietà-livelli}
We generalize
to our setting useful properties of sublevel sets of solutions.

\begin{tcolorbox}[
colframe=black!10!white,
colback=black!10!white]
Given a solution \(u\) to the IMCF of \(\Omega\),  we denote its sublevel sets with the symbols \(E_t= \lbrace u < t\rbrace^1\) and \(G_t = \lbrace u\leq t\rbrace^1\) for all \(t > 0\), and \(G_0 = \lbrace u \leq 0\rbrace^1\).
\end{tcolorbox}

As a geometric consequence of the properness of the solution $u$, almost every sublevel set \(G_t\) and \(E_t\) has finite perimeter.
In fact, for each \(t > 0\) we can find a radius \(R(t) > 0\) such that \(G_t \subset \subset B_t := B_{R(t)}(p_0)\), for some fixed \(p_0 \in \Omega\), then use that \(u \in \BV( B_t)\) together with the coarea formula to write 
\begin{align}
    \int_0^t \Per(G_s)ds  = \int_0^t \Per(G_s; B_t)ds \leq  \int_0^{+\infty} \Per(G_s; B_t)ds = \abs{Du}(B_t) < + \infty.
\end{align}
The same argument works for \(E_t\) as well.
We now promote the result to \emph{all} sublevel sets.

\begin{proposition}\label{proposition: finite perimeter for all level sets and other stuff}
For all \(t > 0\), the following holds
    \begin{enumerate}
        \item \(G_t\) has finite perimeter, 
        \begin{align}
            \label{equation: z is normal to Gt}
            \abs{D\chi _{G_t}} = - (z, D\chi_{G_t}) \quad \text{as measures,\quad and\;}[z, \nu_{\partial^* G_t}]^{\pm}=-1;
        \end{align}
        \item \(E_t\) has finite perimeter,  
        \begin{align}
            \label{equation: z is normal to Et}
            \abs{D\chi _{E_t}} = - (z,D\chi_{E_t}) \quad \text{as measures,\quad and\;}[z, \nu_{\partial^*E_t}]^{\pm}=-1;
        \end{align} 
     \end{enumerate}
     Moreover, \(G_0\) has finite perimeter and for all \(t > 0\) we have
     \begin{equation}
     \label{formula: exponential growth of perimeter}
        \Per(E_t) = \Per(G_t) = e^t\Per(G_0).
    \end{equation}
\end{proposition}
\begin{proof}
Taking into account all the adaptations of the BV theory to our setting developed in \cite{gatti26}, the claims can be proven as in \cite[Theorem 4.6]{Mazon_Segura_Non-homogeneus_elliptic_problem_lvlset-IMCF} and \cite[Corollary 4.8]{Mazon_Segura_Non-homogeneus_elliptic_problem_lvlset-IMCF}. Note that the identities for the normal traces of \(z\) are a consequence of \eqref{formula: De Giorgi theorem} and \eqref{formula: decomposition of Anzellotti on Ju}.
\end{proof}

\begin{remark}
    \label{remark: consequences of finite perimeter and properness}
    Combining \Cref{proposition: finite perimeter for all level sets and other stuff} \((a)\) and \Cref{lem: consequences of D^ju = 0} \((c)\), 
    \[
    \haus^{n-1}(\partial ^*G_s \cap \partial ^* G_t) = 0 \quad \text{for all \(0 \leq s < t\).}
    \]  
    Then, the generalized surfaces \(\partial^*G_t\) are different for all \(t \geq 0\) and the intersection of two of them is contained in an \(\haus^{n-1}\)-null set. By Proposition \ref{proposition: finite perimeter for all level sets and other stuff} \((b)\), this is also true for \(E_t\). 
\end{remark}

We can replicate the proofs of \cite[Proposition 8.3, Proposition 8.6, Corollary 8.8]{Cabezas-Rivas_Moll_Solera_Anisotropic_IMCF} to show that the sublevel sets of a solution to the IMCF enjoy minimization properties.

\begin{proposition}
    \label{proposition: level sets of imcf are minimal points}
    For all \(s \geq 0\), for all \(t > 0\),
  \begin{enumerate}
      \item the sublevel sets \(G_s\) and \(E_t\) are minimizers of 
    \begin{align}
    \label{formula: level set functional}
       \mathcal{J}_u(F) = \Per(F) - \abs{Du}(F),
    \end{align}
    among all bounded sets \(F\) with \(\Omega \subset F\); 
    \item the sublevel set \(G_s\) is strictly outward minimizing;
    \item the sublevel set \(E_t\) is outward minimizing;
    \item it holds \(E_t^* = G_t\). Furthermore, \(\Omega^* = G_0\).
  \end{enumerate}  
\end{proposition} 

By combining the previous proposition and \Cref{remark: properties of outward mimizing sets/hulls} \((c)\) we obtain that the sublevel sets \(G_s\) and \(E_t\) are open for all \(t\geq 0\) and all \(s >0\).

\subsection{Improved regularity}\label{section:regularity-extra}

In this subsection, we study how the regularity of the solution or the level sets improves when we assume additional regularity for the metric, the initial set, or the solution itself. First, we prove that when the metric is smooth and the initial set is regular, the solution to the IMCF is continuous up to the boundary.

\begin{proposition}
    \label{proposition: local approximation and regularity for C1 boundary} 
    Suppose that \(g\) is smooth, \(\Omega\) has \(\CS^1\)-boundary and that there exists a solution \(u\) to the IMCF of \(\Omega\). Then, there exists an open set \(U\) with \(\overline{\Omega}\subset \subset U\) such that \(u \in \CS^0(U)\).
\end{proposition}

\begin{proof}
    Fix \(t > 0\) and let \(W\) be a bounded open set with smooth boundary such that \(E_t \subset \subset W\).
    In order to prove the statement, we replicate the construction from the proof of \cite[Theorem 2.8]{BPP_monotonicity_formulas}, to which we refer for its details. First, they construct another smooth manifold \(M_t\), which can be roughly described as \(M_t = W \cup (\partial W \times [0, +\infty))\), and another smooth Riemannian metric \(g_t\) such that \(g = g_t\) on \(W\), \(g_t\) is a cone metric on \(\partial W \times [\delta, +\infty)\) for some \(\delta >0\) and \(G_0\) is still strictly outward minimizing in \((M_t,g_t)\). In particular, the strictly outward minimizing hull of \(\Omega\) in \((M_t, g_t)\) is still \(G_0\). For more details on the construction of \((M_t, g_t)\), we also refer to the proof of Theorem 4.1 in \cite{properness_IMCF_kaixu}.\\
    
    Then, they find a decreasing sequence of real numbers \(1 <p_k \leq 2\) with \(p_k \to 1\), an increasing sequence of real numbers \(m_k >0\) with \(m_k \to +\infty\), an increasing sequence of open sets \(A_k\) with smooth boundary exhausting \(M_t\) and a sequence of functions \(w_k \in \CS^0(M_t) \cap \CS^{1,\alpha}_{\loc}(A_k \setminus \overline{\Omega})\) satisfying
    \begin{equation}
        \left\lbrace
        \begin{aligned}
            \Delta_{p_k} w_k &= \abs{\nabla w_k}^{p_k} \quad \text{on }A_k \setminus \overline{\Omega},\\
            w_k &= 0 \quad \text{on }\overline{\Omega},\\
            w_k &= m_k \quad \text{on } M_t \setminus \overline{A}_k.\\
        \end{aligned}
        \right.
    \end{equation}
    The sequence \(w_k\) converges locally uniformly on \(M_t \setminus\overline{\Omega}\) to a function \(w \in \CS^0(M_t) \cap \Lip_{\loc}(M_t \setminus\overline{\Omega})\) that is a solution in \((M_t,g_t)\) to the IMCF of \(\Omega\). Notice that \Cref{lemma: HI solutions are pairing} also shows that \(w \in \BV_{\loc}(M)\), since in this case \(w\) is already equal to \(0\) on \(\overline{\Omega}\).\\

    To be precise, in \cite{BPP_monotonicity_formulas} the authors assume that \(\partial \Omega\) is \(\CS^{1,1}\) and use \cite[Proposition 3.3]{kotschwar_ni_p_harmonic_estimates} to show that \(w_k\) converges locally uniformly to \(w\) on all of \(M_t\). However, we can use \cite[Theorem 1.1]{kotschwar_ni_p_harmonic_estimates} locally in \(M_t \setminus\overline{\Omega}\) instead to show that \(w_k\) converges locally uniformly to \(w\) on \(M_t \setminus\overline{\Omega}\) and the boundary estimates on page 373 of \cite{WIMCF_from_anyset_Moser} to obtain that \(w\) still extends continuously up to the boundary. We observe that to ensure that these boundary estimates work at all points in \(\partial \Omega\) we need it to be at least \(\CS^1\) in regularity.\\

    Next, consider the extension \(u_t\) of \(u\) on \(M_t\) given by 
    \begin{equation}
        u_t = 
        \left\lbrace
        \begin{aligned}
            \min\lbrace u,t \rbrace \quad &\text{on }W,\\
            t \quad &\text{on } M_t \setminus\overline{W}.
        \end{aligned}
        \right.
    \end{equation}
    By \Cref{lem: consequences of D^ju = 0} \((a)\) we have \(u_t \in \DBV_{\loc}   (M_t) \cap L^{\infty}(M_t)\) and
    \begin{align}
        \abs{D^{g_t} u_t} = \chi_{E_t} \abs{D^g u}.
    \end{align}
    Since \(g_t = g\) on \(W\), by \Cref{proposition: min is variational solution} the function \(u_t\) is a solution of \eqref{eq:IMCF} in \((W \setminus \overline{\Omega},g_t)\), so we can use \Cref{corollary: uniqueness for variational imcf} to establish that \(w \leq u_t = u\) at \(\haus^{n-1}\)-a.e. point on \(E_t\). To proceed, we claim that \(\lbrace w \leq 0\rbrace \subset \subset W\). If this holds true, then by continuity and properness of \(w\) there exists \(0 < s < t\) for which \(\overline{\Omega} \subset \subset \lbrace w < s\rbrace \subset \subset  W\) and we can use \Cref{corollary: uniqueness for variational imcf} again to obtain \(u_t \leq w\) at \(\haus^{n-1}\)-a.e. point on \(\lbrace w < s\rbrace\). Then, \(u = w\) at \(\haus^{n-1}\)-a.e. point on the open set \(U = \lbrace w < s \rbrace\), hence \(u = w\) there since \(u\) is already the approximately continuous representative of its \(L^1_{\loc}\)-equivalence class. In conclusion, we proved that \(u\in \CS^0(U)\) for the open set \(U\) which compactly contains \(\Omega\).\\

    Lastly, we need to prove the claim \(\lbrace w \leq 0\rbrace \subset \subset W\). Since \(\Omega^* = G_0 \subset E_t \subset \subset W\), it is enough to prove that \(w(x) > 0\) for any \(x \in M \setminus\overline{\Omega^*}\). If there were a point \(x \in M_t \setminus\overline{\Omega^*}\) with \(w(x) = 0\), we could choose a ball \(B_r(x) \subset M_t \setminus\overline{\Omega^*} \) and combine \(\abs{\nabla w} \in L^{\infty}(B_r(x))\) and \Cref{proposition: level sets of imcf are minimal points} \((a)\), as we did to prove \eqref{formula: two sided estimates}, and find a constant \(c > 0\) such that for all \(s > 0\) it holds 
    \begin{align}
        \abs{\lbrace w < s\rbrace \cap B_r(x)} \geq cr^n.
    \end{align}
    This would contradict the \(L^1\)-convergence of \(\lbrace w< s\rbrace\) to \(\lbrace w \leq 0\rbrace^1 = \Omega^{*, g_t} = \Omega^*\).
  \end{proof}

With some additional work, in the previous proof one could also show that the extension \(u_t\) is a solution to the IMCF on \((M_t \setminus\overline{\Omega}, g_t)\) and thus also obtain that \(u = w\) on \(E_t\). From this, it would follow that \(u\) is locally Lipschitz on \(M \setminus \overline\Omega\). We do not pursue this approach because, in Section 4, we derive the same local Lipschitz regularity result with lower regularity assumptions on \(\Omega\) and using a different and simpler proof.\\

As it was shown in \cite[Pages 368-371]{huisken_inversemeancurvatureflow_2001}, the regularity of the level sets of a solution \(u\) to the IMCF comes from the combination of the Lipschitz regularity of \(u\) and its minimization properties. In fact, minimizing \eqref{eq:funzionale-caso-lip} yields that the sublevel sets have \(L^{\infty}\)-variational mean curvature, as we already saw in \Cref{proposition: level sets of imcf are minimal points}, and \(L^{\infty}\)-distributional mean curvature, both equal to \(\abs{\nabla u}\). Then, one can use \Cref{theorem: smooth regularity for variational mean curvature} and \Cref{lemma: sobolev regularity for C1 + H} to show that \(\partial E_t\) and \(\partial G_s\) are \(\CS^{1,\alpha}\cap W^{2,p}\) surfaces. We make this reasoning rigorous in the following proposition, under slightly more general hypotheses.

\begin{proposition}
    \label{proposition: level set regularity in smooth metrics}
     Assume that \(g\) is smooth and that there exists a solution \(u \in W^{1,1}_{\loc}(M) \cap L^{\infty}_{\loc}(M) \cap \Lip_{\loc}(M \setminus\overline{\Omega})\) to the IMCF of \(\Omega\). Then, there exists \(T \geq 0\) such that for all \(t > T\) the boundary \(\partial E_t\) is a \(\CS^{1,\alpha}\cap W^{2,p}\)-surface for all \(0 < \alpha \leq 1/2\) and \(1 \leq p < \infty\) outside of a singular set of Hausdorff dimension at most \(n-8\), \(E_t\) has \(L^{\infty}\)-distributional mean curvature and
    \begin{align}
    \label{formula: H = nabla u from weak initial data}
        \H = \abs{\nabla u} \quad \text{\(\haus^{n-1}\)-a.e. on \(\partial E_t\) for a.e. \(t > T\).}
    \end{align}
    The same holds for \(G_t\) for all \(t > T\). If \(u\) is also continuous, then \(T = 0\).
\end{proposition} 
\begin{proof}
    We prove the statement for the \(E_t\), the same strategy works for the \(G_t\) as well.
    Fix any bounded open set \(V \subset M \) such that \( \Omega \subset \subset V \). Since  \(u \in L^{\infty}(V)\) we know that there exists a constant \(C > 0\) such that \(u \leq C/2\) a.e. in \(V\). By continuity of \(u\) on \(V \setminus\overline{\Omega}\), it must hold that \(V \subset \lbrace u < C \rbrace^1 = E_{C}\). In particular, \(\Omega \subset \subset E_{C}\) and \(T = \inf\lbrace t > 0\, \lvert \, \Omega \subset \subset E_t\rbrace <+\infty\), notice that clearly \(T = 0\) if \(u \in \CS^0(M)\).
    For any pair of times \(T< t_1 < t_2<+\infty\), we can find an open neighborhood \(W \subset \subset M \setminus\overline{\Omega}\) of \(\lbrace t_1 <u < t_2\rbrace\) and, since \( u \in \Lip (W) \), the combination of \Cref{proposition: level sets of imcf are minimal points} \((a)\) and \Cref{theorem: smooth regularity for variational mean curvature} tells us that for all \(t\in (t_1,t_2)\) the boundary \(\partial E_t\) is a \(\CS^{1,\alpha}\)-surface for all \(0 < \alpha \leq 1/2\) outside of a singular set of Hausdorff dimension at most \(n-8\). Moreover, we can repeat the arguments at page 370 of \cite{huisken_inversemeancurvatureflow_2001}, together with the observations at the start of page 371, which show that for all \(t\in (t_1, t_2)\) the set \(E_t\) has \(L^{\infty}\)-distributional mean curvature and \eqref{formula: H = nabla u from weak initial data} holds.
    From the generality of the pair \(t_1< t_2\), we get that for all \(t > T\) the boundary \(\partial E_t\) has the required regularity, \(E_t\) has \(L^{\infty}\)-distributional mean curvature and \eqref{formula: H = nabla u from weak initial data} holds. Finally, \Cref{lemma: sobolev regularity for C1 + H} yields the claimed \(W^{2,p}\) regularity for \(\partial E_t\) for all \(t > T\).
\end{proof}

\begin{remark}
    \label{remark: regularity of the level sets}
    The $\CS^{1,\alpha}\cap W^{2,p}$ regularity of \(\partial E_t\) allows for a weak definition of second fundamental form \(h\) and, when \(n=3\), for a weak definition of Euler characteristic \(\chi(E_t)\) and the use of the Gauss-Bonnet Theorem. For details on this, see \cite[Pages 402-403]{huisken_inversemeancurvatureflow_2001}.
\end{remark}

When \(g\) is continuous and \(u\in W^{1,n}_{\loc}(M)\), we can still obtain regularity of the sublevel sets of \(u\)  through \Cref{proposition: two sided density estimates} and \Cref{theorem: regularity Theorem for variational mean curvature} since the sublevel sets have variational mean curvature \(\abs{\nabla u}\).

\begin{proposition}
    \label{proposition: regularity in the sobolev case}
    Suppose there exists a solution \(u \in W^{1,n}_{\loc}(M)\cap L^{\infty}_{\loc}(M)\) to the IMCF of \(\Omega\). Then for all \(t \geq 0\) and for all \(s > 0\) the sublevel sets \(G_t\) and  \(E_s\) have \((n-1)\)-dimensional boundary. Moreover,  for all \(0 < \alpha < 1\), \(\partial E_s\cap (M \setminus\overline{\Omega})\) and \( \partial G_{t} \cap (M \setminus\overline{\Omega})\) are locally flat \(\CS^{0, \alpha}\)-surfaces outside of a singular set of Hausdorff dimension at most \(n-8\). 
\end{proposition}
\begin{proof}
   We only prove the statement for the sets \(E_s\), the proof for the \(G_t\) is analogous.\\
   Fix \(s > 0\). Since \(u \in W^{1,n}_{\loc}(M)\), Proposition \ref{proposition: level sets of imcf are minimal points} \((a)\) tells us that \(\abs{\nabla u} \in L^n_{\loc}(M)\) is a variational mean curvature for \(E_s\) in \(M \setminus\overline{\Omega}\), so \(\partial^*E_s \cap (M\setminus\overline{\Omega}) = \partial E_s \cap (M \setminus\overline{\Omega})\) by \Cref{proposition: two sided density estimates} and the regularity of \(\partial E_s \cap (M\setminus\overline{\Omega})\) comes from \Cref{theorem: regularity Theorem for variational mean curvature}. As observed after \Cref{proposition: level sets of imcf are minimal points}, \(E_s\) is an open set, so to prove that \(E_s\) has \((n-1)\)-dimensional boundary it is only left to check that \(\partial ^*E_s \cap \partial \Omega = \partial E_s \cap \partial \Omega\) up to a set of null \(\haus^{n-1}\) measure. For any \(x \in \partial E_s \cap \partial \Omega\), we can use \Cref{proposition: level sets of imcf are minimal points} \((a)\) to compare \(E_s\) with \(E_s \cup B_r(x)\) and repeat the computations from the proof of \Cref{proposition: two sided density estimates} to find
   \begin{align}
       \liminf_{r\rightarrow 0^+} \frac{|B_r(x) \setminus E_s|}{|B_r(x)|} \geq 
       C.
   \end{align}
   On the other hand, we can combine the fact that \(\Omega\) has \((n-1)\)-dimensional boundary with Proposition 5.6 \((b)\) of \cite{gatti26} and \Cref{theorem: federer vol'pert in manifolds} to see that 
   \[
   \haus^{n-1}(\partial \Omega \setminus \Omega^{1/2}) \leq \haus^{n-1}(\partial\Omega \setminus J_{\chi_\Omega}) = \haus^{n-1}(\partial^* \Omega \setminus J_{\chi_{\Omega}}) = 0.
   \]
   Then, for \(\haus^{n-1}\)-a.e. \(x \in \partial E_s\cap \partial \Omega\) it must hold 
   \begin{align}
       \liminf_{r\rightarrow 0^+} \frac{|B_r(x) \cap E_s|}{|B_r(x)|} 
       \geq 
       \lim_{r\rightarrow 0^+} \frac{|B_r(x) \cap \Omega |}{|B_r(x)|}
       = \frac{1}{2},
   \end{align}
   and by combining the two density estimates above with the local relative isoperimetric inequality \eqref{formula: relative isoperimetric inequality} we obtain that for \(\haus^{n-1}\)-a.e. \(x \in \partial E_s \cap \partial \Omega\) it holds
   \begin{align}
       \liminf_{r\rightarrow 0^+} \frac{\haus^{n-1}(B_r(x) \cap \partial^*E_s)}{r^{n-1}}
       \stackrel{\eqref{formula: De Giorgi theorem}}{=}
       \liminf_{r\rightarrow 0^+} \frac{\Per(E_s; B_r(x))}{r^{n-1}} > 0.
   \end{align}
   Note that we also used, implicitly, that \(\abs{B_r(x)} = \omega_nr^n + o(r^n)\) for small \(r >0\). We know from Theorem \ref{theorem: De Giorgi theorem} that \(\haus^{n-1}(\partial^*E_s) <+\infty\), so we can use statement \(2.10.19 (4)\) in \cite{GMT_Federer} to show that for \(\haus^{n-1}\)-a.e. \(x \in M \setminus \partial^* E_s\) it must hold
    \begin{align}
       \lim_{r\rightarrow 0^+} \frac{\haus^{n-1}(B_r(x)\cap \partial^* E_s)}{r^{n-1}} = 0.
   \end{align}
   Hence, \(\haus^{n-1}((\partial E_s \setminus\partial^*E_s) \cap \partial \Omega) = 0\) and we can conclude that \(\haus^{n-1}(\partial E_s \setminus \partial^*E_s)=0\).
\end{proof}

\section{Existence of solutions}\label{section:existence} 

Along a sequence of locally uniformly bounded metrics, we can find uniform bounds in \(L_{\loc}^{\infty}\) for a sequence of solutions to the IMCF by constructing artificial interior barriers.

\begin{theorem}
    \label{theorem: uniform estimate along a sequence} 
    Let \(\lbrace g_k\rbrace_{k \in \N}\) be a sequence of smooth Riemannian metrics locally uniformly close to \(g\) and \(\lbrace \Omega_k \rbrace_{k \in\N}\) a sequence of open bounded sets with \(\CS^{1,1}\)-boundary and \(\text{int}\left(\bigcap_{k \in \N} \Omega_k\right)\neq \emptyset\). For all \(k \in \N\) suppose that \(u_k \in \Lip_{\loc}(M)\) is a solution to the IMCF of \(\Omega_k\) in \((M,g_k)\) in the sense of \cref{eq:IMCF,eq:funzionale-caso-lip}.
    Then for any bounded open set \(U \subset M\) there exists a constant \( \kst_U > 0\) such that \( u_k \leq \kst_U\) on \(U\) for all \(k \in \N\).
\end{theorem}

\begin{proof}
By hypothesis, there exists an open set \(V \subset \subset \text{int}\left(\bigcap_{k \in \N} \Omega_k\right)\). Without loss of generality, we assume that there exists a smooth chart \(\phi : V \to B^{g_e}_1(0)\) and we use \(\phi\) to identify \(V\) with \(B^{g_e}_1(0)\). 
For \(k \in \N\), we alter the metric \(g_k\) inside \(V\) to obtain the smooth metric \(\tilde{g}_k\) defined by
    \begin{align}
        \tilde{g}_k(x) = \eta(\abs{x}) g_e + (1-\eta(\abs{x}))g_k(x),
    \end{align}
    where \(\abs{x} = d_{g_e}(x, 0)\) and \(\eta \in \CS^{\infty}(\R)\) satisfies
    \begin{equation}
        0\leq \eta \leq 1, 
        \quad 
        \eta (t) = 1 \quad \text{for \(t \in (-\infty, 3/4]\)}, 
        \quad 
        \eta(t) = 0 \quad \text{for \(t \in [1,+\infty)\)}. 
    \end{equation}
    Since \(g_k = \tilde g_k\) outside \(V\), \(u_k\) is a solution to the IMCF of \(\Omega_k\) in \((M, \tilde{g}_k)\).  Then, by \cite[Theorem 3.1]{huisken_inversemeancurvatureflow_2001} there exists a solution \(\tilde u_k \in \Lip_{\loc}(M)\) to the IMCF of \({B}^{g_e}_{1/4}(0)\) in \(\left(M, \tilde{g}_k\right)\). Since \(u_k\) and \(\tilde{u}_k\) are, respectively, solutions to the IMCF of \(\Omega_k\) and \({B}^{g_e}_{1/4}(0)\) in \((M,\tilde{g}_k)\), we can use \Cref{corollary: uniqueness for variational imcf} to show that \(u_k \leq \tilde u_k\) on \(M\).\\
    
    Next, we want to exploit the Euclidean region of the metrics \(\tilde g_k\) to find a uniform upper bound for the \(\tilde u_k\) on \(B^{g_e}_{1/2}(0)\). Let \(\sigma_1, \sigma_2 \in \Lip(\R)\) be defined by  
    \begin{equation}
        \sigma_1(t) = 
        \left\lbrace
        \begin{aligned}
            1/4 \quad &\text{for }t\in (-\infty, 1/4],\\
            t \quad &\text{for }t\in [1/4, 3/4],\\
            3/4 \quad &\text{for }t\in [3/4, +\infty),\\
        \end{aligned}
        \right. 
        \quad 
         \sigma_2(t) = 
        \left\lbrace
        \begin{aligned}
            4 \quad &\text{for }t\in (-\infty, 1/4],\\
            1/t \quad &\text{for }t\in [1/4, 1/2],\\
            3/t - 4 \quad &\text{for }t\in [1/2, 3/4],\\
            0 \quad &\text{for }t\in [3/4, +\infty),\\
        \end{aligned}
        \right.
    \end{equation}
    and consider 
    \begin{align}
        v(x) = 
        \left\lbrace
        \begin{aligned}
            (n-1) \log (4\sigma_1(\abs{x})) \quad &\text{for }x\in \overline{B}^{g_e}_{3/4}(0),\\
            (n-1)\ln(3) \quad &\text{for }x\in M \setminus {B}^{g_e}_{3/4}(0),\\
        \end{aligned}
        \right. 
        \quad 
         z(x) = 
        \left\lbrace
        \begin{aligned}
            {\sigma_2(\abs{x}) x} \quad &\text{for }x\in \overline{B}^{g_e}_{3/4}(0),\\
            0 \quad  &\text{for }x\in M \setminus {B}^{g_e}_{3/4}(0).\\
        \end{aligned}
        \right.
    \end{align}
    Since \(\tilde g_k = g_e\) on \(\overline{B}^{g_e}_{3/4}(0)\), it follows that \(v \in \Lip(M, \tilde g_k)\) and \(z \in \dm(M, \tilde g_k)\) for all \(k \in \N\). By construction, for all \( x \in B^{g_e}_{1/2}(0) \setminus \overline{B}^{g_e}_{1/4}(0)\) it holds that
    \begin{align}
        v(x) = (n-1) \log(4\abs{x}), \quad z(x) = \frac{x}{\abs{x}},
    \end{align}
    and a quick computation shows that \(v\) is a pairing solution of \eqref{eq:IMCF} in \(B^{g_e}_{1/2}(0) \setminus \overline{B}^{g_e}_{1/4}(0)\) with calibration field \(z\). Then, we can use \Cref{corollary: uniqueness for variational imcf} to show that \(\tilde u_k \leq v \leq (n-1)\log 3\) on \(B^{g_e}_{1/2}(0)\) for all \(k \in \N\).\\

     Suppose now that \(U \subset M\) is a bounded, connected, open set for which \(V \subset U\). By construction, the metrics \(\tilde{g}_k\) are still locally uniformly bounded, so we can use \Cref{corollary: uniform harnack estimate} on the compact, connected set \(K = \overline{U \setminus B^{g_e}_{1/2}(0)}\) to conclude that for all \(k \in \N\) it holds 
        \begin{align}
            \max_K \tilde u_k 
            \leq 
            \kst_H(K) + \min_K \tilde u_k
            \leq
            \kst_H(K) + \min_{\partial {B}^{g_e}_{1/2}(0)} \tilde u_k \leq \kst_H(K) + (n-1)\log 3=\kst_U.
        \end{align}
        For a general open set \(U\), we simply define 
             \begin{align}
                 \kst_U= \inf \left\lbrace \kst_{U'} \, \lvert \, U' \subset M\text{ is bounded, connected, open and } U \cup V \subset U' \right\rbrace.
             \end{align}
        Since \(M\) is connected, this class of open sets is always nonempty, and thus \(\kst_U <+\infty\).
\end{proof}

We prove a compactness result for  solutions to the IMCF. 
We consider a sequence of smooth metrics \(g_k\) and a sequence of sets \(\Omega_k\) that approximate \(g\) and \(\Omega\), respectively, then we extract a solution \(u\) to \cref{formula: calibrated IMCF} in \((M \setminus \overline{\Omega},g)\) from a sequence of solutions \(u_k\) to the IMCF of \(\Omega_k\) in $(M,g_k)$. The function \(u\) might not be a solution to the IMCF of \(\Omega\) because the boundary conditions \cref{equation: boundary condition for pairing IMCF} are only partially satisfied: the solution is not necessarily proper. Our proof strategy is based on \cite[Theorem 5.1]{Mazon_Segura_Non-homogeneus_elliptic_problem_lvlset-IMCF} and \cite[Theorem 5.1]{Cabezas-Rivas_Moll_Solera_Anisotropic_IMCF}.

\begin{theorem}
\label{theorem: compactness theorem}
   Let \(\lbrace g_k\rbrace_{k \in \N}\) be a sequence of smooth Riemannian metrics on \(M\) converging locally uniformly to \(g\), and \(\lbrace \Omega_k \rbrace_{k \in\N}\) a sequence of equibounded open sets with \(\CS^{1,1}\)-boundary and \(\text{int}\left(\bigcap_{k \in \N} \Omega_k\right)\neq \emptyset\), which converge strictly in \((M,g)\) to \(\Omega\). Suppose also that for all \(k \in \N\) there exists a pairing solution \(u_k \in \Lip_{\loc}(M)\) to the IMCF of \(\Omega_k\) in \((M,g_k)\), with calibration field \(z_k \in \dml(M)\).
    Then, there exist a function \(u \in \DBVL{M} \) and a vector field \(z \in \dml(M)\) with \(\norm{z}_{\infty} \leq 1\) which satisfy 
    \begin{equation}\label{formula: soluzione come misura}
        \div z = (z, Du) = \abs{Du} \quad \text{ as measures in } M \setminus \overline{\Omega},
    \end{equation}
    and the initial conditions for \(\Omega\)
    \begin{equation}\label{formula: solo bordo no propria}
        \left\{ 
        \begin{aligned}
        & u,z= 0 \quad \text{a.e. in } \Omega,\\
        &\tr^-_{\partial \Omega} u =0.
        \end{aligned}   \right.
    \end{equation}
    Up to a subsequence, we have
    \begin{equation}\label{formula: convergenze u}
        u_k \rightarrow u\quad \text{in } L^q_{\loc}(M)  \text{ for all \(1 \leq q < \infty\), pointwise \(\mu_g\)-a.e. and weakly in }\BV_{\loc}(M),
    \end{equation}
    \begin{equation}\label{formula: convergenza z}
        z_k \rightarrow z\quad \text{weakly\(^*\) in } L^\infty_{\loc}(M),
    \end{equation}
    \begin{equation}
        \label{formula: weak convergence of total variations}
        \abs{Du_k}_k \to \abs{Du} \quad \text{weakly\(^*\) as measures on }M \setminus\overline{\Omega}.
    \end{equation}
\end{theorem}

\begin{proof}
  
 \(\mathbf{\underline{Step \, 1}}: Finding  \ u \in \BVL{M} \;together\, with \;  \cref{formula: convergenze u}.\)\\
By \Cref{theorem: uniform estimate along a sequence}, for any bounded, open set \(U\) there exists a constant \(\kst_U > 0\) such that
    \begin{align}
        u_k \leq \kst_U \quad \text{on \(U\) for all }k \in \N.
    \end{align}
    Let \(\varphi \in \CS^{\infty}_c(M)\) be a cutoff function for \(U\) satisfying 
    \begin{equation}
        \left\{ 
        \begin{aligned}
         0 \leq \varphi \leq 1 \quad &\text{in } M,\\
         \varphi = 1 \quad &\text{in } U.  
        \end{aligned}   \right.
    \end{equation}
    Recalling that \(u_k = 0\) in the open set \(\Omega_k\), we can estimate
    \begin{align}
        \abs{Du_k}(U)
        \stackrel{\eqref{formula: comparison for total variation measures}}{\lesssim} 
        \abs{Du_k}_k(U)
        = 
        \abs{Du_k}_k(U \setminus\overline{\Omega}_k)
        \leq 
        \int_{M \setminus \overline{\Omega}_k}\varphi d\abs{Du_k}_k
        \stackrel{\eqref{formula: calibrated IMCF}}{=}
        \int_{M \setminus \overline{\Omega}_k}\varphi d(\div_k z_k). 
    \end{align}
    Let \(W\) be an open and bounded set with a smooth boundary such that \(\Omega_k \cup \supp \varphi \subset\subset W\) for all \(k \in \N\). We apply the Gauss-Green formula \eqref{gauss green formula} to \(A_k = W \setminus \overline{\Omega}_k\):
    \begin{align}
       & \int_{M \setminus \overline{\Omega}_k}\varphi d(\div_k z_k)
        =
        \int_{A_k}\varphi d(\div_k z_k)
         \stackrel{\eqref{gauss green formula}}{=}
        -\int_{A_k} d(z_k, D\varphi)_k 
        -
        \int_{\partial A_k} [z_k, \nu_{\partial A_k}]_k^+ \varphi d\haus^{n-1}_k
        \\
         =&
       -\int_{M \setminus \overline{\Omega}_k} d\varphi(z_k) d\mu_k
        +
        \int_{\partial \Omega_k} [z_k, \nu_{\partial \Omega_k}]_k^- \varphi d\haus^{n-1}_k
        \stackrel{\cref{formula: L infinity estimate for the weak normal trace on rectifiable sets}}{\leq}
        \norm{d\varphi}_{\infty,k} \abs{\text{supp}\varphi}_k + \haus^{n-1}_k(\partial \Omega_k).  
    \end{align}
   Since all \(\Omega_k\) are contained in the bounded set \(W\), the uniform convergence of \(g_k\) to \(g\) in \(W\) and \eqref{formula: hausdorff measure comparison} ensures \(\haus_k^{n-1}(\partial\Omega_k) \lesssim \haus^{n-1}(\partial\Omega_k)\). The strict convergence of \(\Omega_k\) to \(\Omega\) in \((M,g)\) also gives \(\haus^{n-1}(\partial \Omega_k) \to \haus^{n-1}(\partial \Omega)\), so \(\haus_k^{n-1}(\partial\Omega_k) \lesssim \haus^{n-1}(\partial\Omega)\). Thus, we obtain the following uniform estimate for the total variations of the \(u_k\)
    \begin{align}
    \label{proof: compactness proof uniform gradient estimate}
        \abs{Du_k}(U)\lesssim \norm{d\varphi}_{\infty} \abs{\text{supp}\varphi} + \haus^{n-1}(\partial \Omega) < + \infty.  
    \end{align}
    To wrap up, for all bounded open sets \(U \subset M\) it holds
    \begin{align}
        \sup_{k \in \N} \left \lbrace \norm{u_k}_{L^\infty(U)} + \abs{Du_k}(U) \right \rbrace <+\infty.
    \end{align}
Then, we can apply \Cref{Theorem: compactness for BV functions} to find a (non relabeled) subsequence \(u_k\) and a function \(u \in \BVL{M}\) such that
    \begin{align}
        u_k \rightarrow u\quad \text{ pointwise \(\mu\)-a.e. and weakly in }\BV_{\loc}(M).
    \end{align}
    Exploiting the pointwise convergence and the uniform \(L^{\infty}_{\loc}\)-bounds, we also obtain that 
    \begin{align}
        0 \leq u\leq \kst_U \quad \mu\text{-a.e. in }U,
        \quad 
        u_k \rightarrow u\quad \text{in  \(L^q_{\loc}(M)\)  for all \(1 \leq q < \infty\)},
    \end{align}
    and, since \(\chi_{\Omega_k} \to \chi_\Omega\) in \(L^1(M)\), \(u = 0\) in \(\Omega\).

\smallskip

    \(\mathbf{\underline{Step \, 2}}: Finding  \ z \in \dml(M) \;together\, with \; \cref{formula: convergenza z}.\)\\
    Let \(\theta_k=d\mu_k/d\mu\), then for any bounded open set \(U\) the uniform convergence of \(g_k\) to \(g\) on \(U\) implies that 
    \begin{align}
        \theta_k \rightarrow 1 \quad \text{uniformly on }U.
    \end{align}
    The sequence \(\lbrace\theta_k z_k\rbrace_{k \in \N}\) is uniformly bounded in \(L^{\infty}(TU)\):
    \begin{align}
        \norm{\theta_k z_k }_{L^\infty(TU)}
        \lesssim 
        \norm{\theta_k z_k }_{L^\infty(TU,g_k)}
        \leq 
        \norm{\theta_k}_{L^\infty(U)},
    \end{align}
    so we can find \(z \in L^{\infty}(TU)\) and a (non relabeled) subsequence such that \(\theta_k z_k \rightarrow z\) weakly\(^*\) in \(L^{\infty}(TU)\). Since \(\theta_k\) converges locally uniformly to \(1\), we also have \(z_k \to z\) weakly\(^*\) in \(L^{\infty}(TU)\). By the lower semicontinuity of the norm under weak\(^*\) convergence, we  get 
    \begin{align}
        \norm{z}_{L^\infty(TU)} 
        \leq
        \liminf_{k\rightarrow \infty} \norm{z_k }_{L^\infty(TU)}  
        =
        \liminf_{k\rightarrow \infty} \norm{z_k }_{L^\infty(TU,g_k)} 
        \leq
        1.
    \end{align}
    To see that \(z \in \dm(U)\), fix \(\psi \in \CS^{1}_c(U)\) and use the weak\(^*\) convergence \(\theta_kz_k \to z\) to compute
    \begin{align}
        \ip{\div z, \psi}
        = 
        -\int_U d\psi(z) d\mu  
        =
        -\lim_{k \rightarrow \infty} \int_U d\psi(\theta_k z_k) d\mu
        =  
        -\lim_{k \rightarrow \infty} \int_U d\psi(z_k) d\mu_k.
    \end{align}
    Let \(W\) be an open set with smooth boundary such that \(\Omega_k \cup \supp \psi \subset \subset W\) for all \(k \in \N\). Using that \(z_k = 0\) inside \(\Omega_k\), Gauss-Green formula \eqref{gauss green formula} in \(A_k = W \setminus \overline{\Omega}_k\) and \eqref{formula: calibrated IMCF}, we obtain 
    \begin{align}
        \abs{\int_U d\psi(z_k) d\mu_k}
       &\leq
       \abs{\int_{A_k} d\psi(z_k) d\mu_k}
       \stackrel{\eqref{gauss green formula}}{=}
       \abs{\int_{A_k} \psi d(\div_k z_k)
       +
       \int_{\partial A_k} [z_k, \nu_{A_k}]_k^+ \psi d\haus^{n-1}_k} \\
       & 
       \stackrel{\eqref{formula: calibrated IMCF}}{=}
        \abs{\int_{A_k} \psi d\abs{Du_k}_k 
        -
        \int_{\partial\Omega_k} [z_k, \nu_{\Omega_k}]_k^- \psi d\haus^{n-1}_k}. 
        \label{proof: compactness proof step 2 limit}
    \end{align}
  Arguing as in the previous step, we obtain the uniform estimate 
    \begin{align}
        \abs{\ip{\div z, \psi}} 
        =
        \lim_{k \to \infty} \abs{\int_U d\psi(z_k) d\mu_k }
        \leq
        \norm{\psi}_{\infty}\limsup_{k \to \infty} \left( \abs{Du_k}_k(U) + \haus^{n-1}_k(\partial \Omega_k)\right) 
        \lesssim
        \norm{\psi}_{\infty},
    \end{align}
    which allows us to conclude that \(z \in \dm(U)\), and \(z \in \dml(M)\) by the generality of \(U\).
    
     Lastly, to show that \(z = 0\) \(\mu\)-a.e. in \(\Omega\) we can use the local weak\(^*\) convergence \(z_k \to z\), \(z_k = 0\) inside \(\Omega_k\) and \(\chi_{\Omega_k} \to \chi_\Omega\) in \(L^1(M)\) to compute
    \begin{align}
        \int_{\Omega} \abs{z}^2 d\mu
        =
        \lim_{k \to \infty}\int_{\Omega} g\left(z_k, z\right)d\mu
       \leq 
       \lim_{k \to \infty} \norm{z_k}_{L^{\infty}(T\Omega)}\abs{\Omega \setminus\Omega_k}= 0.
    \end{align}

    \(\mathbf{\underline{Step \, 3}}: \textit{The pair }  (u,z) \ satisfies \ \eqref{formula: calibrated IMCF} \ and \ \cref{formula: weak convergence of total variations} \ holds.\)\\
 \(\mathbf{Step\, 3-i}: \textit{\(\div z \geq \abs{Du}\).}\)\\
    By  \cite[Proposition 1.80]{ambrosiofuscopallara_BVfunctions_2000}, the strict convergence of \(\Omega_k\) to \(\Omega\) implies the weak\(^*\) convergence of \(\haus^{n-1}\resmes \partial\Omega_k\) to \(\haus^{n-1} \resmes \partial \Omega\). Then, for any nonnegative function \(\psi \in \CS_c^1(M \setminus \overline{\Omega})\)
    \begin{align}
    \label{proof: step 3 of compactness, estimate 2}
         \lim_{k \rightarrow \infty } \abs{\int_{\partial\Omega_k} [z_k, \nu_{\Omega_k}]_k^- \psi d\haus^{n-1}_k}
         \lesssim 
         \lim_{k \rightarrow \infty } \int_{\partial\Omega_k} \psi d\haus^{n-1} = 
         \int_{\partial \Omega} \psi d\haus^{n-1} = 0.
    \end{align}
 Therefore, the boundary term in \eqref{proof: compactness proof step 2 limit} disappears in the limit. Testing \eqref{proof: compactness proof step 2 limit} with a nonnegative function \(\psi \in \CS_c^1(M \setminus \overline{\Omega})\), then using the local uniform convergence of \(g_k \to g\), and finally the lower semicontinuity of the total variation in \(L^1_{\loc}\)-convergence, we get
\begin{align}
         \ip{\div z, \psi } 
         = \lim_{k \rightarrow \infty } \int_{M \setminus \overline{\Omega}_k} \psi d\abs{Du_k}_k
         \stackrel{\eqref{formula: comparison for total variation measures}}{=} \lim_{k \rightarrow \infty } \int_{M \setminus \overline{\Omega}_k} \psi d\abs{Du_k}
         = \lim_{k \rightarrow \infty } \int_{M} \psi d\abs{D u_k} 
         \geq \int_M \psi d\abs{Du}.
    \end{align}

 \(\mathbf{Step\, 3-ii}\): \textit{\(\div z = (z, Du).\)}\\    

For any \(\psi \in \CS^{1}_c(M \setminus \overline{\Omega})\), consider the sequence of functions \(\psi_k = \psi e^{-u_k} \in \Lip_c(M \setminus \overline{\Omega})\). We take a bounded open set \(W\) with smooth boundary such that \(\Omega_k \cup \supp \psi \subset \subset W\) for all \(k \in \N\). Then using \cref{formula: Leibniz formula for BV times C1,formula: chain rule for anzellotti pairing in DBV,formula: calibrated IMCF} and the Gauss-Green formula \cref{gauss green formula} in \(A_k = W \setminus \overline{\Omega}_k\) we get
      \begin{align}
        \int_{A_k} \psi_k d\abs{Du_k}_k
         \stackrel{\cref{formula: calibrated IMCF}}{=}&
        \int_{A_k} \psi_k d (\div_k z_k)_k \\
        \stackrel{\cref{formula: Leibniz formula for BV times C1},\cref{formula: chain rule for anzellotti pairing in DBV},\cref{gauss green formula}}{=}&
        \int_{A_k} \psi e^{-u_k} d(z_k, Du_k)_k
        -
        \int_{A_k}  e^{-u_k} d\psi(z_k)d\mu_k
        -
        \int_{\partial A_k} [z_k, \nu_{A_k}]_k^+ \psi_k d\haus^{n-1}_k\\
        \stackrel{\cref{formula: calibrated IMCF}}{=}&
        \int_{A_k} \psi_k d\abs{Du_k}_k 
        -
        \int_{A_k}  e^{-u_k} d\psi(\theta_k z_k)d\mu 
        +
        \int_{\partial\Omega_k} [z_k, \nu_{\Omega_k}]_k^- \psi_k d\haus^{n-1}_k,
    \end{align}
    and thus conclude that
    \begin{align}
        \int_{M}  e^{-u_k} d\psi(\theta_k z_k)d\mu 
        =
        \int_{A_k}  e^{-u_k} d\psi(\theta_k z_k)d\mu 
        =
        \int_{\partial\Omega_k} [z_k, \nu_{\Omega_k}]_k^- \psi_k d\haus^{n-1}_k.
    \end{align}
    Since \(u_k \geq 0\), the vector field \(e^{-u_k}\theta_k z_k\) converges weakly\(^*\) to \(e^{-u}z\) in \(L^{\infty}(TM)\) and thus 
    \begin{align}
        \lim_{k \rightarrow \infty} 
        \int_{M}  e^{-u_k} d\psi( \theta_k z_k)d\mu 
        =
        \int_{M}  e^{-u} d\psi(z)d\mu.
    \end{align}
    On the other hand, as in \eqref{proof: compactness proof step 2 limit}, in the limit the boundary term vanishes. 
   Thus for all \(\psi \in \CS^1_c(M \setminus\overline{\Omega})\) it holds
    \begin{align}
        \ip{\div (e^{-u}z), \psi}
        =
        -\int_{M}  e^{-u} d\psi(z) d\mu
        = 
        -\lim_{k \rightarrow \infty} \int_{\partial\Omega_k} [z_k, \nu_{\Omega_k}]_k^- \psi_k d\haus^{n-1}_k = 0.
    \end{align}
    This establishes that \(\div(e^{-u}z) = 0\) in \(M \setminus \overline{\Omega}\). Since \(u \geq 0\), by Proposition \ref{proposition: chain rule} we have that \(e^{-u} \in \BV_{\loc}(M) \cap L^{\infty}(M)\). Then, the pairing \((z, De^{-u})\) is well-defined and by \cref{formula: Leibniz formula for BV times DM} 
    \begin{align}
    \label{proof: step 3 of compactness anzellotti identity}
        (z,D e^{-u}) = - (e^{-u})^* \div z\quad \text{as measures on }M \setminus \overline{\Omega}.
    \end{align}

   \underline{ We now show that \(\abs{Du}\) has a negligible jump part in \(M \setminus \overline{\Omega}\).}\\
  Since \(\div z \geq \abs{Du}\) on \(M \setminus \overline{\Omega}\), we find the chain of inequalities between measures on \(M \setminus\overline{\Omega}\):
    \begin{align}
    \label{proof: step 3 of compactness formula 1}
        0 =
        (z, D e^{-u}) + (e^{-u})^*\div (z) 
        \geq 
        (z, D e^{-u}) + (e^{-u})^*\abs{Du}
         \stackrel{\cref{formula: estimate for anzellotti pairing measure}}{\geq}
        - \abs{De^{-u}} + (e^{-u})^*\abs{Du}.
    \end{align}
    Next, we manipulate the terms on the right hand side. \Cref{proposition: chain rule} gives 
    \begin{align}
        - \abs{De^{-u}} 
        = 
        -e^{-u^*} \abs{D^du} - \abs{e^{-u^+} - e^{-u^-} }\haus^{n-1} \resmes J_u,
    \end{align}
    and from the decomposition of \(\abs{Du}\) and \Cref{theorem: federer vol'pert in manifolds} \((c)\) we obtain 
    \begin{align}
        (e^{-u})^*\abs{Du} 
        =
        (e^{-u})^*\abs{Du}^d + (e^{-u})^*\abs{Du}^j
        =
        (e^{-u})^*\abs{Du}^d + \frac{e^{-u^+} + e^{-u^-}}{2} \abs{u^+ - u^-} \haus^{n-1}\resmes J_u.
    \end{align}
    Inserting these two identities into \eqref{proof: step 3 of compactness formula 1}, we get that  
    \begin{align}
        0 \geq
        \left( - \abs{e^{-u^+} - e^{-u^-} } + \frac{e^{-u^+} + e^{-u^-}}{2} \abs{u^+ - u^-} \right)\haus^{n-1}\resmes J_u \cap (M \setminus\overline{\Omega}),
    \end{align}
    which implies that for \(\haus^{n-1}\)-a.e.  \(x \in J_u\cap (M \setminus\overline{\Omega})\) it holds
    \begin{align}
        \label{proof: compactness step 3 estimate 2}
       0 \geq  
       \left( - \abs{e^{-u^+(x)} - e^{-u^-(x)} } + \frac{e^{-u^+(x)} + e^{-u^-(x)}}{2} \abs{u^+(x) - u^-(x)} \right).
    \end{align}
    Now, for \(a,b \geq 0\) define the auxiliary function 
    \begin{align}
        f(a,b) = e^{-b} \left[a\frac{e^{-a}+1}{2} + e^{-a} -1 \right].
    \end{align}
    It is straightforward to check that \(f(a,b) \geq 0\) for all $a,b \ge 0$, with equality $f(a,b) = 0$ if and only if $a = 0$. \\
    For \(x \in J_u\), setting \(a(x) = \abs{u^+(x) - u^-(x)} \), \(b(x) = \min \lbrace u^+(x), u^-(x) \rbrace\), the composition $f(x) := f(a(x), b(x))$ yields the explicit representation 
    \begin{align}
        f(x) = \left( - \abs{e^{-u^+(x)} - e^{-u^-(x)} } + \frac{e^{-u^+(x)} + e^{-u^-(x)}}{2} \abs{u^+(x) - u^-(x)} \right),
    \end{align}
    and \eqref{proof: compactness step 3 estimate 2} tells us that \(f(a(x), b(x)) \leq 0\) for \(\haus^{n-1}\)-a.e. \(x \in J_u \cap(M \setminus\overline{\Omega}) \). The properties of \(f\) force \(a(x) = \abs{u^+(x) - u^-(x)} =0\) for \(\haus^{n-1}\)-a.e. \(x \in J_u \cap(M \setminus\overline{\Omega})\) and this can be true only if \(\haus^{n-1}(J_u\cap(M \setminus\overline{\Omega})) = 0\), which means, by definition, \(u \in \DBV_{\loc}(M\setminus\overline{\Omega})\). \\

We can now apply \Cref{lem: consequences of D^ju = 0} \((a)\) and \((b)\) to get that \(e^{-u} \in \DBV_{\loc}(M \setminus\overline{\Omega})\) and \((z,D e^{-u}) = -e^{-u}(z, Du)\). These facts, combined with \eqref{proof: step 3 of compactness anzellotti identity}, give
  \begin{align}
       -e^{-u}(z,Du) =  -e^{-u} \div z \quad \text{as measures on }M \setminus \overline{\Omega},
    \end{align}
    which is equivalent to \(\div (z) = (z, Du)\) as measures on \(M \setminus \overline{\Omega}\).

    \smallskip

 \(\mathbf{Step\, 3-iii}\): \textit{\((z, Du) \leq \abs{Du}\) on \(M\) and \ \cref{formula: weak convergence of total variations} \ holds.}\\    
    Through \cref{formula: estimate for anzellotti pairing measure}, we directly have that \((z, Du) \leq \abs{Du}\) on \(M\), which allows us to conclude 
    \begin{align}
        \div z = (z, Du) = \abs{Du} \quad \text{as measures on }M \setminus\overline{\Omega}.
    \end{align}
    Moreover, from these identities we can deduce \eqref{formula: weak convergence of total variations}. In fact, by the combination of \eqref{proof: compactness proof step 2 limit} and \eqref{proof: step 3 of compactness, estimate 2} for any function \(\psi \in \CS^{1}_c(M \setminus \overline{\Omega})\) it holds 
    \begin{align}
        \int_M \psi d\abs{Du} 
        =
        \int_M \psi d(\div z) 
        =
        \lim_{k \to \infty} \int_M \psi d\abs{Du_k}_k,
    \end{align}
    and the uniform gradient estimate \eqref{proof: compactness proof uniform gradient estimate} extends the convergence to all \(\psi \in \CS^0_c(M \setminus \overline{\Omega})\).\\
    
    \(\mathbf{\underline{Step \, 4}}: \tr^-_{\partial \Omega} u = 0.\)\\
    By hypothesis, the sets \(\Omega_k\) are equibounded, so we can find two bounded open sets with smooth boundary \(U\subset \subset W\) such that \(\Omega_k \subset \subset U\) for all \(k \in \N\) and \(\Omega \subset \subset U\). Let \(\xi \in \CS^{\infty}_c(W)\) be a cutoff function for \(U\) satisfying 
    \begin{equation}
        \left \lbrace \begin{aligned}
            0 \leq \xi \leq 1  \quad &\text{in } W,\\
            \xi = 1  \quad &\text{in } U.
        \end{aligned} \right.
    \end{equation}
    Set \(w_k = \xi u_k \in \Lip_{c}(M)\), we use \eqref{formula: calibrated IMCF}, the Gauss-Green formula \eqref{gauss green formula} in \(A_k = W \setminus \overline{\Omega}_k\), with no boundary terms since \(\tr_{\partial A_k}^+ w_k = 0\) on \(\partial A_k\), and \cref{formula: Leibniz formula for BV times C1} to get 
    \begin{align}
       & \int_M w_k d\abs{Du_k}_k
        = 
        \int_{A_k} w_k d\abs{Du_k}_k 
        \stackrel{\eqref{formula: calibrated IMCF}}{=}
        \int_{A_k} w_k d(\div_k z_k)
        \stackrel{\eqref{gauss green formula}}{=}
        -\int_{A_k} d(z_k, Dw_k)_k
        \\
        \stackrel{\eqref{formula: Leibniz formula for BV times C1}}{=} 
        -&\int_{A_k} u_k d\xi(z_k) d\mu_k
        -
        \int_{A_k} \xi d(z_k, Du_k)_k
        \stackrel{\eqref{formula: calibrated IMCF}}{=}
        -\int_{M} u_k d\xi(\theta_k z_k) d\mu 
        -
        \int_M \xi d\abs{Du_k}_k.
    \end{align}
    We can rearrange this identity into 
    \begin{align}
    \label{proof: compactness step 4 pre limit equality}
         -\int_{M} u_k d\xi(\theta_k z_k) d\mu
         =
         \int_M \xi d\abs{Du_k}_k +  \int_M\xi u_k d\abs{Du_k}_k.
    \end{align}
    First, we study the limit of the left hand side term. As \(u_k \rightarrow u\) in \(L^1_{\loc}(M)\) and \(\theta_k z_k \rightarrow z\) weakly\(^*\) in \(L^{\infty}_{\loc}(TM)\), their product \(u_k\theta_kz_k\) converges weakly to \(uz\) in \(L^1_{\loc}(TM)\). Then 
    \begin{align}
    \label{proof: step 4 of compactness part 1 of limit}
        \lim_{k \rightarrow \infty } \int_M  u_k d\xi (\theta_k z_k) d\mu 
        =
        \int_M  u d\xi(z) d\mu
         =
        \int_{M \setminus \overline{\Omega}}  u d\xi(z) d\mu.
    \end{align}
    For the first term in the right hand side of \eqref{proof: compactness step 4 pre limit equality}, the combination of the lower semicontinuity of the total variation and the local uniform convergence of \(g_k\) to \(g\) gives us 
    \begin{align}
        \liminf_{k \rightarrow \infty} \int_M \xi d\abs{Du_k}_k
        \stackrel{\eqref{formula: comparison for total variation measures}}{=}
        \liminf_{k \rightarrow \infty} \int_M \xi d\abs{Du_k}
        \geq
        \int_M \xi d\abs{Du}.
    \end{align}
    Moreover, as we know already that \(u = 0\) a.e. in \(\Omega\), we can use \Cref{corollary: total variation << haus n-1}, the regularity of \(\partial \Omega\) and \eqref{formula: trace of Du on rectifiable sets} to decompose \(\abs{Du}\) as 
    \begin{align}
        \abs{Du} 
        &=
        \abs{Du} \resmes M \setminus \overline{\Omega} + \abs{Du} \resmes \partial \Omega + \abs{Du} \resmes \Omega 
        \\
        &=
        \abs{Du} \resmes M \setminus \overline{\Omega} + \tr^-_{\partial \Omega} u \haus^{n-1} \resmes\partial \Omega, \label{proof: step 4 of compactness decomposition of total variation}
    \end{align}
    and thus conclude that 
    \begin{align}
    \label{proof: step 4 of compactness part 2 of limit}
         \liminf_{k \rightarrow \infty} \int_M \xi d\abs{Du_k}_k
         \geq 
         \int_{M \setminus \overline{\Omega}} \xi d\abs{Du} + \int_{\partial \Omega}  \tr^-_{\partial \Omega} u d\haus^{n-1}.
    \end{align}
    To treat the other right hand side term, recall that there exists a constant \(\kst_W\) such that \(\abs{u_k}\leq \kst_W\) on \(W\) for all \(k \in \N\), and consider the Lipschitz function \(f(t) = \min\lbrace \max\lbrace 0,t\rbrace, \kst_W\rbrace^2\). For all \(k \in \N\), we have \(f(u_k) = u_k^2\) on \(W\) by construction and, using \Cref{lem: consequences of D^ju = 0} \((a)\), we see that \(f(u_k) \in \DBVL{M}\) with
    \begin{align}
    \label{proof: step 4 of compactness chain rule identity}
        \abs{D f(u_k)}_k = \abs{f'(u_k)} \abs{Du_k}_k = 2 u_k\abs{Du_k}_k \quad \text{ on }W. 
    \end{align}
    This shows that
    \begin{align}
        \int_M \xi u_k d\abs{Du_k}_k
        =
        \int_W \xi u_k d\abs{Du_k}_k
        =
        \int_W \frac{\xi}{2} d\abs{Du^2_k}_k.
    \end{align}
    Since \(u_k \rightarrow u\) pointwise \(\mu\)-a.e. in \(M\) and \(\abs{u_k}\leq \kst_W\) on \(W\), it follows that \(u^2_k \rightarrow u^2\) in \(L^1(W)\), so, repeating the arguments used for \eqref{proof: step 4 of compactness part 2 of limit}, we obtain
    \begin{align}
      \liminf_{k \rightarrow \infty}  \int_M \xi u_k d\abs{Du_k}_k
      &=
      \liminf_{k \rightarrow \infty}  \int_W \frac{\xi}{2} d\abs{Du^2_k}_k
      \geq 
      \int_{M \setminus \overline{\Omega}} \frac{\xi}{2} d\abs{Du^2} 
      +
      \int_{\partial \Omega} \frac{1}{2} \tr^-_{\partial \Omega} u^2 d\haus^{n-1}
      \\
      &=\int_{M \setminus \overline{\Omega}} \xi u d\abs{Du} 
      +
      \int_{\partial \Omega} \frac{1}{2} (\tr^-_{\partial \Omega} u)^2 d\haus^{n-1}. \label{proof: step 4 of compactness part 3 of limit}
    \end{align}
    Notice that \(\tr^-_{\partial \Omega} u^2 =(\tr^-_{\partial \Omega} u)^2\) is a consequence of \(u \in L^{\infty}_{\loc}(M)\), while \(\abs{Du^2} = 2 u\abs{Du}\) on \(\supp \xi \subset W\) follows from \(u \in \DBV(W\setminus\overline{\Omega}) \cap L^{\infty}(W \setminus \overline{\Omega})\) just as \eqref{proof: step 4 of compactness chain rule identity} did for the \(u_k\).\\
    After combining \eqref{proof: compactness step 4 pre limit equality}, \eqref{proof: step 4 of compactness part 1 of limit}, \eqref{proof: step 4 of compactness part 2 of limit}, and \eqref{proof: step 4 of compactness part 3 of limit}, we arrive at
    \begin{align}
    \label{proof: step 4 of compactness estimate 1}
      -\int_{M \setminus \overline{\Omega}}  u d\xi(z) d\mu  
      \geq
      \int_{M \setminus \overline{\Omega}} \xi\left(1 + u\right) d\abs{Du}  
      +
      \int_{\partial \Omega} \tr^-_{\partial \Omega} u\left( 1 + \frac{1}{2}\tr^-_{\partial \Omega} u \right) d\haus^{n-1}.
    \end{align}
    By applying the Gauss-Green formula \eqref{gauss green formula} in \(A = W \setminus \overline{\Omega}\), Proposition 6.7 of \cite{gatti26},  \cref{formula: Leibniz formula for BV times DM}, \cref{formula: Leibniz formula for BV times C1} and \eqref{formula: calibrated IMCF},  we get that
    \begin{align}
     -\int_{M \setminus \overline{\Omega}}  u d\xi(z) d\mu 
    \stackrel{\eqref{formula: Leibniz formula for BV times C1}}{=}& 
    -\int_{A}   d(uz, D\xi) 
    \stackrel{\eqref{gauss green formula}}{=} 
    \int_{A} \xi d (\div u z) 
    +
    \int_{\partial A} [uz, \nu_{\partial A}]^+ d\haus^{n-1}
    \\
    {=}\,\,\, &
    \int_{A} \xi d (\div u z) 
    +
    \int_{\partial A} [z, \nu_{\partial A}]^+\tr^+_{\partial A} u\, d\haus^{n-1}
    \\
    \stackrel{\eqref{formula: Leibniz formula for BV times DM}}{=}&
    \int_{A} \xi ud(\div z) + \int_{A} \xi d(z,Du)-\int_{\partial \Omega} [z, \nu_{\partial\Omega}]^-\tr^-_{\partial \Omega} u\, d\haus^{n-1} 
   \\
   \stackrel{\eqref{formula: calibrated IMCF}}{=}\,&
   \int_{M \setminus\overline{\Omega}} \xi(1 + u)d\abs{Du} -\int_{\partial \Omega} [z, \nu_{\partial\Omega}]^-\tr^-_{\partial \Omega} u\, d\haus^{n-1}.
    \end{align}
    We can plug this identity in \eqref{proof: step 4 of compactness estimate 1} and simplify to obtain
    \begin{align}
    \label{proof: step 4 of compactness final estimate}
        0  \geq
        \int_{\partial \Omega} \tr^-_{\partial \Omega} u\left( 1 + [z, \nu_{\partial\Omega}]^- \right)+ \frac{1}{2}(\tr^-_{\partial \Omega} u )^2d\haus^{n-1}.
    \end{align}
    Since \(u\geq 0\), we must have \(\tr^-_{\partial \Omega} u(x) \geq 0\)  for \(\haus^{n-1}\)-a.e.  \(x \in \partial \Omega\). Then, \eqref{formula: L infinity estimate for the weak normal trace on rectifiable sets} gives us
    \begin{align}
         \int_{\partial \Omega}\tr^-_{\partial \Omega} u\left( 1 + [z, \nu_{\partial\Omega}]^- \right) d\haus^{n-1}  \geq 0, 
    \end{align}
    and we can deduce from \eqref{proof: step 4 of compactness final estimate} that
    \begin{align}
      0 \geq  \int_{\partial \Omega}\frac{1}{2}(\tr^-_{\partial \Omega} u )^2d\haus^{n-1}.
    \end{align}
    This forces \(\tr^-_{\partial \Omega} u = 0\) at \(\haus^{n-1}\)-a.e.\, point in \(\partial \Omega\). Lastly, we can go back to \eqref{proof: step 4 of compactness decomposition of total variation} and find that \(\abs{Du} = \abs{Du}\resmes (M \setminus\overline{\Omega})\). Since we already know from Step \(3\) that \(\abs{Du}^j\resmes (M \setminus\overline{\Omega}) = 0\), we obtain that \(u \in \DBVL{M}\). This concludes the proof of Theorem \ref{theorem: compactness theorem}.
\end{proof}

\begin{remark}\label{remark: estensione parziale compattezza}
 In the previous theorem we can harmlessly lower some regularity assumptions. Suppose that we have
\begin{itemize}
    \item \(\lbrace g_k\rbrace_{k \in \N}\) a sequence of continuous Riemannian metrics converging locally uniformly to \(g\),
    \item \(\lbrace \Omega_k \rbrace_{k \in\N}\) a sequence of equibounded open sets with finite perimeter and \((n-1)\)-dimensional boundary with \(\text{int}\left(\bigcap_{k \in \N} \Omega_k\right)\neq \emptyset\), which converge strictly to \(\Omega\) in \((M,g)\);
    \item \(u_k\in \DBVL{M}\) a sequence of solutions to the IMCF of \(\Omega_k\) in \((M,g_k)\), with calibration fields \(z_k \in \dml(M)\).
\end{itemize}
Then, if the \(u_k\) are uniformly bounded in \(L^{\infty}_{\loc}(M)\) the conclusions of \Cref{theorem: compactness theorem} still hold.
 In fact, the stronger regularity hypotheses in \Cref{theorem: compactness theorem} are only needed to apply \Cref{theorem: uniform estimate along a sequence}, the rest of the proof carries out with no changes.
\end{remark}

 If the approximating metrics satisfy a uniform Euclidean isoperimetric inequality, properness is preserved in the compactness procedure of \Cref{theorem: compactness theorem}.

\begin{theorem}
    \label{theorem: proper compactness theorem}
    In addition to the hypotheses of Theorem \ref{theorem: compactness theorem}, suppose that the sequence \((M,g_k)\) satisfies a uniform Euclidean isoperimetric inequality, with uniform constant \(C_{iso}> 0\). Then, for all \(t > 0\) the sublevel sets \(\lbrace u_k < t\rbrace\) are equibounded and the function \(u\) from Theorem \ref{theorem: compactness theorem} is proper, i.e. the sublevel sets  \(\lbrace u < t\rbrace^1 \) are bounded for all \(t > 0\).
    To be more precise, there exist a radius \(R_0>0\) and a point \(x_0 \in M\) such that for all \(t > 0\) it holds
    \begin{align}
    \label{formula: proper compactness formula}
        \lbrace u<t\rbrace^1 \subset \overline{B}_{R(t)}(x_0), 
        \quad 
        \text{where }
        R(t) = R_0  +  n\kst_{iso}^{-\frac{n}{n-1}}(2+e^t)e^{\frac{t}{n-1}} \haus^{n-1}(\partial \Omega)^{\frac{1}{n-1}}.
    \end{align}
\end{theorem}

\begin{proof}
By hypothesis the sets \(\Omega_k\) are equibounded, so \(U = \bigcup_{k \in \N} \Omega_k\) is a bounded open set. Setting \(R_0 = \diam U + 1 <+\infty\), we can choose any point \(x_0 \in U\) and have \(U \subset B_{R_0}(x_0)\). For any fixed \(\lambda > 0 \), we can use that \(g_k \rightarrow g\) locally uniformly and \(\haus^{n-1}(\partial \Omega_k) \to \haus^{n-1}(\partial \Omega)\) to find \(k_{\lambda}\in \N\) such that for all \(k \in \N\) with \(k \geq k_\lambda\) it holds  
\begin{align}
\label{proof: compactness proof additional assumptions}
    \text{\(g_k\) and \(g\) are \(\lambda\)-close on }B_{R_0}(x_0) 
    \quad \text{and} \quad
  { \haus^{n-1}_k(\partial \Omega_k)} \leq (1+\lambda)^{n-1}{\haus^{n-1}(\partial \Omega)}.
\end{align}
By \cref{formula: inclusione palle}, we must have \(\Omega_k \subset B_{R_0}(x_0) \subset B^k_{(1+\lambda)R_0}(x_0)\) for all \(k \geq k_\lambda\). Moreover, \(\kst_{iso}(g_k) >0\) implies that the Riemannian manifolds \((M,g_k)\) have infinite volume and satisfy \cref{formula: properness condition kai} (see \Cref{remark: condizioni kai}).
Then, we can apply \cite[Theorem 2.5.2]{Kai_thesis} to the unique solution \(u_k\) to the IMCF of \(\Omega_k\) in \((M, g_k)\) and obtain that for all \(t > 0\) we have
\begin{align}
    \lbrace u_k < t\rbrace \subset B^k_{R(k,t)}(x_0),
\end{align}
where the radii \(R(k,t)\) are given by 
\begin{align}
    R(k,t) = (1+\lambda)R_0  + n\kst_{iso}(g_k)^{-\frac{n}{n-1}}(2+e^t)e^{\frac{t}{n-1}} \haus^{n-1}_k(\partial \Omega_k)^{\frac{1}{n-1}}.
\end{align}
Since \(\kst_{iso}(g_k) \geq \kst_{iso}\) for all \(k \in \N\), by \cref{proof: compactness proof additional assumptions} for all \(k \geq k_\lambda\) we have 
\begin{align}
    R(k,t) \leq (1+\lambda)R(t) 
    =
    (1+\lambda)\left(R_0  +  n\kst_{iso}^{-\frac{n}{n-1}}(2+e^t)e^{\frac{t}{n-1}} \haus^{n-1}(\partial \Omega)^{\frac{1}{n-1}}\right).
\end{align}
For any fixed \(t > 0\), we can find \(k_{t,\lambda} \geq k_{\lambda}\) such that \(g_k\) and \(g\) are also \(\lambda\)-close on \(A_{t,\lambda}:=B_{(1+\lambda)^2R(t)}(x_0)\). Then, we can use  \cref{formula: inclusione palle} again to see that for all \(k \geq k_{t,\lambda}\) we have
\begin{align}
\label{proof: proper compactness proof inclusions}
    \lbrace u_k <t\rbrace 
    \subset
    B^k_{R(k,t)}(x_0)
    \subset
    B^k_{(1+\lambda)R(t)}(x_0)
    \subset 
    A_{t, \lambda}.
\end{align}
Since these inclusions hold for all but a finite number of indexes \(k \in \N\), we have established that for any \(t >0\) the sets \(\lbrace u_k <t\rbrace\) are equibounded.\\

From \Cref{theorem: compactness theorem} we know that \(u_k(x) \rightarrow u(x)\) for a.e. \(x \in M\). For all \(t > 0\) we deduce from \eqref{proof: proper compactness proof inclusions} that \(u(x)\geq t\) for a.e. \(x \in M \setminus \overline{A}_{t, \lambda}\), hence \(\lbrace u<t\rbrace^1 \subset \overline{A}_{t, \lambda}\). Since this inclusion holds for any \(\lambda > 0\), we can conclude that \(\lbrace u < t\rbrace^1 \subset \cap_{\lambda >0} \overline{A}_{t,\lambda} = \overline{B}_{R(t)}(x_0)\).
\end{proof}

\begin{remark}
    \label{remark: properness implies existence}
Under the additional hypotheses of Theorem \ref{theorem: proper compactness theorem},  the \((M,g_k)\) are smooth Riemannian manifolds with infinite volume satisfying \eqref{formula: properness condition kai}. As a consequence, by \cite[Theorem 2.5.2]{Kai_thesis} there exists a solution \(u \in \Lip_{\loc}(M)\) to the IMCF of any bounded open set \(\Omega\) with \(C^{1,1}\)-boundary.
\end{remark}  
  
\begin{remark}\label{remark: anticipazione regolarità}
    The solution to the IMCF provided by \cite[Theorem 2.5.2]{Kai_thesis} comes with pointwise gradient bounds 
   \begin{align}
       \label{formula: gradient estimate of HI}
       \abs{\nabla u }(x) \leq  \sup_{B_r(x) \cap \partial \Omega} H_+ + \frac{C(n)}{r}, \quad \text{for a.e. \(x \in M \setminus\overline{\Omega}\) and all \( 0 < r \leq \sigma(x,g)\),} 
   \end{align}
where \(H_+\) is the positive part of the mean curvature \(H\) of \(\partial \Omega\) and \(C(n)\) is a positive constant depending only on the dimension of \(M\). It is crucial for us to note that the maximum radius \(\sigma(x, g)\) comes from \cite[Definition 2.4.2]{Kai_thesis} and depends on \(x\) and local \(\CS^2\)-coefficients of \(g\). Thus, to uniformly control the radii \(\sigma(x,g_k)\) along a sequence of smooth metrics \(g_k\) it is not enough to impose intrinsic curvature conditions on \((M,g_k)\) such as uniform bounds on the Ricci tensor or the scalar curvature. We stress that the gradient bounds \eqref{formula: gradient estimate of HI} are not stable for solutions \(u_k\) associated to a sequence of metrics \(g_k\) which only converge locally uniformly to \(g\).
For these reasons, we chose an approach based on the compactness of functions of bounded variation, instead of the Ascolì-Arzelà Theorem, for our compactness Theorem \ref{theorem: compactness theorem}.\\

Nevertheless, the estimate \eqref{formula: gradient estimate of HI} proves to be particularly helpful to establish regularity of the weak IMCF away from the boundary. We postpone the result to \Cref{smooth existence for weak initial data}.
\end{remark}

Finally, we prove existence of proper solutions to the IMCF in continuous Riemannian manifolds that satisfy a Euclidean isoperimetric inequality.  

\begin{theorem}
    \label{theorem: existence theorem}
    Suppose that $(M,g)$ satisfies a Euclidean isoperimetric inequality. Then there exists a solution \(u \in \DBVL{M}\) to the IMCF of \(\Omega\) paired with a calibrating field \(z \in \dml(M)\). In addition, for all points \(x_0 \in \Omega\) and all \(t > 0\) its sublevel sets satisfy
    \begin{align}
    \label{formula: properness estimate}
        \lbrace u < t \rbrace^1 \subset \overline{B}_{R(t)}(x_0), 
        \; 
        \text{where }
        R(t) = \diam \Omega + 1 + n\kst_{iso}^{-\frac{n}{n-1}}(2+e^t)e^{\frac{t}{n-1}} \haus^{n-1}(\partial \Omega)^{\frac{1}{n-1}}.
    \end{align}
\end{theorem}
\begin{proof}
     By \Cref{theorem: strict approximation from inside}, we can find a sequence \(\Omega_k\) of open sets with smooth boundary and
    \begin{align}
        U \subset\subset \Omega_k \subset \subset \Omega, \quad \chi_{\Omega_k} \rightarrow \chi_{\Omega} \quad \text{in }L^1(M), \quad \Per(\Omega_k) \rightarrow\Per(\Omega),
    \end{align}
     for some nonempty open set \(U\). As already observed in \Cref{remark: density of smooth metrics}, we can construct a sequence of smooth Riemannian metrics \(g_k\) that converge uniformly to \(g\) on \(M\). Up to discarding a finite number of \(g_k\), we can suppose that \(\kst_{iso}(g_k)\gtrsim \kst_{iso}(g)>0\). The $(M,g_k)$ are smooth Riemannian manifolds with infinite volume satisfying \cref{formula: properness condition kai}, hence by \Cref{remark: properness implies existence} there exist solutions \(u_k \in \Lip_{\loc}(M)\) to the IMCF of \(\Omega_k\) in \((M,g_k)\). Then, the sequences of manifolds $(M,g_k)$, of sets \(\Omega_k\) and solutions $u_k$ satisfy all the hypotheses of \Cref{theorem: proper compactness theorem}, thus there exists a solution \(u \in \DBVL{M}\) to the IMCF of \(\Omega\) in \((M, g)\). Reexamining the proof of \eqref{formula: proper compactness formula}, since \(\Omega_k \subset \Omega\) for all \(k \in \N\) and \(g_k \to g\) uniformly on \(M\), we can take \(R_0 = \diam \Omega + 1\) and \(\kst_{iso} = \kst_{iso}(g)\) in \eqref{formula: proper compactness formula}, from which \eqref{formula: properness estimate} follows.
\end{proof}

We are able to extend the Harnack inequality of \Cref{lemma: Harnack ineq for classical IMCF} to IMCF solutions in \(\DBVL{M}\), preserving the dependence on the same local geometric constants.

\begin{corollary}
    \label{corollary: C0 sharp Harnack estimate}
        Suppose that $(M,g)$ satisfies a Euclidean isoperimetric inequality and let \(u \in \DBVL{M}\) be the solution to the IMCF of \(\Omega\) provided by \Cref{theorem: existence theorem}. 
        Then, for any \(x \in M \setminus \overline{\Omega}\), \(\eta > 1\) and \(R > 0\) such that \(B_{128\eta R}(x) \subset M\setminus\overline{\Omega}\), there exists a constant \(\kst_H^\eta(x, R)\) such that 
    \begin{align}
    \label{formula: C0 Harnack inequality}
        \esssup_{B_R(x)} u \leq \kst_H^\eta(x,R) + \essinf_{B_R(x)} u.
    \end{align}
    The constant \(\kst_H^\eta(x, R)\) does not depend on the solution \(u\) and can be chosen to depend only on the dimension \(n\) and the constants \(C_A(x, 64\eta R), C_S(x, 16R), C_{P, \eta}(x, 96\eta R)\) of \Cref{definition: local geometric constants}, and to be nondecreasing in each of them.
\end{corollary}
\begin{proof}
We construct \((M,g_k), \Omega_k, u_k \) and $u$ as in \Cref{theorem: existence theorem}. 
    For any \(R > 0\) define \(R_{\eta} = 4(4\eta +1)R\). Up to discarding finitely many indexes, we can suppose that \(g_k\) and \(g\) are \(1\)-close on \(M\) for all \(k \in \N\), thus  \(B^k_{R_{\eta}}(x) \subset B_{2R_{\eta}}(x) \subset M \setminus\overline{\Omega}\) by \cref{formula: inclusione palle}. Then, we can apply Lemma \ref{lemma: Harnack ineq for classical IMCF} to each solution \(u_k\) and find constants \(C_k=C^{4\eta}_{H,k}(x, 2R)\) such that 
     \begin{align}
         \sup_{B^k_{2R}(x)} u_k \leq C_k + \inf_{B^k_{2R}(x)} u_k.
     \end{align}
     Since \(B_{R}(x)\subset B_{2R}^k(x)\) for all \(k \in \N\), we also have that 
     \begin{align}
         \sup_{B_{R}(x)} u_k \leq C_k + \inf_{B_{R}(x)} u_k.
     \end{align}
     By \Cref{lemma: Harnack ineq for classical IMCF} and \Cref{lemma: stability of local geometric constants}, there exists a finite constant \(\kst_H^\eta(x, R)\) such that \(C_k \leq \kst_H^\eta(x, R)\) for all \(k \in \N\). Moreover, this constant can be chosen to depend only on the dimension \(n\) and the constants \(C_A(x, 64\eta R), C_S(x, 16R), C_{P, \eta}(x, 96\eta R).\) Then, for any pair of points \(x_1,x_2 \in B_R(x)\) such that \(u_k(x_i) \to u(x_i)\) it holds that 
     \begin{align}
         u(x_1) 
         = 
         \lim_{k \to \infty} u_k(x_1)
         \leq 
         \kst_H^\eta(x, R) + \lim_{k \to \infty} u_k(x_2)
         =
          \kst_H^\eta(x, R) + u(x_2).
     \end{align}
     Since the \(u_k\) converge pointwise a.e. to \(u\) thanks to \cref{formula: convergenze u}, we can conclude that \eqref{formula: C0 Harnack inequality} is valid.
\end{proof}

Finally, we extend the compactness theorem of solutions to the IMCF for sequences of low-regularity metrics and low-regularity sets. We underline the fact that the existence of a sequence of solutions \(u_k\in\DBVL{M}\) is not assumed by hypothesis, rather it is implied by the assumptions on the Riemannian manifolds \((M,g_k)\). Furthermore, this compactness argument produces directly a proper solution to the IMCF of \(\Omega\).

\begin{theorem}
    \label{theorem: C0 compactness theorem}
    Let \(\lbrace g_k\rbrace_{k \in \N}\) be a sequence of continuous Riemannian metrics on \(M\) converging locally uniformly to \(g\) and suppose that the Riemannian manifolds \((M,g_k)\)
    satisfy a uniform Euclidean isoperimetric inequality. Let \(\lbrace \Omega_k \rbrace_{k \in\N}\) be a sequence of equibounded open sets with finite perimeter, \((n-1)\)-dimensional boundary and \(\text{int}\left(\bigcap_{k \in \N} \Omega_k\right)\neq \emptyset\), which converge strictly to \(\Omega\) in \((M,g)\).  Then there exist solutions \(u_k,u \in \DBVL{M} \) to the IMCF of \(\Omega_k\) in \((M,g_k)\) and \(\Omega\) in \((M,g)\) respectively, with calibration fields \(z_k,z \in \dml(M)\). Moreover the \(u_k\) are locally uniformly bounded, for all \(t>0\) the sublevel sets \(\lbrace u_k <t\rbrace\) are equibounded and, up to a subsequence, we have \cref{formula: convergenze u,formula: convergenza z,formula: weak convergence of total variations}. 
\end{theorem}
\begin{proof}
 \(\mathbf{Step\, 1}: \textit{Existence of solutions \(u_k\in \DBVL{M}\).}\)\\
Since the sequence of Riemannian manifolds \((M,g_k)\) satisfies a uniform Euclidean isoperimetric inequality, we can apply \Cref{theorem: existence theorem} to show the existence of solutions \(u_k\in \DBVL{M}\) to the IMCF of \(\Omega_k\) in \((M,g_k)\).\\
\(\mathbf{Step\, 2}: \textit{\(\forall \,U \subset M\) bounded open set \(\exists \,\kst_U > 0\) such that \( u_k \leq \kst_U\) for all \(k \in \N\).}\)\\
This step is an extension of \Cref{theorem: uniform estimate along a sequence}. There are two key points where the smoothness of the \(g_k\) plays a role:
\begin{itemize}
    \item the Weak Existence Theorem 3.1 of \cite{huisken_inversemeancurvatureflow_2001}
    \item the uniform Harnack inequality of \Cref{corollary: uniform harnack estimate}
\end{itemize}
Under our current hypotheses, we can use \Cref{theorem: existence theorem} in place of the Weak Existence and we can replicate the proof of \Cref{corollary: uniform harnack estimate} using \eqref{formula: C0 Harnack inequality} and \Cref{lemma: stability of local geometric constants}.\\
\(\mathbf{Step\, 3}: \textit{Existence of \(u, z\) satisfying \cref{formula: soluzione come misura,formula: solo bordo no propria} and \cref{formula: convergenze u,formula: convergenza z,formula: weak convergence of total variations}.}\)\\
Since the uniform bounds of \Cref{theorem: uniform estimate along a sequence}
are still available thanks to the previous step, \Cref{remark: estensione parziale compattezza} ensures that the proof of \Cref{theorem: compactness theorem} can be reproduced.
\\
\(\mathbf{Step\, 4}: \textit{ \(u\) is a solution to the IMCF of $\Omega$ in $(M,g)$.}\)\\
Lastly, we show that $u$ is proper: this follows from \eqref{formula: inclusione palle} and the fact that for any fixed \(t>0\) the radii \(R(t)\) in \eqref{formula: properness estimate} remain uniformly bounded in \(k \in \N\). Hence the function \(u\) given by \Cref{theorem: compactness theorem} is a solution to the IMCF of \(\Omega\).
\end{proof}

As anticipated in \Cref{remark: anticipazione regolarità} we prove a regularity result for solutions to the IMCF of a low-regularity initial set in a smooth Riemannian manifold. This result is not the first in this spirit, a similar one appeared in \cite[Theorem 1.1]{WIMCF_from_anyset_Moser}.

\begin{proposition}
    \label{smooth existence for weak initial data}
     Assume that \(g\) is smooth and \((M,g)\) satisfies a Euclidean isoperimetric inequality. Then, there exists a solution \(u \in W^{1,1}_{\loc}(M) \cap L^{\infty}_{\loc}(M) \cap \Lip_{\loc}(M \setminus\overline{\Omega})\) to the IMCF of \(\Omega\). Furthermore, if \(\partial \Omega\) is \(\CS^1\), then \(u \in W^{1,1}_{\loc}(M) \cap \CS^0(M) \cap \Lip_{\loc}(M \setminus\overline{\Omega})\).
\end{proposition}
\begin{proof}
   Since \(\Omega\) has \((n-1)\)-dimensional boundary, we apply \Cref{theorem: strict approximation from inside} and find a sequence of open sets \(\Omega_k\) with smooth boundary strictly converging to \(\Omega\) as sets of finite perimeter and satisfying \(U \subset \subset \Omega_k \subset \subset \Omega\) for all \(k \in \N\), for some open set \(U \subset \subset \Omega\).  Put \(g_k = g\) for all \(k \in \N\).
   By \Cref{remark: properness implies existence}, there  exists a sequence of solutions \(u_k\in \Lip_{\loc}(M)\) to the IMCF of \(\Omega_k\) in \((M,g)\).  By \Cref{theorem: compactness theorem,theorem: proper compactness theorem} there exists a solution \(u\) to the IMCF of \(\Omega\) in \((M,g)\) and the sequence  \(u_k\) converges to \(u\) in \(L^{q}_{\loc}(M)\) for all \(1 \leq q < +\infty\). 
   Since \(\Omega_k \subset \Omega\) for all \(k \in \N\), we can use the gradient estimate \eqref{formula: gradient estimate of HI} to show that for all \(k \in \N\)
    \begin{align}
        \abs{\nabla u_k}(x) \leq \frac{C(n)}{r}, \quad \text{for a.e. \(x \in M \setminus\overline{\Omega}\) and all \(0 < r \leq \min\lbrace \sigma(x,g), d(x, \overline{\Omega})\rbrace \)}. 
    \end{align}
    By combining this local uniform gradient estimate with the \(L^{\infty}_{\loc}\)-bounds of Theorem \ref{theorem: uniform estimate along a sequence}, we can apply the Ascolì-Arzelà theorem locally on \(M \setminus\overline{\Omega}\) to show that the \(u_k\) converge locally uniformly to \(u\) on \(M \setminus\overline{\Omega}\) and that \(u \in \Lip_{\loc}(M\setminus\overline{\Omega})\). A direct consequence of this regularity is
    \[
    \abs{Du} \resmes (M \setminus\overline{\Omega}) = \abs{\nabla u} \mu \resmes (M \setminus\overline{\Omega}). 
    \]
    On the other hand, \eqref{proof: step 4 of compactness decomposition of total variation} and \(\tr^-_{\partial \Omega} u = 0\) tell us that 
    \[
        \abs{Du} \resmes \Omega = 0, \quad \abs{Du}\resmes \partial \Omega = 0, 
    \]
    so we can conclude that \(\abs{Du} \ll \mu\) and thus \(u \in W^{1,1}_{\loc}(M)\). Lastly, when \(\partial \Omega\) is \(\CS^1\) the continuity of \(u\) up to the boundary comes from Proposition \ref{proposition: local approximation and regularity for C1 boundary}.
\end{proof}

\section{Scalar curvature lower bounds through the IMCF}\label{section:scalar-curvature-lower bounds}

From now on, we assume \(M\) oriented, \(\dim M = 3\), \(H_2(M, \mathbb{Z}) = \{0\}\). In addition, in this section, we assume the metric \(g\) to be smooth, unless specified otherwise.

\medskip

We work towards a characterization of scalar curvature lower bounds for smooth metrics based on a monotonicity formula of the IMCF, which we then use as a definition of scalar curvature lower bounds for \emph{continuous} metrics. To start, we recall the definition of Hawking mass for an embedded \(\CS^2\)-surface \(\Sigma \subset M\):
\begin{equation}\label{eq:Hawking-mass}
    \ma_H(\Sigma) =\sqrt{\frac{\abs{\Sigma}}{16\pi}}\left(1-\frac{1}{16\pi}\int_{\Sigma}\H^2\dif\sigma\right).
\end{equation}

In the sequel, we employ the following renormalization of the
Hawking mass for the boundaries of the sublevel sets \(E_t\) of a solution \(u\) to the IMCF:

\begin{align}
    m_H(t)
    =\left\lbrace
    \begin{aligned}
        \frac{(16\pi)^{3/2}}{\sqrt{\vert\partial G_0\vert}}\mathbf{m}_H(\partial E_t) \quad &\text{ if }t>0,\\
        \frac{(16\pi)^{3/2}}{\sqrt{\vert\partial \Omega\vert}}\mathbf{m}_H(\partial \Omega) \quad &\text{ if }t=0,
    \end{aligned}
    \right.
    \stackrel{\eqref{formula: exponential growth of perimeter}}{=}
    \left\lbrace
    \begin{aligned}
        {e^{\frac{t}{2}}}\left(16\pi- \int_{\partial E_t} \H^2 d\sigma\right) \quad &\text{ if }t>0,\\
        \left(16\pi- \int_{\partial \Omega} \H^2 d\sigma\right) \quad &\text{ if }t=0.
    \end{aligned}
    \right.
\end{align}

\begin{remark}
    \label{remark: hawking mass is well-defined}
Note that for a \(\CS^1\)-boundary with \(L^2\)-distributional mean curvature the Hawking mass is still well defined if we replace the classical mean curvature with the distributional mean curvature (see \Cref{definition: distributional mean curvature}). Then, if \(\partial \Omega\) is \(\CS^1\) with \(L^2\)-distributional mean curvature and \(u \in W^{1,1}_{\loc}(M)\cap \CS^0(M) \cap \Lip_{\loc}(M\setminus\overline{\Omega})\), \Cref{proposition: level set regularity in smooth metrics} shows that \(m_H(t)\) is still well defined for all \(t \geq 0\). In particular, this is the case when \((M,g)\) satisfies a Euclidean isoperimetric inequality and \(\Omega\) has continuous variational mean curvature and satisfies \(\Omega = \Omega^1\) in virtue of \Cref{corollary: regularity for continuous variational mean curvature} and \Cref{smooth existence for weak initial data}.
\end{remark}

The Hawking mass is monotone nondecreasing along the IMCF, as first noticed in \cite{geroch_energyextraction_1973}. This monotonicity is pivotal for Huisken-Ilmanen's proof of the Riemannian Penrose Inequality and therefore  thoroughly studied in \cite{huisken_inversemeancurvatureflow_2001}.
Below, we give the monotonicity formula for \(m_H(t)\), that is essentially  Geroch Monotonicity Formula 5.8 in \cite{huisken_inversemeancurvatureflow_2001} under 
slightly weaker hypotheses.

\begin{theorem}\label{theorem: smooth Geroch monotonicity}
Let \((M,g)\) be an oriented Riemannian \(3\)-manifold, with \(H_2(M, \mathbb{Z}) = \{0\}\) and \(g\) a smooth metric. Suppose that \(\Omega \subset M\) is a bounded, open set with connected \(\CS^1\)-boundary and \(L^2\)-distributional mean curvature and assume there exists \(u \in W^{1,1}_{\loc}(M) \cap  \CS^0(M) \cap \Lip_{\loc}(M\setminus \overline{\Omega})\) solution to the IMCF of \(\Omega\). Then, for all \(t \geq s\geq 0\) 
    \begin{equation}\label{eq:Georch-type_MF}
      m_H(t) \geq  m_H(s)+\int_s^t e^{\frac{\tau}{2}}\left(  8\pi - 4\pi \chi(\partial E_{\tau}) + \int_{\partial E_\tau} 2|\nabla \log \H|^2+ \abs{\mathring{\h}}^2+ \sca d\sigma \right)d\tau,
    \end{equation}
    where $\mathring{\h}$ denotes the traceless second fundamental form  and \(\chi(\partial E_t)\) the Euler characteristic.
    In particular,  for all \(t \geq s\geq 0\) it holds
    \begin{equation}\label{formula: smooth Geroch monotonicity}
        m_H(t) \geq m_H(s)  +  \int_s^t e^{\frac{\tau}{2}} \int_{\partial E_\tau} \sca  d\sigma d\tau.
    \end{equation}
\end{theorem}

\begin{proof}
    It follows from \Cref{lemma: sobolev regularity for C1 + H} that \(\partial \Omega \) satisfies
    \begin{equation}\label{eq:condizione-seconda-forma}
            \int_{\partial \Omega} \abs{\h}^2 d\sigma < +\infty,   
    \end{equation}
    so we can apply the \(\H^2\)-Growth Formula 5.7 from \cite{huisken_inversemeancurvatureflow_2001}. This formula is the key ingredient to the monotonicity of the Hawking mass: it ensures that the \(\int \abs{\nabla \log H}\) term in \eqref{eq:Georch-type_MF} is well defined for a.e. \(\tau \in (s,t)\) and one can deduce the validity of \eqref{eq:Georch-type_MF} directly from the validity of the \(\H^2\)-Growth formula.
    To be precise, the \(\H^2\)-Growth formula was proven for solutions to the IMCF of \(\Omega\) in \(\Lip_{\loc}(M)\), however a solution \(u \in \CS^0(M) \cap \Lip_{\loc}(M\setminus \overline{\Omega})\) and \Cref{corollary: uniqueness for variational imcf} are sufficient for their proof (see the approximation procedure in their Step 3). So far we obtained \cref{eq:Georch-type_MF}. To get  \cref{formula: smooth Geroch monotonicity} we first take out all nonnegative terms on the right hand side of \cref{eq:Georch-type_MF}.  Then, by \cite[Proposition 2.5]{benatti-fogagnolo-mazzieri}, if \(H_2(M, \mathbb{Z}) = \{0\}\) and \(\partial \Omega\) is connected,  \(\partial E_t\) is connected for all \(t > 0\) and thus its Euler characteristic satisfies \(\chi(\partial E_t) \leq 2\). 
\end{proof}

\begin{remark}
        Observe that, differently from \cite{huisken_inversemeancurvatureflow_2001}, we do not need \(\Omega\) to be strictly outward minimizing to get \cref{formula: smooth Geroch monotonicity}. This is due to our renormalization \(m_H\) of the mass \(\ma_H\), where we removed the area factor \(\vert \partial G_0\vert  = \vert \partial \Omega^*\vert\).
\end{remark}

Through \eqref{formula: smooth Geroch monotonicity}, we can slightly improve the Sobolev regularity of solutions to the IMCF.

\begin{corollary}
    \label{corollary: W1 3 regularity for IMCF} Let \((M,g)\) be an oriented Riemannian \(3\)-manifold, with \(H_2(M, \mathbb{Z}) = \{0\}\) and \(g\) a smooth metric. Suppose that \(\Omega \subset M\) is a bounded, open set with connected \(\CS^1\)-boundary and \(L^2\)-distributional mean curvature and assume there exists \(u \in W^{1,1}_{\loc}(M) \cap  \CS^0(M) \cap \Lip_{\loc}(M\setminus \overline{\Omega})\) solution to the IMCF of \(\Omega\).  Then, \(u \in W^{1,3}_{\loc}(M) \cap \CS^0(M) \cap \Lip_{\loc}(M\setminus\overline{\Omega})\).
\end{corollary}
\begin{proof}
   For any \(T > 0\) we can use the coarea formula and \eqref{formula: H = nabla u from weak initial data} to write
    \begin{align}
    \label{proof: W1,3 regularity 1}
        \int_{E_T} \abs{\nabla u}^3 d\mu 
        \leq 
        \int_{E_T}e^\frac{u}{2}\abs{\nabla u}^3 d\mu 
        = 
        \int_0^T e^{\frac{t}{2}}\int_{\partial E_t} \abs{\nabla u}^2 d\sigma dt
        = 
        \int_0^T e^{\frac{t}{2}}\int_{\partial E_t} \H^2 d\sigma dt.
    \end{align}
    Next, we apply \eqref{formula: smooth Geroch monotonicity} with \(s=0\) and obtain that for all \(0 < t < T\) it holds
    \begin{align}
        {e^{\frac{t}{2}}}\left(16\pi- \int_{\partial E_t} \H^2 d\sigma\right) 
        \geq 
        \left(16\pi- \int_{\partial \Omega} \H^2 d\sigma\right)
        +
        \int_0^t e^{\frac{\tau}{2}} \int_{\partial E_{\tau}} \sca d\sigma d\tau,
    \end{align}
    and thus
    \begin{align}
        e^{\frac{t}{2}}\int_{\partial E_t} \H^2 d\sigma
        \leq 
        16\pi(e^{\frac{t}{2}}-1) 
        +
        \int_{\partial \Omega} \H^2 d\sigma 
        -
        \int_0^t e^{\frac{\tau}{2}}\int_{\partial E_{\tau}} \sca d\sigma d\tau.
    \end{align}
    After plugging this into \eqref{proof: W1,3 regularity 1} we are left with
    \begin{align}
    \label{proof: W1,3 regularity 2}
        \int_{E_T}\abs{\nabla u}^3 d\mu 
        \leq
        32\pi\left(e^{\frac{T}{2}} - \frac{T}{2} - 1\right) 
        +
        T\int_{\partial \Omega} \H^2 d\sigma 
        -
        \int_0^T \int_0^t e^{\frac{\tau}{2}} \int_{\partial E_{\tau}} \sca d\sigma d\tau dt,
    \end{align}
    and we can use the coarea formula and \(u \in W^{1,1}_{\loc}(M)\) to conclude that 
    \begin{align}
        \int_{E_T}\abs{\nabla u}^3 d\mu 
        &\leq
        32\pi\left(e^{\frac{T}{2}} - \frac{T}{2} - 1\right) 
        +
        T\int_{\partial \Omega} \H^2 d\sigma  + e^{\frac{T}{2}} \norm{\sca}_{L^{\infty}(E_T)} \int_0^T \int_{E_t} \abs{\nabla u}d\mu dt
        \\
        &\leq
        32\pi\left(e^{\frac{T}{2}} - \frac{T}{2} - 1\right) 
        +
        T\int_{\partial \Omega} \H^2 d\sigma  + Te^{\frac{T}{2}} \norm{\sca}_{L^{\infty}(E_T)} 
        \int_{E_T} \abs{\nabla u} d\mu <+\infty.
    \end{align}
    Since \(\lbrace E_T \rbrace_{T>0}\) is an exhaustion of \(M\), we can conclude that \(\abs{\nabla u}\in L^3_{\loc}(M)\).
\end{proof}

For any given function \(f \in \CS^0(M)\), we can consider the following variant of the mass \(m_H(t)\):
\begin{align}
    m_{H,f}(t) = m_H(t) - \int_0^t e^{\frac{s}{2}} \int_{\partial E_s} f d\sigma ds.
\end{align}
If \(\sca(g) \geq f\), then \Cref{theorem: smooth Geroch monotonicity} tells us directly that \(m_{H,f}(t)\) is a monotone function. Crucially, the converse holds true as well, even in a weakened version.

\begin{theorem}
\label{theorem: equivalence between R>0 and monotonicity}
Let \((M,g)\) be an oriented  Riemannian \(3\)-manifold and \(g\) be a smooth metric. Moreover suppose that \(H_2(M, \mathbb{Z}) = \{0\}\) and that \((M,g)\) satisfies a Euclidean isoperimetric inequality. Let \(f\in \CS^0(M)\) be a continuous function. Then, \(\sca(g) \geq f\) is equivalent to the validity of \eqref{formula: scalar curvature lower bounds} for all \(t \geq 0\) for any bounded open set \(\Omega\subset M\) with \(\Omega = \Omega^1\), connected boundary and continuous variational mean curvature.
\end{theorem}

\begin{proof}
Let \(\Omega \subset M\) be an open set with the properties listed in the statement. We know from \Cref{theorem: smooth regularity for variational mean curvature} that \(\partial \Omega\) is a \(\CS^{1,\alpha}\)-surface with continuous distributional mean curvature, so we can combine \Cref{smooth existence for weak initial data} with \Cref{corollary: W1 3 regularity for IMCF} to obtain \(u \in W^{1,3}_{\loc}(M) \cap \CS^0(M) \cap \Lip_{\loc}(M)\) solution to the IMCF of \(\Omega\). In particular, this shows that all terms in \eqref{formula: scalar curvature lower bounds} are well defined. Next, we observe that \eqref{formula: scalar curvature lower bounds} is equivalent to 
\begin{align}
\label{formula: equivalence proof 1}
    \dashint_0^T m_{H,f}(t) d t 
        \geq 
        m_{H,f}(0).
\end{align}
In fact, if \(\varphi \in \CS^0(M)\) is a continuous variational mean curvature for \(\Omega\) we have by definition
\begin{align}
    m_{H,f}(0) = 16\pi -\int _{\partial \Omega} \varphi^2 d\sigma,
\end{align}
and we can we can use \eqref{formula: H = nabla u from weak initial data} and the coarea formula \eqref{formula: general coarea formula} to write
\begin{align}
    \int_0^T m_{H,f}(t)dt 
    &\,\,\,=
    \int_0^T e^{\frac{t}{2}}\left(16\pi -  \int_{\partial E_t} \H^2 d\sigma \right)dt - \int_0^T \int_0^t e^{\frac{s}{2}}\int_{\partial E_s} fd\sigma dsdt\\
    &\stackrel{\eqref{formula: H = nabla u from weak initial data}}{=}
    32\pi \left(e^{\frac{T}{2}} -1\right) - \int_0^T \int_{\partial E_t} e^{\frac{u}{2}} \abs{\nabla u}^2d\sigma dt - \int_0^T \int_0^t \int_{\partial E_s} e^{\frac{u}{2}}fd\sigma dsdt\\
    &\stackrel{\eqref{formula: general coarea formula}}{=}
    32\pi \left(e^{\frac{T}{2}} -1\right) - \int_{E_T} e^{\frac{u}{2}} \abs{\nabla u}^3d\mu - \int_0^T \int_{E_t} fe^{\frac{u}{2}} \abs{\nabla u}d\mu dt.
\end{align}
Because of this, it is enough to prove that \(\sca(g) \geq f\) is equivalent to the validity of \eqref{formula: scalar curvature lower bounds} for all open sets as in the statement of the theorem.\\

One implication is straightforward: by combining \Cref{remark: hawking mass is well-defined} and \Cref{theorem: smooth Geroch monotonicity} we obtain \( m_{H,f}(t) \geq m_{H,f}(0)\) for all \(t \geq 0 \), and after integrating over $[0, T]$, we reach \eqref{formula: equivalence proof 1}.\\

For the converse implication we need more work. Fix $p \in M$, our is to show that if \eqref{formula: equivalence proof 1} is valid, then $\sca(p) -f(p)\geq 0$.
For small enough radii, \(\partial B_r(p)\) is diffeomorphic to \(\mathbb{S}^2\), smooth, strictly mean-convex and strictly outward minimizing (see \cite[Lemma 2.6.3]{Kai_thesis}). Furthermore, by \Cref{remark: regularity gives variational mean curvature} $B_r(p)$ has continuous variational mean curvature. Let then $\Omega =  B_r(p)$ and let \(u\in \Lip_{\loc}(M)\) be a solution to the IMCF of \(\Omega\), which exists by \Cref{remark: properness implies existence} and \(C_{iso}(g) >0\).
By the Smooth Start Lemma 2.4 of \cite{huisken_inversemeancurvatureflow_2001}, $u$ is smooth and nondegenerate up to $\partial B_r$, thus the smoothness of the flow shows that $m_H(t)$ is smooth for $t \in [0, T]$, if $T$ is small enough. Then, since \(f \in \CS^0(M)\), \(m_{H,f}(t)\) is \(\CS^1\) in \([0,T]\) and we can use \eqref{formula: equivalence proof 1} to compute
\begin{align}
0 
&\leq 2\lim_{T \to 0^+}\frac{\int_0^T m_{H,f}(t) d t  - Tm_{H,f}(0)}{T^2} \\
&=
2\lim_{T \to 0^+}\frac{\int_0^T m_{H}(t) d t -\int_0^T \int_0^t e^{\frac{s}{2}}\int_{\partial E_s} fd\sigma ds dt - Tm_{H}(0) }{T^2} \\
&= 
m_H'(0) - \int_{\partial B_r} f d\sigma
=
\int_{\partial B_r} \sca(g) - f + \abs{\mathring{\h}}^2 + 2\abs{\nabla \log \H}^2 d\sigma.\label{eq:conto-gerochsmooth}
\end{align}
The last equality is readily obtained combining the evolution equation of the Willmore functional together with Gauss equation and Gauss-Bonnet theorem - again, connectedness is crucial here (see \cite{huisken_inversemeancurvatureflow_2001}, or \cite[Section 2.1]{benatti-fogagnolo-survey} for a direct derivation). Then, from the classical Taylor expansion of a Riemannian metric in normal coordinates (see e.g. \cite[(3.4)]{schoen-yau-lectures}), one can deduce
\begin{equation}
\label{eq:control-expansion}
\sup_{\partial B_r}\left( |\mathring{\h}|^2 + |\nabla \log \H|^2\right) \leq \kst r^2 .
\end{equation}
After combining \eqref{eq:conto-gerochsmooth} and \eqref{eq:control-expansion}, we conclude that
\begin{equation}
  0\leq \lim_{r\to 0^+}\dashint_{\partial B_r} \sca(g) -f + |\mathring{\h}|^2 + 2|\nabla \log \H|^2 d \sigma = \sca(g)(p) -f(p).  
\end{equation}
\end{proof}

\section{Stability}
\label{section: stability}

A first test of the robustness of our definition of scalar curvature lower bounds is its stability. This section culminates in the proof of this exact property. In particular, we show that
the limit of a sequence of \(\CS^0\)-manifolds that satisfy a uniform isoperimetric inequality and a scalar curvature lower bound  inherits a  scalar curvature lower bound. To this aim, in the entire section we consider a \(\CS^0\)-Riemannian manifold \((M,g)\) and a sequence \(\lbrace g_k\rbrace_{k\in\mathbb{N}}\) of continuous Riemannian metrics on \(M\) which converge locally uniformly to \(g\).
The setting of \(\CS^0\)-manifold carries a series of technicalities which we deal with in \Cref{lemma: C0 Gromov approximation}, \Cref{proposition: sobolev regularity for IMCF} and \Cref{corollary: lsc of gradient terms}.\\
We begin by constructing a sequence of approximating connected sets which converge to \(\Omega\subset M\), and their Willmore functionals converge to the one of \(\Omega\)

\begin{proposition}\label{lemma: C0 Gromov approximation}
Suppose that \(M\) has dimension \(3\) and \(H_2(M, \mathbb{Z})=\lbrace 0\rbrace\), and that \(\Omega\subset M\) is a bounded open set with \(\Omega = \Omega^1\), connected boundary and continuous variational mean curvature \(\varphi\) with respect to \(g\) in an open neighborhood \(A\) of \(\partial \Omega\). Then, there exist two bounded open sets \(U, W \subset M\) with \(U\) connected, satisfying
        \[
        U \subset \subset \Omega \subset \subset W 
        \quad \text{and} \quad
        V = W \setminus \overline{U}\subset\subset A,
        \]
as well as a sequence of open sets $\Omega_k$ with $U \subset\subset \Omega_k \subset\subset W$, with the following properties
\begin{itemize}
    \item[1)] \(\Omega_k\) converges strictly to \(\Omega\)  in \(\BV(M,g)\)
     \item[2)] \(\partial \Omega_k\) converges to \(\partial\Omega\) both in Hausdorff distance and weakly\(^*\) as measures;
    \item[3)] for all \(k\in\mathbb{N}\) the sets \(\Omega_k\) and \(\partial\Omega_k\) are connected;
\item[4)] each \(\Omega_k\)  has continuous variational mean curvature $\overline{\varphi}$ with respect to $g_k$ in $V$ and 
     \begin{align}
        \label{formula: convergence of willmore in gromov approx}
            \int_{\partial \Omega_k} \overline{\varphi}^2 d\sigma_k 
            \rightarrow
            \int_{\partial \Omega} \varphi^2 d\sigma.
        \end{align}
  \end{itemize}
\end{proposition}
    \begin{proof}  We begin the proof by choosing both \(U\) and \(W\).   Let \(B\supset\supset\Omega\) be a geodesic ball. Since the \(g_k\) converge uniformly to \(g\) on \(B\), there exists a constant \(\kst_{iso}(B)>0\) such that \(\kst_{iso}(B,g_k)\geq \kst_{iso}(B)\) for all \(k \in \N\), where \(\kst_{iso}(B,g_k)\) are constants satisfying \eqref{formula: local isoperimetric inequality} on \((B,g_k)\).  By \Cref{theorem: regularity Theorem for variational mean curvature} \(\partial \Omega\) is a connected locally flat \(\CS^{0,\alpha}\)-surface.  Since \(M\) is also connected, both \(\Omega\) and \(M \setminus\overline{\Omega}\) are connected. Then, it is possible to find two open sets \(U,W\) so that \(U\) is connected, \(W \subset \subset  B\) and \(M \setminus\overline{W}\) is connected.  Moreover for all \(k \in \N\) it holds
        \begin{align}
        \label{proof: smallness condition on V}
            \abs{V}_k^{\frac{1}{3}} < \frac{C_{iso}(B)}{\norm{\varphi}_{\infty,B} + \norm{d_{\partial \Omega}}_{\infty, B}},
        \end{align}
    where \(d_{\partial \Omega}:M \to \R\) is the signed distance function that is positive inside \(\Omega\). \\
 \(\mathbf{\underline{Step \, 1 }}:\)
        Let \(\overline{\varphi}: M \rightarrow\R\) be the continuous function defined by 
        \begin{align}
            \overline{\varphi} = \varphi + d_{\partial \Omega}.
        \end{align}
        For all \(k \in \N\) and any bounded measurable set \(F\subset M\), we consider the functionals
        \begin{align}
            J_k(F) = \Per_k(F) - \int_{F}\overline{\varphi} d\mu_k, 
        \end{align}
        By the direct method in the calculus of variations for all \(k \in \N\) there exists a set of finite perimeter \(\Omega_k\) with \( \Omega_k \Delta \Omega \subset V\) and 
        \begin{align}
            J_k (\Omega_k) \leq J_k (F) \quad \forall F\subset M \text{ such that } F\Delta \Omega \subset V.
        \end{align}
        In particular, \(\overline{\varphi}\) is a continuous variational mean curvature for \(\Omega_k\) in \(V\) and it holds that
        \begin{align}
            J_k(\Omega_k) \leq J_k (\Omega).
        \end{align}
        This inequality ensures that the perimeters of the \(\Omega_k\) are equibounded in \((M, g)\):
        \begin{align}
            \Per(\Omega_k) 
            \lesssim 
            \Per_k (\Omega_k) \leq \Per_k(\Omega) + 2 \int_{V}\abs{\overline{\varphi}}d\mu_k 
            \lesssim
            \Per(\Omega) + 2 \int_V\abs{\overline{\varphi}}d\mu <+\infty.
        \end{align}
Then, up to subsequences, \(\Omega_k\) converges weakly in \(\BV(W)\) and pointwise a.e. in \(M\) to a set \(E \subset W\) of finite perimeter with respect to \(g\) (see \Cref{Theorem: compactness for BV functions}). Moreover, the pointwise convergence ensures that, up to modifications of \(E\) in a negligible set,  \(E\Delta \Omega \subset V\). 

Our goal is to show that \(E\) coincides with \(\Omega\) outside of a negligible set. To this aim, for any bounded measurable \(F \subset M\) we consider the functional 
        \begin{align}
            J(F) = \Per(F) - \int_{F}\overline{\varphi} d\mu
        \end{align}
and we compare it to \eqref{formula: variational mean curvature}. From the lower semicontinuity of the perimeter and the uniform convergence of the \(g_k\) to \(g\) on \(W\) we have
        \begin{align}
        \label{proof: gromov approx limit variational problem}
            J (E) \leq J(F) \quad \forall F\subset M \text{ such that } F \Delta\Omega \subset V.
        \end{align}
Since \(\varphi\) is a variational mean curvature for \(\Omega\) in \(A\) and \(\Omega \Delta E \subset V \subset \subset A\) we have
        \begin{align}
            \Per(\Omega;A) - \int _{\Omega\cap A} \varphi d\mu            
            \leq 
            \Per(E;A) - \int_{ E\cap A}\varphi d\mu.
        \end{align}
        On the other hand, plugging \(F = \Omega\) in \eqref{proof: gromov approx limit variational problem} gives us 
        \begin{align}
            \Per(E) - \int _{E} \overline{\varphi} d\mu 
            \leq
            \Per(\Omega) - \int_{\Omega} \overline{\varphi} d\mu.
        \end{align}
        By summing the two inequalities, using \(\Omega \Delta E \subset \subset A\), and recalling that \(\overline{\varphi}-\varphi =  d_{\partial\Omega}\)
        \begin{align}
            0
            \leq 
            \int_{\Omega \setminus E}d_{\partial \Omega} d\mu
            \leq
            \int_{E \setminus \Omega}d_{\partial \Omega} d\mu 
            \leq 0, 
        \end{align}
        which forces \(\mu(\Omega \setminus E) = \mu(E \setminus\Omega) = 0\), and thus \(E = \Omega\) up to a negligible set. We can improve the convergence of \(\Omega_k\) to \(\Omega\) from weak to strictly since
        \begin{align}
            J(\Omega) \leq \liminf_{k\rightarrow\infty} J_k (\Omega_k) \leq \lim_{k \rightarrow\infty} J_k (\Omega) = J(\Omega), 
        \end{align}
        and thus 
        \begin{align}
            \lim_{k \rightarrow \infty} \Per (\Omega_k) 
            = 
            \lim_{k \rightarrow \infty} \Per_k (\Omega_k) 
            = 
            \Per (\Omega).
        \end{align}
        
           \(\mathbf{\underline{Step \, 2}}:
           \)  
           First of all, as we already know that \(\Per_k(\Omega_k)\rightarrow\Per(\Omega)\), so we can use Proposition 1.80 of \cite{ambrosiofuscopallara_BVfunctions_2000} to get \(\haus^{2}_k \resmes \partial^* \Omega_k \rightarrow\haus^{2} \resmes \partial \Omega\) weak\(^*\) as measures on \(M\).
             
           We use \(\Omega^1_k\) as a representative for \(\Omega_k\), and thus \(\partial \Omega_k\) denotes the topological boundary of \(\Omega_k^1\).
            The next step is to show that \(\partial\Omega_k \rightarrow \partial\Omega\) in Hausdorff distance. First, suppose by contradiction that there exists a (non relabeled) subsequence \(\Omega_k\) and a \( \delta > 0\) for which
        \begin{align}
            \sup_{x \in \partial\Omega_k} d(x, \partial\Omega) \geq 2\delta \quad \text{for all }k \in \N.
        \end{align}
        Our goal is to reach a contradiction with the \(L^1\)-convergence of the \(\Omega_k\) to \(\Omega\). By hypothesis, there exists a sequence of points \(x_k \in \partial \Omega_k\) which satisfy one of the following two conditions:
        \begin{align}
            (a)\ x_k \in \overline{V} \setminus \overline{\Omega} 
             \text{ and } B_{2\delta}(x_k) \cap \Omega = \emptyset;
            \quad (b)\
            x_k \in \overline{V} \cap {\Omega} \text{ and }B_{2\delta}(x_k) \setminus \Omega = \emptyset.
        \end{align}
        Without loss of generality, we can suppose that \(2\delta < \inf_{x \in W}d(x, \partial B) \), so that \(B_{2\delta}(x_k) \subset B \).\\
        
        Since the \(g_k\) converge uniformly to \(g\) on \(B\), it is possible to find \(\overline{k}\in \N\) such that \(g_k\) and \(g\) are \(1\)-close on \(B\) for all \(k \geq \overline{k}\), which, by \eqref{formula: inclusione palle}, gives that \(B^k_\delta(x_k) \subset B_{2\delta}(x_k)\).
        If \(x_k\) satisfies the condition \((a)\), for all \(0< r< \delta\) we have \(B_r^k(x_k) \cap \Omega_k \subset B_{2\delta}(x_k) \cap\Omega_k  \subset V\) since \(\Omega_k \subset W\) and \(B_{2\delta}(x_k) \cap \overline{U} \subset B_{2\delta}(x_k) \cap \Omega = \emptyset\). Then, \Cref{proposition: two sided density estimates} tells us that, put
        \begin{align}
            r^{(k)}_{1/2} 
            = 
            \frac{C_{iso}( B,g_k)}{2C_A(B,g_k)^{\frac{1}{3}}} \left(\norm{\overline{\varphi}}_{L^{\infty}(B)}+1\right)^{-1},
        \end{align}
        for all \(0 < r < \min\lbrace \delta, r^{(k)}_{1/2}\rbrace\) it holds
        \begin{align}
            \abs{B_r^k(x_k) \cap \Omega_k}^{\frac{1}{3}}_k \geq \frac{1}{12}C_{iso}(B,g_k) r.
        \end{align}
        Notice that the condition \(B^k_r(x_k) \cap \Omega_k \subset V\) is sufficient to apply \Cref{proposition: two sided density estimates} because the minimization problem for \(J_k\) allows more competitors than \eqref{formula: variational mean curvature}.
        Similarly, we also obtain that if \(x_k\) satisfies the condition \((b)\) then for all \(0 < r < \min\lbrace \delta, r^{(k)}_{1/2}\rbrace\) it holds 
        \begin{align}
            \abs{B_r^k(x_k) \setminus \Omega_k}^{\frac{1}{3}}_k \geq \frac{1}{12}C_{iso}(B,g_k) r.
        \end{align}
        Since for all \(k \geq \overline{k}\) we have that \(g_k\) and \(g\) are \(1\)-close on \(B\), it is possible, see \Cref{lemma: stability of local geometric constants}, to find a constant \(C_A>0\) such that 
        \begin{align}
            C_A(B, g_k) \leq C_A
            \quad \text{for all }k \geq \overline{k}.
        \end{align}
        Then, since \(C_{iso}(B,g_k) \geq C_{iso}(B)\), it follows that for all \(k \geq \overline{k}\) we have
        \begin{align}
            r^{(k)}_{1/2} \geq r_{1/2} = \frac{C_{iso}( B)}{2C_A^{\frac{1}{3}}} \left(\norm{\overline{\varphi}}_{L^{\infty}(B)}+1\right)^{-1}.
        \end{align}
        Put \(\overline{r} = \min\lbrace \delta/2, r_{1/2}\rbrace\), we can conclude that for all  \(x_k\) satisfying the condition \((a)\) with \({k} \geq \overline k\) it holds 
        \begin{align}
            \abs{\Omega_k \setminus \Omega} 
            \geq 
            \abs{\Omega_k \cap B^k_{\overline{r}}(x_k)}
            \gtrsim
            \abs{\Omega_k \cap B^k_{\overline{r}}(x_k)}_k 
            \geq 
            \frac{1}{12^3}C_{iso}(B)^3 \overline{r}^3,
        \end{align}
        while for all  \(x_k\) satisfying the condition \((b)\) with \({k} \geq \overline{k}\) it holds
        \begin{align}
            \abs{\Omega \setminus \Omega_k} 
            \geq 
            \abs{B^k_{\overline{r}}(x_k)\setminus \Omega_k}
            \gtrsim
            \abs{B^k_{\overline{r}}(x_k)\setminus \Omega_k}_k 
            \geq 
             \frac{1}{12^3}C_{iso}(B)^3 \overline{r}^3.
        \end{align}
        From this, we reach a contradiction with the \(L^1\)-convergence of \(\chi_{\Omega_k}\) to \(\chi_{\Omega}\) since
        \begin{align}
            0 =\lim_{k \to \infty} \abs{\Omega_k \Delta \Omega} 
            \geq
             \frac{1}{12^3}C_{iso}(B)^3 \overline{r}^3 >0.
        \end{align}
        Then, we can conclude that
        \begin{align}
            \lim_{k \to \infty} \sup_{x \in \partial \Omega_k} d(x, \partial \Omega) = 0,
        \end{align}
        which in particular shows that \(\partial \Omega_k \subset V\) for all \(k\) large enough. Now, we can use \Cref{proposition: two sided density estimates} and \Cref{theorem: regularity Theorem for variational mean curvature} to show that \(\partial \Omega_k = \partial^*\Omega_k\), that it is a locally flat \(\CS^{0,\alpha}\)-surface, for some \(\alpha \in (0,1)\), and that \(\Omega_k\) is open with \(U \subset \subset \Omega_k \subset \subset W\). \textbf{Going forward, we discard all \(\Omega_k\) which do not satisfy \(\partial \Omega_k \subset V\)}.\\

        Next, suppose by contradiction that there exists a (non relabeled) subsequence \(\Omega_k\) and a \(\delta > 0\) for which 
        \begin{align}
            \sup_{x \in \partial \Omega} d(x, \partial \Omega_k) \geq 2\delta \quad \text{for all }k \in \N.
        \end{align}
        Then, there exists a sequence of points \(x_k \in \partial \Omega\) for which \(B_{2\delta}(x_k) \cap \partial \Omega_k = \emptyset\). Since \(\partial \Omega_k = \partial^*\Omega_k\), for each \(k \in \N\) we have either \(B_{2\delta}(x_k) \subset \Omega_k\) or \(B_{2\delta}(x_k) \subset M \setminus \overline{\Omega}_k\). From this, a density argument for \(\Omega\) based on \Cref{proposition: two sided density estimates}, analogous to the one we used before for the \(\Omega_k\), leads to a contradiction with the \(L^1\)-convergence of \(\chi_{\Omega_k}\) to \(\chi_\Omega\). We can conclude that the \(\partial\Omega_k\) converge in Hausdorff distance to \(\partial\Omega\).\\
        
        \(\mathbf{\underline{Step \, 3}}: 
        \)
Fix \(k \in \N\), and let \(\Omega_{k,0}\) be the connected component of \(\Omega_k\) which contains \(U\).
Suppose that \(C\subset M\) is another connected component of \(\Omega_k\). Then \(C \subset \subset V\) and \((\Omega_k \setminus C) \Delta \Omega \subset V \). This shows that \(\Omega_k \setminus C\) is a valid competitor for \(J_k\), so we can compare it with \(\Omega_k\) and obtain 
        \begin{align}
            \Per_k(\Omega_k) - \int_{\Omega_k} \overline{\varphi} d\mu_k 
            \leq 
            \Per_k(\Omega_k \setminus C) - \int_{\Omega_k \setminus C} \overline{\varphi} d\mu_k.
        \end{align}
        Since \(\partial \Omega_k\) is locally flat, \(\Per_k(\Omega_k) - \Per_k(\Omega_k \setminus C) = \Per_k(C)\). Then, combining the local isoperimetric inequality \eqref{formula: local isoperimetric inequality} with the above inequality we have
        \begin{align}
           \kst_{iso}(B)\abs{C}^{\frac{2}{3}}_k
            \stackrel{\eqref{formula: local isoperimetric inequality}}{\leq}      \Per_k(C) 
            \leq 
            \int_{C} \overline{\varphi} d\mu_k
            \leq
            \norm{\overline{\varphi}}_{\infty, V} \abs{C}_k 
            \leq
            (\norm{\varphi}_{\infty,B} + \norm{d_{\partial \Omega}}_{\infty, B} ) \abs{C}_k^{\frac{2}{3}}\abs{V}_k^{\frac{1}{3}}.  
        \end{align}
        which, because of \eqref{proof: smallness condition on V}, is only possible if \(\abs{C}=0\). Then, \(\Omega_k\) is connected for all \(k \in \N\). \\
        Since \(M \setminus\overline{W}\) is connected, it similarly follows from \eqref{proof: smallness condition on V} that \(M \setminus\overline{\Omega}_k\) is also connected. Assume finally, for a contradiction, that $\partial \Omega$ consists in many connected components, say $\partial \Omega = \Sigma_1 \sqcup \Sigma_2$, where $\Sigma_1$ is a connected closed hypersurface and $\Sigma_2$ is nonempty. 
        Since $H_2(M, \mathbb{Z}) = \{0\}$, by \cite[Proposition 1.7.17]{martelli-introduction}
        $\Sigma_1$ is separating, that is $M \setminus \Sigma_1$ consists of two connected open components $C_1$ and $C_2$. Since $\Omega$ and $M\setminus \overline{\Omega}$ are connected, they must belong to two distinct such components, say $\Omega \subset C_1, M\setminus\overline{\Omega} \subset C_2$. Let $q \in \Sigma_2$. Then, it must belong to one of the $C_i$'s only, say $C_1$. Then, for a sufficiently small radius $r$, $B_r(q) \subset C_1$. On the other hand, $B_r(q)$ contains both points of $\Omega$ and $M\setminus \overline{\Omega}$, a contradiction.

        \(\mathbf{\underline{Step \, 4}}: 
        \)
        We can use the convergence \(\haus^{2}_k \resmes \partial \Omega_k \rightarrow\haus^{2} \resmes \partial \Omega\) weak\(^*\) as measures on \(M\) to get
        \begin{align}
             \lim_{k \rightarrow\infty}\int_{\partial \Omega_k} \overline{\varphi}^2 
             d\haus^{2}_k
            =
            \int_{\partial \Omega} \overline{\varphi}^2 
             d\haus^{2}
              =
            \int_{\partial \Omega} \varphi^2 
             d\haus^{2}.
        \end{align}
        This concludes the proof.
    \end{proof}

\begin{remark}
The first step of the previous result repeats almost identically the proof of \cite[Lemma 6.2]{huisken_inversemeancurvatureflow_2001}. Moreover, it can be rephrased in the language of \(\Gamma\)-convergence: the functional \cref{formula: variational mean curvature} is the \(\Gamma\)-limit of the sequence of functionals \(J_k(F)\).
\end{remark}

Next, we show that under additional hypotheses on the approximating sequences of \Cref{theorem: C0 compactness theorem} we can improve the regularity of the limit solutions.

\begin{proposition}
    \label{proposition: sobolev regularity for IMCF}
     In addition to the hypotheses of \Cref{theorem: C0 compactness theorem}, assume also:
     \begin{enumerate}
         \item the manifold \(M\) is oriented, has dimension \(3\) and \(H_2(M, \mathbb{Z})=\lbrace 0\rbrace\), and \((M,g)\) satisfies an Euclidean isoperimetric inequality. 
         \item the metrics \(g_k\) have scalar curvature bounded below by \(f_k\in \CS^0(M)\) in the sense of \Cref{definition: scalar curvature lower bounds}, and there exists a function \(f \in \CS^0(M)\) such that 
         \begin{align}
         \label{formula: convergence of scalar curvature lower bounds}
             (f_k-f)^- \chi_{M \setminus\overline{\Omega}_k} \xrightarrow[k \to \infty]{} 0 \quad \text{in }L^{3/2}_{\loc}(M);
         \end{align}
        \item the sets \(\Omega_k\) have connected boundary and continuous variational mean curvatures \(\varphi_k\) with respect to \(g_k\) in some open neighborhood of \(\partial \Omega_k\), and they satisfy
        \begin{align}
        \label{formula: willmore upper bounds}
            \sup_{k \in \N} \int _{\partial \Omega_k} \varphi_k^2 d\sigma_k <+\infty.
        \end{align}
    \end{enumerate}
     Then, the solution \(u\) to the IMCF of \(\Omega\) is in \( W^{1,3}_{\loc}(M)\), and, up to a subsequence, we have 
    \begin{equation}
           \text{\(u_k \to u\) weakly in \(W^{1,3}_{\loc}(M)\)},
    \end{equation}
    \begin{equation}
        \text{\(\theta_k\abs{\nabla^k u_k} \to \abs{\nabla u}\) weakly in \(L^3_{\loc}(M)\)},
    \end{equation}
    where \(\theta_k = d\mu_k/d\mu\).
\end{proposition}
\begin{proof}
    By \Cref{theorem: C0 compactness theorem}, we already know that there exists a solution \(u\in \DBVL{M}\) to the IMCF of \(\Omega\) in \((M,g)\) and that the solutions \(u_k\) to the IMCF of \(\Omega_k\) in \((M,g_k)\) are locally equibounded and satisfy
    \begin{align}
        u_k \to u \quad \text{weakly in }\BV_{\loc}(M) 
        \quad \text{and} \quad 
        \abs{D^ku_k} \to \abs{Du} \quad \text{weakly\(^*\) as measures on }M \setminus \overline{\Omega}.
    \end{align}
     We further need uniform \(L^3\)-gradient bounds for the \(u_k\), so that we can apply \Cref{lemma: Sobolev compactness} to improve the regularity of \(u\).
   From \Cref{definition: scalar curvature lower bounds} we know that \(u_k \in W^{1,3}_{\loc}(M, g_k) = W^{1,3}_{\loc}(M)\) for all \(k \in \N\), and that for all \(t \geq 0\) it holds
    \begin{align}
         32\pi\left(e^{t/2} -1\right) 
    - 
    \int_{E^k_t} e^{\frac{u_k}2} \abs{\nabla^k u_k}^3 d\mu_k
    -
    \int_0^t\int_{E^k_s} f_k e^{\frac{u_k}{2}}\abs{\nabla^k u_k}d\mu_k ds
    \geq 
    t\left(16\pi -\int_{\partial \Omega_k} \varphi_k^2 d\haus_k^2 \right),
    \end{align}
    where \(E^k_t = \lbrace u_k <t\rbrace^1\). Then, \eqref{formula: willmore upper bounds} gives us that 
    \begin{align}
        \label{proof: sobolev regularity 0}
        \int_{E^k_t} \abs{\nabla^k u_k}^3 d\mu_k 
        \leq
        C_1(t) -
    \int_0^t\int_{E^k_s} f_k e^{\frac{u_k}{2}}\abs{\nabla^k u_k}d\mu_kds,
    \end{align}
    where \(C_1(t)>0\) is a constant that depends on \(t\) but not on \(k\).
    To proceed, decompose \(f_k\) as \(f_k = f + (f_k-f)^+ - (f_k-f)^-\) and estimate
    \begin{align}
        -&\int_0^t\int_{E^k_s} f_k e^{\frac{u_k}{2}}\abs{\nabla^k u_k}d\mu_k ds
        = 
        \int_0^t\int_{E^k_s} (-f -(f_k-f)^+ + (f_k-f)^-) e^{\frac{u_k}{2}}\abs{\nabla^k u_k}d\mu_k ds
        \\
        \leq 
        &\int_0^t\int_{E^k_s} (\abs{f} + (f_k-f)^-) e^{\frac{u_k}{2}}\abs{\nabla^k u_k}d\mu_k ds
        \leq
        te^{\frac{t}{2}} \int_{E_t^k} (\abs{f} + (f_k-f)^-)\abs{\nabla^k u_k}d\mu_k.
    \end{align}
    Since \(\abs{\nabla^k u_k} = 0\) on \(\Omega_k\), the above estimate can be rewritten  using Hölder inequality as
    \begin{align}
        -&\int_0^t\int_{E^k_s} f_k e^{\frac{u_k}{2}}\abs{\nabla^k u_k}d\mu_k ds
        \leq
        te^{\frac{t}{2}} \int_{E_t^k} \left(\abs{f} + (f_k-f)^-\chi_{M \setminus \overline{\Omega}_k} \right)\abs{\nabla^k u_k}d\mu_k
        \\
        \leq
        &te^{\frac{t}{2}}
        \left(\int_{E_t^k}\abs{\nabla^k u_k}^3d\mu_k \right)^{\frac{1}{3}} \left(\norm{f}_{L^{3/2}(E^k_t, g_k)} + \norm{(f_k-f)^-\chi_{M \setminus\overline{\Omega}_k}}_{L^{3/2}(E^k_t, g_k)} \right)\\ 
\leq&
   te^{\frac{t}{2}}
        \left(\int_{E_t^k}\abs{\nabla^k u_k}^3d\mu_k \right)^{\frac{1}{3}}
        \left(\norm{f}_{L^{3/2}(B_t, g_k)} + \norm{(f_k-f)^-\chi_{M \setminus\overline{\Omega}_k}}_{L^{3/2}(B_t, g_k)} \right).\label{proof: sobolev regularity 1}
    \end{align}
 In the inequality we use that,
    under our hypotheses, \eqref{formula: properness estimate} ensures that for all \(t > 0\) there exists a bounded open set \(B_t \subset M\) such that \(E^k_t \subset B_t\) for all \(k \in \N\). 
    We then use the local uniform convergence of \(g_k\) to \(g\) and \eqref{formula: convergence of scalar curvature lower bounds} to conclude
    \begin{align}
    \label{proof: sobolev regularity 2}
        -&\int_0^t\int_{E^k_s} f_k e^{\frac{u_k}{2}}\abs{\nabla^k u_k}d\mu_kds
        \leq
        C_2(t) (1+\varepsilon_k)\left(\int_{E_t^k}\abs{\nabla^k u_k}^3d\mu_k \right)^{\frac{1}{3}},
    \end{align}
    where \(C_2(t) > 0\) is a constant that depends on \(t\) but not on \(k\), and \(\varepsilon_k>0\) is a sequence of numbers with \(\varepsilon_k \to 0\). 
Plugging \eqref{proof: sobolev regularity 2} into \eqref{proof: sobolev regularity 0} we get  
    \begin{align}
        \int_{E_t^k}\abs{\nabla^k u_k}^3d\mu_k 
        \leq 
        C_1(t) +C_2(t) (1+\varepsilon_k)\left(\int_{E_t^k}\abs{\nabla^k u_k}^3d\mu_k \right)^{\frac{1}{3}}.
    \end{align}
    From this, we can deduce that for all \(t > 0\) there exists \(C_3(t) > 0\) such that 
    \begin{align}
        \int_{E_t^k}\abs{\nabla u_k}^3d\mu_k  \leq C_3(t).
    \end{align}
    Since the \(u_k\) are locally equibounded, for any bounded open set \(U\) there exists \(T >0\) for which \(U \subset E^k_T\) for all \(k \in \N\), so we have that 
    \begin{align}
    \label{proof: L3 gradient estimate}
        \int_{U}\abs{\nabla u_k}^3d\mu
        \lesssim 
        \int_{U}\abs{\nabla^k u_k}^3d\mu_k 
        \leq
        \int_{E_T^k}\abs{\nabla^k u_k}^3d\mu_k 
        \leq C_3(T).
    \end{align}
    Then, \(u \in W^{1,3}_{\loc}(M)\) and \(u_k \) converge weakly to \(u\) in \(W^{1,3}_{\loc}(M)\) up to subsequences (see \Cref{lemma: Sobolev compactness}). 
    Next, observe that it follows from the weak compactness of \(L^3_{\loc}(M)\) that \(\theta_k\abs{\nabla^k u_k}\) converges weakly to some function \(h \in L^3_{\loc}(M)\), up to a subsequence. In particular, it must also hold that 
    \begin{align}
        \abs{D^ku_k} = \theta_k\abs{\nabla^k u_k} \mu\xrightarrow[k \to \infty]{} h\mu \quad \text{ weakly\(^*\) in }M,
    \end{align}
    Since we already know that \(\abs{D^ku_k}\) converges weakly\(^*\) to \(\abs{Du}\) on \(M \setminus\overline{\Omega}\), we must have \(h = \abs{\nabla u}\) a.e. on \(M \setminus\overline{\Omega}\). On the other hand, for all \(\psi \in \CS^0_c(\Omega)\) it holds that
    \begin{align}
        \abs{\int_{\Omega} \psi h d\mu}
        &=
        \lim_{k \to \infty} \abs{\int_{\Omega} \psi \theta_k\abs{\nabla^k u_k} d\mu}
        =
        \lim_{k \to \infty}  \abs{\int_{\Omega \setminus {\Omega}_k}  \psi \abs{\nabla^k u_k}d\mu_k} 
        \\
        &\leq 
        \lim_{k \to \infty} \norm{\psi}_\infty \abs{\Omega \setminus \Omega_k}^{\frac{2}{3}}_k\left(\int_\Omega\abs{\nabla^k u_k}^3d\mu_k\right)^{\frac{1}{3}}
        =0. \label{proof: sobolev regularity 3}
    \end{align}
    In the last equality, we used the convergence of \(\chi_{\Omega_k}\) to \(\chi_\Omega\) in \(L^1(M)\) and \eqref{proof: L3 gradient estimate}. From \eqref{proof: sobolev regularity 3} we find that \(h = 0\) inside \(\Omega\), so \(h = \abs{\nabla u}\) a.e. on \(M\) and \(\theta_k\abs{\nabla^k u_k} \rightharpoonup\abs{\nabla u}\) weakly in \(L^3_{\loc}(M)\) up to a subsequence. 
\end{proof}

Pushing even further the computations of \Cref{proposition: sobolev regularity for IMCF}, we also obtain lower semicontinuity for the integral terms in \eqref{formula: scalar curvature lower bounds}, which builds towards the stability of scalar curvature lower bounds.

\begin{corollary}
    \label{corollary: lsc of gradient terms}
    In the hypotheses of \Cref{proposition: sobolev regularity for IMCF}, for all \(t>0\) we have the following
    \begin{align}
        \int_{E_t} e^\frac{u}{2} \abs{\nabla u}^3 d\mu 
        \leq 
        &\liminf_{k \to \infty} \int_{E^k_t} e^\frac{u_k}{2} \abs{\nabla^k u_k}^3 d\mu_k,    \label{formula: lsc of gradient terms 1}\\
        \int_0^t\int_{E_s} fe^\frac{u}{2} \abs{\nabla u} d\mu ds
        \leq 
        &\liminf_{k \to \infty} \int_0^t\int_{E^k_s} f_k e^\frac{u_k}{2} \abs{\nabla^k u_k} d\mu_kds \label{formula: lsc of gradient terms 2}.
    \end{align}
\end{corollary}
\begin{proof}
    We start with \eqref{formula: lsc of gradient terms 1}. To prove it, we show that for a.e. \(t > 0\) it holds 
    \begin{align}
    \label{proof: lsc proof 1}
        \chi_{E^k_t} e^{\frac{u_k}{6}} \theta_k \abs{\nabla^k u_k} 
        \xrightarrow[k \to \infty]{}
        \chi_{E_t} e^{\frac{u}{6}} \abs{\nabla u} 
        \quad \text{weakly in }L^3(M).
    \end{align}
Assume that \(\abs{\lbrace u = t\rbrace} = 0\). Then \(\chi_{E^k_t} \to \chi_{E_t}\) pointwise a.e.\,in M since for all \(k \in \N\) it holds \(\abs{E^k_t \Delta \lbrace u_k <t\rbrace} = 0\) and \(  \abs{E_t \Delta \lbrace u<t\rbrace}=0\), and \(\chi_{\lbrace u_k <t\rbrace} \to \chi_{\lbrace u <t \rbrace}\) a.e.\,in \(M\) when \(u_k \to u\) pointwise a.e.\,in M  and \(\abs{\lbrace u = t\rbrace}=0\).
We already observed in the proof of \Cref{proposition: sobolev regularity for IMCF} that for each \(t > 0\) there exists a bounded open set \(B_t \subset M\) such that \(E^k_t\subset B_t\) for all \(k \in \N\), so we can apply the dominated convergence theorem to show that \(\chi_{E^k_t} \to \chi_{E_t}\) in \(L^q(M)\) for all \(1 \leq q <\infty\). For any \(\psi\in L^{3/2}(M)\) we  compute
    \begin{align}
        &\abs{\int_M \psi \chi_{E^k_t} e^{\frac{u_k}{6}} \theta_k \abs{\nabla^k u_k} d\mu - \int_M \psi \chi_{E_t} e^{\frac{u}{6}} \abs{\nabla u} d\mu}
        \leq 
        \abs{\int_{E^k_t} \psi \left(e^{\frac{u_k}{6}} - e^{\frac{u}{6}}\right) \abs{\nabla^k u_k} d\mu_k} 
        \\
        +
        &\abs{\int_{M} \psi  e^{\frac{u}{6}} \left(\chi_{E^k_t} -\chi_{E_t}\right) \abs{\nabla^k u_k} d\mu_k} 
        +
        \abs{\int_{E_t} \psi  e^{\frac{u}{6}} \left(\theta_k\abs{\nabla^k u_k} - \abs{\nabla u}\right) d\mu}.\label{eq: tre termini}
    \end{align}
We apply H\"{o}lder's inequality to estimate the first term in \cref{eq: tre termini}:
    \begin{align}
        \abs{\int_{E^k_t} \psi \left(e^{\frac{u_k}{6}} - e^{\frac{u}{6}}\right) \abs{\nabla^k u_k} d\mu_k} 
        \leq 
        \left(\int_{B_t} \abs{\nabla^k u_k}^3d\mu_k\right)^{\frac{1}{3}}\left(\int_{B_t} \abs{\psi}^{\frac{3}{2}} \abs{e^{\frac{u_k}{6}} - e^{\frac{u}{6}}}^{\frac{3}{2}}d\mu_k\right)^{\frac{2}{3}},
    \end{align}
combining \eqref{proof: L3 gradient estimate}, \({u_k} \to u\) in \(L^q_{\loc}(M)\) for all \(1 \leq q < \infty\) and the dominated convergence theorem we get that the above term converges to zero. Similarly, to show that the second term converges to zero, we use H\"{o}lder's inequality together with \eqref{proof: L3 gradient estimate} and the dominated convergence theorem. Finally, the third term in \cref{eq: tre termini} vanishes as well because \(\theta_k\abs{\nabla^k u_k} \to \abs{\nabla u}\) weakly \(L^3_{\loc}(M)\), as we already proved in \Cref{proposition: sobolev regularity for IMCF}. 
 Then, when \(\abs{\lbrace u = t\rbrace} = 0\) we have that for all \(\psi \in L^{3/2}(M)\) it holds
    \begin{align}
        \lim_{k \to \infty} \int_M \psi \chi_{E^k_t} e^{\frac{u_k}{6}} \theta_k \abs{\nabla^k u_k} d\mu = \int_M \psi \chi_{E_t} e^{\frac{u}{6}} \abs{\nabla u} d\mu.
    \end{align}
 In particular, the inequality
     \begin{align}
        \int_{E_t} e^\frac{u}{2} \abs{\nabla u}^3 d\mu 
        \leq 
        &\liminf_{k \to \infty} \int_{E^k_t} e^\frac{u_k}{2} \theta_k^2 \abs{\nabla^k u_k}^3 d\mu_k
        = 
        \liminf_{k \to \infty} \int_{E^k_t} e^\frac{u_k}{2} \abs{\nabla^k u_k}^3 d\mu_k,
    \end{align}
 is valid for a.e. \(t > 0\), because \(\abs{\lbrace u = t\rbrace} = 0\) is satisfied for a.e. \(t>0\) for any measurable function. We get the desired inequality for all \(t > 0\) by monotone convergence of the integrals.\\
 
  Now we move on to \eqref{formula: lsc of gradient terms 2}. First of all, we show that for all \(t >0\) it holds
    \begin{align}
    \label{proof: lsc proof 2}
        \liminf_{k \to \infty} \int_0^t\int_{E^k_s} f e^\frac{u_k}{2} \abs{\nabla^k u_k} d\mu_k ds
        \leq
        \liminf_{k \to \infty} \int_0^t\int_{E^k_s} f_k e^\frac{u_k}{2} \abs{\nabla^k u_k} d\mu_kds.
    \end{align}
    By decomposing \(f_k = f + (f_k-f)^+ -(f_k-f)^-\), we immediately find that
    \begin{align}
        \int_0^t\int_{E^k_s} f_k e^\frac{u_k}{2} \abs{\nabla^k u_k} d\mu_kds
        \geq 
        \int_0^t\int_{E^k_s} (f -(f_k-f)^-) e^\frac{u_k}{2} \abs{\nabla^k u_k} d\mu_k ds
    \end{align}
    We can use \(E^k_s \subset E^k_t \subset B_t\) for all \(0\leq s\leq t\) and all \(k \in \N\), and \(\abs{\nabla^k u_k} = 0\) in \(\Omega_k\) to estimate
    \begin{align}
        \int_0^t\int_{E^k_s} \abs{(f_k-f)^-} e^\frac{u_k}{2} \abs{\nabla^k u_k} d\mu_kds 
        &\leq 
        t\int_{B_t} \abs{(f_k-f)^-} e^\frac{u_k}{2} \abs{\nabla^k u_k} d\mu_k 
        \\
        =&
        t\int_{B_t \setminus \overline{\Omega}_k} \abs{(f_k-f)^-} e^\frac{u_k}{2} \abs{\nabla^k u_k} d\mu_k \\
        \leq & t \norm{e^{\frac{u_k}{2}}}_{L^{\infty}(B_t)} \norm{\nabla^k u_k}_{L^{3}(TB_t, g_k)} \left(\int_{B_t \setminus\overline{\Omega}_k}  \abs{(f_k-f)^-}^{\frac{3}{2}}d\mu_k\right)^{\frac{2}{3}}.
    \end{align}
    Since the \(u_k\) are locally equibounded on \(M\), we can combine \eqref{proof: L3 gradient estimate} with \eqref{formula: convergence of scalar curvature lower bounds} to show that the right hand side vanishes. Then \eqref{proof: lsc proof 2} holds for all \(t > 0\). Next, we can prove as we did for \eqref{formula: lsc of gradient terms 1} that for a.e. \(t > 0\) we have
    \begin{align}
        \chi_{E^k_t} e^{\frac{u_k}{2}} \theta_k \abs{\nabla^k u_k} 
        \xrightarrow[k \to \infty]{}
        \chi_{E_t} e^{\frac{u}{2}} \abs{\nabla u} 
        \quad \text{weakly in }L^1(M).
    \end{align}
    From this, we get that for a.e. \(0 < s < t\) 
    \begin{align}
        \lim_{k \to \infty} \int_{E^k_s} f e^\frac{u_k}{2} \abs{\nabla^k u_k} d\mu_k 
        =
        \int_{E_s} f e^\frac{u}{2} \abs{\nabla u} d\mu.
    \end{align}
    Then, \eqref{formula: lsc of gradient terms 2} follows from \eqref{proof: lsc proof 2} and the dominated convergence theorem since for all \(0 \leq s \le t\) we can use H\"{o}lder's inequality and \eqref{proof: L3 gradient estimate} to estimate
    \begin{align}
        \int_{E^k_s} \abs{f} e^\frac{u_k}{2} \abs{\nabla^k u_k} d\mu_k  
        \leq
        \int_{B_t} \abs{f} e^\frac{u_k}{2} \abs{\nabla^k u_k} d\mu_k 
        \leq
        \norm{f e^\frac{u_k}{2}\theta _k}_{L^{\infty}(B_t)} \abs{B_t}^{\frac{2}{3}}\norm{\nabla^k u_k}_{L^3(TB_t,g_k)}
        \leq C.\qedhere
    \end{align}
\end{proof}

Finally, we prove stability for the scalar curvature lower bounds of \Cref{definition: scalar curvature lower bounds} under local uniform convergence.

\begin{proof}[Proof of Theorem \ref{theorem: stability of scalar curvature lower bounds}]
    Since the \(g_k\) converge locally uniformly to \(g\) and satisfy a uniform Euclidean isoperimetric inequality, then \(g\) satisfies a Euclidean isoperimetric inequality as well. To test the validity of \eqref{formula: scalar curvature lower bounds}, let \(\Omega\subset M\) be a bounded open set with \(\Omega = \Omega^1\), connected boundary and continuous variational mean curvature \(\varphi \in \CS^0(M)\). By \Cref{theorem: existence theorem}, there exists a solution \(u \in \DBVL{M}\) to the IMCF of \(\Omega\) in \((M,g)\). Note that we can apply the theorem because \Cref{proposition: two sided density estimates} ensures that \(\Omega\) has \(2\)-dimensional boundary. 
    
    To approximate \(\Omega\), we can apply \Cref{lemma: C0 Gromov approximation} to find two bounded open sets \(U, W \subset M\) with \(U \subset \subset \Omega \subset \subset W\) and a sequence of open sets \(\Omega_k\) with \(U\subset \subset \Omega_k \subset \subset W\), connected boundary, continuous variational mean curvature \(\overline{\varphi}\) with respect to \(g_k\) such that 
    \begin{align}
        \Omega_k \to \Omega \quad \text{strictly in }\BV(M,g) 
        \quad 
        \text{and}
        \quad
        \int_{\partial \Omega_k} \overline{\varphi}^2 d\sigma_k \to \int_{\partial \Omega} \varphi^2 d\sigma.
    \end{align}
    By \Cref{definition: scalar curvature lower bounds}, the solutions \(u_k\) to the IMCF of \(\Omega_k\) in \((M,g_k)\) belong to \(W^{1,3}_{\loc}(M)\cap L^{\infty}_{\loc}(M)\) and for all \(t \geq  0\) and all \(k \in \N\) we have 
    \begin{align}
        32\pi\left(e^{t/2} -1\right) 
    - 
    \int_{E^k_t} e^{\frac{u_k}2} \abs{\nabla^k u_k}^3 d\mu_k
    -
    \int_0^t\int_{E^k_s} f_k e^{\frac{u_k}{2}}\abs{\nabla^k u_k}d\mu_kds
    \geq 
    t\left(16\pi -\int_{\partial \Omega_k} \overline{\varphi}^2 d\sigma_k \right).
    \end{align}
    Then, \Cref{proposition: sobolev regularity for IMCF} gives us that \(u \in W^{1,3}_{\loc}(M)\) as well, and we can use \eqref{formula: lsc of gradient terms 1} and \eqref{formula: lsc of gradient terms 2} to show that \eqref{formula: scalar curvature lower bounds} holds for all \(t \geq 0\):
    \begin{align}
    &32\pi\left(e^{t/2} -1\right) 
    - 
    \int_{E_t} e^{\frac{u}2} \abs{\nabla u}^3 d\mu
    -
    \int_0^t\int_{E_s} f e^{\frac{u}{2}}\abs{\nabla u}d\mu ds\\
    \geq
    \limsup_{k \to \infty}
        \ &32\pi\left(e^{t/2} -1\right) 
    - 
    \int_{E^k_t} e^{\frac{u_k}2} \abs{\nabla^k u_k}^3 d\mu_k 
    -
    \int_0^t\int_{E^k_s} f_k e^{\frac{u_k}{2}}\abs{\nabla^k u_k}d\mu_k ds
    \\
    \geq \lim_{k \to \infty} &t\left(16\pi -\int_{\partial \Omega_k} \overline{\varphi}^2 d\sigma_k \right) = t \left(16\pi - \int_{\partial \Omega} \varphi ^2 d\sigma\right).
    \end{align}
    From the generality of \(\Omega\), we can conclude that \((M,g)\) has scalar curvature bounded below by \(f\) in the sense of \Cref{definition: scalar curvature lower bounds}.
\end{proof}

 \section{Isoperimetric Penrose Inequality}
 \label{section: isopenrose}

The Riemannian Penrose inequality states that the total physical mass of a time-symmetric isolated gravitational system satisfying the dominant energy condition is bounded from below by the mass of a black hole sitting in it. Mathematically,  a time-symmetric isolated gravitational system is described by an asymptotically flat Riemannian manifold $(M,g)$ and in the time-symmetric setting, the dominant energy condition reduces to \(\sca\geq 0\).
The horizon of the black hole is an outermost minimal surface and the mass of the black hole is proportional to the square root of its surface area, thus the Riemannian Penrose inequality reads as
\begin{equation}\label{eq:RPI}
   \ma_{\ADM}\geq \sqrt{\frac{\abs{\partial M}}{16 \pi }}.
\end{equation}

To give a meaningful generalization of the Riemannian Penrose inequality we built here on the the (quasi-local) isoperimetric mass introduced by Huisken in \cite{huisken_isoperimetricconceptmassgeneral_2009}. 
Note that such  a  notion of mass that depends only on \(\CS^0\)-geometric quantities (volume and area).

Without further ado, we prove the isoperimetric Riemannian Penrose inequality.
   
    \begin{proof}[Proof of \Cref{theorem: isopenrose inequality}]
        By \Cref{theorem: existence theorem} and \Cref{definition: scalar curvature lower bounds}, there exists \(u\in W^{1,3}_{\loc}(M)\cap L^{\infty}_{\loc}(M)\) solution to the IMCF of \(\Omega\) in \((M,g)\) and for all \(t > 0\) it holds
        \begin{align}
        \label{formula: isopenrose 1}
            32\pi\left(e^{t/2} -1\right) 
            - 
            \int_{E_t} e^{\frac{u}2} \abs{\nabla u}^3 d\mu
            \geq 
            16\pi t.
        \end{align}
       Fixing a Borel representative for \(\abs{\nabla u}\in L^3_{\loc}(M)\), we can define the (non-normalized) Hawking mass \(m(t)\) of \(\partial E_t\) by assigning  
        \begin{equation}
            m(t) 
            = 
            \left\lbrace
            \begin{aligned}
                {\Per(E_t)^{\frac{1}{2}}}\left(16\pi- \int_{\partial E_t} \abs{\nabla u}^2 d\sigma \right) \quad &\text{for }t>0,\\
                16\pi{\Per(\Omega)}^{\frac{1}{2}}  \quad &\text{for }t=0.
            \end{aligned}
            \right.
        \end{equation}
        The combination of \(u \in W^{1,3}_{\loc}(M)\), \(E_t\) bounded for all \(t > 0\), and the coarea formula ensures that \(m(t) \in L_{\loc}^1([0,+\infty))\). Since \(\Omega\) is strictly outward minimizing, by \eqref{formula: exponential growth of perimeter} and \Cref{proposition: level sets of imcf are minimal points} \((d)\) we have \(\Per(E_t) = e^t \Per(\Omega)\) for all \(t>0\), so we can use \(m(t)\) and the coarea formula to rewrite \eqref{formula: isopenrose 1}:
        \begin{align}
        \label{proof: isopenrose 0}
            \dashint_0^t m(s)ds \geq m(0).
        \end{align}
        For all \(t > 0\), define the quasi-local isoperimetric masses 
        \begin{align}
            m_{iso}(t) = \frac{2}{\Per(E_t)} \left(\abs{E_t} - \frac{\Per(E_t)^{\frac{3}{2}}}{6 \sqrt{\pi}} \right).
        \end{align}
        We can combine \(\abs{\nabla u} = 0\) on \(\Omega\) and the coarea formula to estimate the volume of \(E_t \setminus \Omega\):
        \begin{align}
        \label{formula: isopenrose 2}
            \abs{E_t} -\abs{\Omega} 
            \geq
            \int_{E_t} \chi_{\lbrace \abs{\nabla u}>0\rbrace}\frac{\abs{\nabla u}}{\abs{\nabla u}} d\mu  =\int_0^t \int_{\partial E_s \cap \lbrace \abs{\nabla u} > 0 \rbrace} \frac{1}{\abs{\nabla u}} d\sigma  ds 
            =
            \int_0^t \int_{\partial E_s} \frac{1}{\abs{\nabla u}} d\sigma  ds.
        \end{align}
        In the last equality we used that \(\haus^2(\partial E_s \cap \lbrace \abs{\nabla u} = 0\rbrace)=0 \) for a.e. \(s >0\), which is another consequence of the coarea formula. On any of these level sets, it holds that 
        \begin{align}
            \int_{\partial E_s} \abs{\nabla u}^2 d\sigma  >0,
        \end{align}
        and we can use H\"{o}lder's inequality to get
        \begin{align}
        \label{formula: isopenrose 3}
            \int_{\partial E_s} \frac{1}{\abs{\nabla u}} d\sigma 
            \geq 
            \Per(E_s)^{\frac{3}{2}} \left( \int_{\partial E_s} \abs{\nabla u}^2 d\sigma \right)^{-\frac{1}{2}}.
        \end{align}
        Since the function \(a \to a^{-1/2}\) is convex, its graph lies above its tangent line in the point \((a_0, a_0^{-1/2})\) for all \(a_0>0\). In particular, for \(a_0 = 16\pi\) this tells us that for all \(a>0\) we have
        \begin{align}
        \label{proof: formula misteriosa}
            a^{-\frac{1}{2}}
            \geq
            \frac{1}{\sqrt{16\pi}}\left(1 + \frac{16\pi -a}{32\pi}\right),
        \end{align}
        and we can use this fact to estimate the right hand side of \eqref{formula: isopenrose 3}
        \begin{align}
        \label{formula: isopenrose 4}
            \Per(E_s)^{\frac{3}{2}}\left( \int_{\partial E_s} \abs{\nabla u}^2 d\sigma \right)^{-\frac{1}{2}}
            \geq
            \frac{\Per(E_s)^{\frac{3}{2}}}{\sqrt{16\pi}}\left(1 + \frac{16\pi -\int_{\partial E_s} \abs{\nabla u}^2 d\sigma  }{32\pi}\right).
        \end{align}
        If we combine \eqref{formula: isopenrose 3} and \eqref{formula: isopenrose 4}, we get that for a.e. \(s >0\) it holds
        \begin{align}
        \int_{\partial E_s} \frac{1}{\abs{\nabla u}} d\sigma 
            \geq
            \frac{\Per(E_s)^{\frac{3}{2}}}{\sqrt{16\pi}}\left(1 + \frac{16\pi -\int_{\partial E_s} \abs{\nabla u}^2 d\sigma  }{32\pi}\right)
            =
            \frac{\Per(E_s)^{\frac{3}{2}}}{4\sqrt{\pi}} + \frac{\Per(E_s)}{2} \frac{m(s)}{(16\pi)^{\frac{3}{2}}}.
        \end{align}
        We can plug this into \eqref{formula: isopenrose 2} and obtain that for all \(t > 0\)
        \begin{align}
            \abs{E_t} - \abs{\Omega}
            \geq 
            \int_0^t \left(\frac{\Per(E_s)^{\frac{3}{2}}}{4\sqrt{\pi}} + \frac{\Per(E_s)}{2} \frac{m(s)}{(16\pi)^{\frac{3}{2}}}\right)ds
            \stackrel{\eqref{formula: exponential growth of perimeter}}{=}
            \frac{(\Per(E_t)^{\frac{3}{2}} - \Per(\Omega)^{\frac{3}{2}})}{6\sqrt{\pi}} + \frac{\Per(\Omega)}{2} \int_0^t \frac{e^sm(s)}{(16\pi)^{\frac{3}{2}}}ds,
        \end{align}
        which leads to the following estimate for \(m_{iso}(t)\)
        \begin{align}
            m_{iso}(t)
            = 
            \frac{2}{\Per(E_t)} \left(\abs{E_t} - \frac{\Per(E_t)^{\frac{3}{2}}}{6 \sqrt{\pi}} \right)
            \geq
            \frac{2e^{-t}}{\Per(\Omega)} \left(\abs{\Omega} - \frac{\Per(\Omega)^{\frac{3}{2}}}{6 \sqrt{\pi}} \right) + \int_0^t \frac{e^{s-t} m(s)}{(16\pi)^{\frac{3}{2}}}ds.
        \end{align}
        Since \(\lbrace E_t\rbrace_{t>0}\) is an exhaustion of \(M\) in bounded sets of finite perimeter, the above gives us
        \begin{align}
        \label{proof: isopenrose 5}
            m_{iso}(M,g) 
            \geq 
            \limsup_{t \to +\infty} m_{iso}(t) 
            \geq 
            \limsup_{t \to +\infty} \int_0^t \frac{e^{s-t} m(s)}{(16\pi)^{\frac{3}{2}}}ds.
        \end{align}
        Setting \(L(t) = \int_0^t e^{s-t}m(s)ds\), we can use Fubini-Tonelli Theorem to see that
        \begin{align}
            \int_0^t L(r) dr 
            =
            \int_0^t \int_0^r e^{s-r}m(s ) ds dr 
            =
            \int_0^t m(s) \int_{s}^t e^{s-r} drds
            =
            \int_0^t m(s)ds - L(t),
        \end{align}
        from which it follows that
        \begin{align}
        \label{proof: isopenrose 6}
            \limsup_{t \to +\infty} \dashint_0^t m(s) ds 
            =
            \limsup_{t \to +\infty}  \left(\frac{L(t)}{t} +\dashint_0^tL(s) ds\right)
            \leq 
            \limsup_{t \to +\infty} L(t). 
        \end{align}
        Now, we can combine \eqref{proof: isopenrose 0}, \eqref{proof: isopenrose 5}, and \eqref{proof: isopenrose 6} to obtain
        \begin{align}
            m_{iso}(M,g) 
            \geq 
            \limsup_{t \to +\infty} \frac{L(t)}{(16\pi)^{\frac{3}{2}}}
            \geq
            \limsup_{t \to +\infty} \dashint_0^t \frac{m(s)}{(16\pi)^{\frac{3}{2}}}
            ds
            \geq
            \frac{m(0)}{(16\pi)^{\frac{3}{2}}} 
            = 
            \sqrt{\frac{\Per(\Omega)}{16\pi}}.
        \end{align}
        This concludes the proof.
    \end{proof}

    \begin{remark}
        \label{remark: isopenrose implies penrose}
        The inclusion of smooth asymptotically flat metrics with connected horizon boundary (such as the spatial Schwarzschild metric itself) in the class of those fulfilling the assumptions of \Cref{theorem: isopenrose inequality} may not be self-evident, as the latter involves complete manifolds with a global scalar curvature lower bounds. It can be observed as follows. By known topological arguments (see e.g. \cite[Lemma 4.1]{huisken_inversemeancurvatureflow_2001}), the closed minimal boundary of a smooth asymptotically flat metric with nonnegative scalar curvature  that does not contain any other closed minimal surfaces is a sphere. This allows to foliate a neighborhood of such boundary by strictly mean convex hypersurfaces $\Sigma_t$ satisfying $\lambda_1(-\Delta_{\Sigma_t}  + K_{\Sigma_t}) > 0$, see e.g. \cite[p. 55-59]{lee_geometric_relativity}. Double then the slab enclosed by $\partial M$ and $\Sigma= \Sigma_t$ for some $t$, and let $\tilde{\Sigma}$ be the copy of $\Sigma$. Then, the techniques in \cite{mantoulidis_schoen_bartnik_mass} allow  to fill in $\tilde\Sigma$ with a ball $B$ of nonnegative scalar curvature and negative mean curvature when computed with respect to the inward pointing unit normal (compare with \cite[Remark 1.5]{mantoulidis_miao_total_curvature}). Then, Miao's \cite[Proposition 3.1]{miao_pmt_corners} directly gives approximating metrics $g_j$ with $\int (\mathrm{R}_j^-)^p \to 0$ for any finite $p  \geq 1$, implying (e.g. using \Cref{theorem: stability of scalar curvature lower bounds} itself) that the filled in manifold has nonnegative scalar curvature in the IMCF sense. The bounded domain enclosed by $\partial M$ has $0$ variational mean curvature, and all other assumptions are trivially satisfied.
    \end{remark}

    \section{Willmore lower semicontinuity}
    \label{section: Willmore lsc}

    In order to prove the Willmore lower semicontinuity result, we need a modified version of \Cref{proposition: sobolev regularity for IMCF}, based on \eqref{formula: smooth Geroch monotonicity} instead of \eqref{formula: scalar curvature lower bounds}. This way, the improved regularity of the approximating metrics allows us to relax the regularity requirements on the approximating sets.
    
    \begin{proposition}
    \label{proposition: Sobolev estimates in the smooth case}
     In addition to the hypotheses of \Cref{theorem: C0 compactness theorem}, assume also:
     \begin{enumerate}
         \item the metrics \(g_k\) are smooth and there exists a function \(f \in \CS^0(M)\) such that 
         \begin{align}
         \label{formula: convergence of smooth scalar curvature lower bounds}
             (R(g_k)-f)^- \chi_{M \setminus\overline{\Omega}_k} \xrightarrow[k \to \infty]{} 0 \quad \text{in }L^{3/2}_{\loc}(M);
         \end{align}
        \item the sets \(\Omega_k\) have connected \(\CS^1\)-boundary and \(L^2\)-distributional mean curvature with respect to \(g_k\), and they satisfy
        \begin{align}
        \label{formula: smooth willmore upper bounds}
            \sup_{k \in \N} \int_{\partial \Omega_k} \H^2(g_k) d\sigma _k <+\infty.
        \end{align}
    \end{enumerate}
     Then, the solution \(u\) to the IMCF of \(\Omega\) is in \( W^{1,3}_{\loc}(M)\), and, up to a subsequence, we have 
    \begin{equation}
           \text{\(u_k \to u\) weakly in \(W^{1,3}_{\loc}(M)\)},
    \end{equation}
    \begin{equation}
        \text{\(\theta_k\abs{\nabla^k u_k} \to \abs{\nabla u}\) weakly in \(L^3_{\loc}(M)\)},
    \end{equation}
    where \(\theta_k = d\mu_k/d\mu\). Moreover, for all \(t > 0\) the following holds:
     \begin{align}
     \label{formula: smooth L3 gradient estimate}
         \int_{E_t} \abs{\nabla u}^3 d\mu
         \leq
         32\pi\left(e^{\frac{t}{2}} -\frac{t}{2} - 1\right) 
         +
         t\liminf_{k \to \infty} \int_{\partial \Omega_k} \H^2(g_k) d\sigma_k 
         +
         te^{\frac{t}{2}}(e^t-1) \norm{f}_{L^{\infty}(B_t)}\Per(\Omega),
     \end{align}
     where \(\lbrace B_t\rbrace_{t > 0}\) is an increasing family of bounded open sets with \(\lbrace u_k < t\rbrace^1 \subset B_t\) for all \(k \in \N\).
    \end{proposition}
    \begin{proof}
        With the exception of \eqref{formula: smooth L3 gradient estimate}, the proof is identical to the one of \Cref{proposition: sobolev regularity for IMCF}, provided that we use \eqref{proof: W1,3 regularity 2} in place of \eqref{proof: sobolev regularity 0}. Note that under our hypotheses \eqref{proof: W1,3 regularity 2} holds for all \(k \in \N\) and all \(t \geq 0\) by \Cref{theorem: smooth Geroch monotonicity}, which we can apply because \Cref{smooth existence for weak initial data} and \Cref{corollary: uniqueness of the variational IMCF} tell us that the solutions \(u_k\) to the IMCF of \(\Omega_k\) in \((M,g_k)\) are in \(W^{1,1}_{\loc}(M) \cap \CS^0(M) \cap \Lip_{\loc}(M\setminus\overline{\Omega}_k)\). Moreover, by \Cref{corollary: W1 3 regularity for IMCF} we also get that \(u_k \in W^{1,3}_{\loc}(M)\) for all \(k \in \N\).\\

        Put \(E_{k,t} = \lbrace u_k <t\rbrace^1\), we can repeat the proof of \eqref{formula: lsc of gradient terms 1} to obtain that for all \(t > 0\) it holds
        \begin{align}
            \int_{E_t} \abs{\nabla u}^3 d\mu
            \leq 
            \liminf_{k \to \infty} \int_{E_{k,t}} \abs{\nabla^k u_k}^3 d\mu_k.
        \end{align}
        In order to obtain \eqref{formula: smooth L3 gradient estimate}, we need to find the correct estimate for the right hand side. From \eqref{proof: W1,3 regularity 2}, we get that
        \begin{align}
            \liminf_{k \to \infty} \int_{E_{k,t}} \abs{\nabla^k u_k}^3 d\mu_k
            \leq 
            32\pi\left(e^{t/2} -\frac{t}{2} -1\right) 
            +
            &t\liminf_{k \to \infty} \int_{\partial \Omega_k} \H^2(g_k)d\sigma_k 
            \\
            +
            &\limsup_{k \to \infty}\left( -\int_0^t\int_{E_{k,s}} R(g_k)e^{\frac{u_k}{2}}\abs{\nabla^k u_k}d\mu_kds\right). \label{proof: smooth lsc 1}
        \end{align}
        Decompose \(R(g_k) = f + (R(g_k) -f)^+ -(R(g_k) -f)^-\). To estimate the scalar curvature term we use that by \eqref{formula: properness estimate} there exists an increasing family of bounded open sets \(\lbrace B_t\rbrace_{t > 0}\) such that \(E_{k,t} \subset B_t\) for all \(k \in \N\):
        \begin{align}
            &-\int_0^t \int_{E_{k,s}} R(g_k) e^{\frac{u_k}{2}} \abs{\nabla^k u_k}d\mu_k
            \leq 
            te^{\frac{t}{2}}\left( \norm{f}_{L^{\infty}(B_t)}\int_{E_{k,t}}\abs{\nabla^ku_k}d\mu_k 
            + 
            \int_{B_t} (R(g_k)-f)^-\abs{\nabla^ku_k}d\mu_k\right).
        \end{align}
        We can study the first term through the coarea formula, \eqref{formula: exponential growth of perimeter} and \Cref{proposition: level sets of imcf are minimal points} \((d)\):
        \begin{align}
            \int_{E_{k,t}}\abs{\nabla^ku_k}d\mu_k 
            = 
            \int_0^t \Per_k( E_{k,s}) ds 
            =
            \Per_k(\Omega_k^{*,g_k}) \int_0^te^sds
            \leq
            \Per_k(\Omega_k) (e^t-1),
        \end{align}
        while for the second one we can use that \(\abs{\nabla^k u_k} = 0\) on \(\Omega_k\) and H\"{o}lder's inequality
        \begin{align}
            \int_{B_t} (R(g_k)-f)^-\abs{\nabla^ku_k}d\mu_k
            \leq
            \norm{\nabla^k u_k}_{L^3(TB_t,g_k)} \norm{\chi_{M \setminus \overline{\Omega}_k}(R(g_k)-f)^-}_{L^{3/2}(B_t,g_k)}.
        \end{align}
        We can combine the fact that the \(\abs{\nabla^k u_k} \theta_k\) are locally equibounded in \(L^3(M)\) by weak convergence, the strict convergence of \(\Omega_k\) to \(\Omega\) and \eqref{formula: convergence of smooth scalar curvature lower bounds} to obtain
        \begin{align}
            &\limsup_{k \to \infty} \left(-\int_0^t \int_{E_{k,s}} R(g_k) e^{\frac{u_k}{2}} \abs{\nabla^k u_k}d\mu_k\right)
            \\
            \leq& 
            te^{\frac{t}{2}} \norm{f}_{L^{\infty}(B_t)}\limsup_{k \to \infty}\int_{E_{k,t}}\abs{\nabla^ku_k}d\mu_k 
            + 
            te^{\frac{t}{2}} \limsup_{k \to \infty}\int_{B_t} (R(g_k)-f)^-\abs{\nabla^ku_k}d\mu_k
            \\
            \leq&
            te^{\frac{t}{2}}(e^t-1) \norm{f}_{L^{\infty}(B_t)}\limsup_{k \to \infty} \Per_k(\Omega_k) 
            +
            te^{\frac{t}{2}} \limsup_{k \to \infty} \norm{\nabla^k u_k}_{L^3(TB_t,g_k)} \norm{\chi_{M \setminus \overline{\Omega}_k}(R(g_k)-f)^-}_{L^{3/2}(B_t,g_k)}\\
            =&
            te^{\frac{t}{2}}(e^t-1) \norm{f}_{L^{\infty}(B_t)}\Per(\Omega).
        \end{align}
        Then, the estimate \eqref{formula: smooth L3 gradient estimate} follows from the above and \eqref{proof: smooth lsc 1}.
    \end{proof}
    
    Finally, we can prove the lower semicontinuity theorem for the Willmore functionals associated to a sequence of smooth Riemannian metrics.

\begin{proof}[Proof of \Cref{theorem: Willmore lower semicontinuity for regular boundary}]
    Up to passing to a subsequence, we can suppose that 
    \begin{align}
        \liminf_{k \to \infty} \int_{\partial \Omega_k} \H^2(g_k) d\sigma_k
        = 
        \lim_{k \to \infty} \int_{\partial \Omega_k} \H^2(g_k) d\sigma_k,
    \end{align}
    so that taking additional subsequences does not change the value of the inferior limit.
    Since the \(g_k\) converge locally uniformly to \(g\) and satisfy a uniform Euclidean isoperimetric inequality, \(g\) satisfies a Euclidean isoperimetric inequality as well. Then, we can combine \Cref{proposition: Sobolev estimates in the smooth case}, \Cref{smooth existence for weak initial data} and \Cref{corollary: uniqueness for variational imcf} to show that the solution \(u\) to the IMCF of \(\Omega\) in \((M, g)\) belongs to \(W^{1,3}_{\loc}(M) \cap \CS^0(M) \cap \Lip_{\loc}(M\setminus\overline{\Omega})\). Moreover, \eqref{formula: smooth L3 gradient estimate} gives the following estimate for all \(t > 0\)
    \begin{align}
         \int_{E_t} \abs{\nabla u}^3 d\mu
         \leq
         32\pi\left(e^{\frac{t}{2}} -\frac{t}{2} - 1\right) 
         +
         t\liminf_{k \to \infty} \int_{\partial \Omega_k} H^2(g_k) d\sigma _k 
         +
         te^{\frac{t}{2}}(e^t-1) \norm{f}_{L^{\infty}(B_t)}\Per(\Omega),
    \end{align}
    where \(\lbrace B_t \rbrace_{t>0}\) is an increasing family of bounded open sets. In particular, in the \(t \to 0\) limit the previous estimate tells us that
    \begin{align}
         \int_{E_t} \abs{\nabla u}^3 d\mu
         \leq
         t\liminf_{k \to \infty} \int_{\partial \Omega_k} H^2(g_k) d\sigma _k + o(t).  \label{proof: Willmore lsc 1}
    \end{align}
    We can use \eqref{formula: H = nabla u from weak initial data}, together with the coarea formula, to derive from \eqref{proof: Willmore lsc 1} that
    \begin{align}
    \label{proof: Willmore lsc 2}
        \limsup_{t \to 0^+} \dashint_0^t \int_{\partial E_s} H^2(g) d\sigma ds 
        \leq 
        \liminf_{k \to \infty} \int_{\partial \Omega_k} H^2(g_k)d\sigma _k.
    \end{align}
    Since \(\Omega\) is strictly outward minimizing, by \eqref{formula: exponential growth of perimeter} and \Cref{proposition: level sets of imcf are minimal points} \((d)\) we have 
    \begin{align}
        &\lim_{t \to 0^+} \abs{E_t \Delta \Omega} 
        =
        \abs{G_0 \Delta \Omega} 
        =
        \abs{\Omega\Delta \Omega} 
        =0, \\
        &\lim_{t \to 0^+}\Per(E_t) 
        =
        \lim_{t \to 0^+} e^t \Per( \Omega^*) 
        =
        \Per( \Omega^*)
        =
        \Per( \Omega),\\
    \end{align}
    which means that the \(E_t\) converge strictly to \(\Omega\) as \(t \to 0^+\). From \eqref{proof: Willmore lsc 2} we also get
    \begin{align}
        \liminf_{t \rightarrow 0^+} \int_{\partial E_t} H^2(g) d\sigma 
        &\leq
        \liminf_{t\rightarrow0^+} \dashint_0^t \int_{\partial E_s} H^2(g) d\sigma ds
        \leq 
        \liminf_{k \rightarrow \infty}
            \int_{\partial \Omega_k} H^2(g_k) d\sigma _k < +\infty,
    \end{align}
    so we can apply \Cref{proposition: compactness for distributional mean curvature} to conclude that \(\Omega\) has \(L^2\)-distributional mean curvature with
    \begin{align}
        \int_{\partial \Omega} H^2(g) d\sigma^2 
        \leq
        \liminf_{k \rightarrow \infty}
        \int_{\partial \Omega_k} H^2(g_k) d\sigma _k.
    \end{align}
    \end{proof}

    \begin{remark}
        \label{remark: necessity of scalar curvature condition}
    When the condition \((c)\) in \Cref{theorem: Willmore lower semicontinuity for regular boundary} is not satisfied we can find a counterexample to the lower semicontinuity of the Willmore functionals. In fact, for \((M,g) = (\R^3, g_e)\) and $\Omega=B^{g_e}_1(0)$, we can consider the sequence of conformal metrics \(g_k=e^{w_k}g_e\) given by
        \[
        w_k(x) = - 2(\abs{x}-1) \eta((k+1)(\abs{x}-1)),  
        \]
    where \(\eta \in \CS^{\infty}_c(-1,1)\) is a cutoff function satisfying \(0\leq \eta \leq 1\) and \(\eta \equiv1\) around \(0\). Since \(\abs{w_k}\leq 2/(k+1)\), the metric \(g_k\) is \((e^{1/(k+1)}-1)\)-close  to $g_e$ on \(\R^3\), so the sequence \(g_k\) converges uniformly to \(g_e\) on \(\R^3\) and satisfies a uniform Euclidean isoperimetric inequality. Put $\Omega_k=\Omega$ for all \(k \in \N\), a quick computation shows that $\H(g_k)\equiv0$, so 
    \[
    \int_{\partial\Omega_k} \H^2(g_k)d\sigma
    =
    0
    <
    16\pi
    =
    \int_{\partial\Omega} \H^2(g_e)d\sigma,
    \]
    and all hypotheses of \Cref{theorem: Willmore lower semicontinuity for regular boundary} are satisfied except for \((c)\). In fact, one could prove that for all \(p \geq 1\) and all \(r > 1\) it holds 
    \begin{align}
        \norm{\sca^-(g_k)}_{L^{p}(B_r^{g_e}(0))} \simeq k^{1-\frac{1}{p}},
    \end{align}
which implies that for any \(f\in \CS^0(M)\), any \(p > 1\) and any \(r > 1\) we would have
    \begin{align}
        \norm{(\sca(g_k) -f)^-\chi_{\R^3 \setminus B^{g_e}_1(0)}}_{L^{p}(B_r^{g_e}(0))} 
        \xrightarrow[k \to \infty]{} +\infty.
    \end{align}
    \end{remark}

    \begin{appendices}

    \section{Stability of the Harnack inequality}

In this appendix, \((M,g)\) is a smooth manifold of dimension \(n \geq 2\) and \(g\) a smooth Riemannian metric on \(M\), unless specified otherwise.

\medskip
    
    We first recall that on smooth Riemannian manifolds there exists a Harnack-type inequality for solutions \(u \in \Lip_{\loc}(M)\) to the IMCF of a regular set \(\Omega\): for any connected compact set \(K\subset M \setminus \overline{\Omega}\) there exists a constant \(C_{H}(K)\), that does not depend on \(u\), such that 
    \begin{align}
        \label{formula: Harnack type ineq for IMCF}
        \max_K u \leq C_{H}(K) + \min_K u.
    \end{align}
    When \(K = \overline{B}_{r}(x)\), the constant \(C_H(K)\) only depends on a few local geometric constants of \((M,g)\), which we introduce in \Cref{definition: local geometric constants}. To take advantage of this, we show in \Cref{lemma: stability of local geometric constants} that the local geometric constants associated to two different continuous metrics are comparable with each other, with estimates that depend only on the closeness of the two metrics. Finally, in Corollary \ref{corollary: uniform harnack estimate} we exploit these controls to obtain that for a sequence of locally uniformly close metrics \(g_k\) the constant \(C_H\) in \eqref{formula: Harnack type ineq for IMCF} can be chosen independently of \(k\in \N\).
    \begin{definition}
        \label{definition: local geometric constants}
        Let \(g\) be a continuous metric on \(M\). For any point \(x \in M\), \(R > 0\) and \(\eta > 1\), we define for the geodesic ball \(B_R(x)\):
        \begin{enumerate}
            \item  the Ahlfors constant
            \begin{align}
            \label{formula: Ahlfors constant}
                C_A(x,R) = \inf \lbrace C \geq 1\, |\,\, C^{-1}r^{n} \leq \abs{B_r(y)} \leq C r^n \text{ for all }y\in B_R(x) \text{ and } 0<r\leq R\rbrace,
            \end{align}
            \item the Sobolev constant
            \begin{align}
            \label{formula: Sobolev constant}
                 C_S(x,R) = \inf \left\lbrace C >0\, \left\lvert\, \,\left(\int_{B_R(x)} \abs{\psi}^{\frac{n}{n-1}}\right)^{\frac{n-1}{n}}\leq C\int_{B_R(x)} \abs{d \psi} \text{ for all } \psi \in \Lip_c(B_R(x))\right.\right\rbrace,
            \end{align}
            \item the \(\eta\)-Poincaré constant 
            \begin{align}
            \label{formula: eta Poincaré constant}
                 C_{P, \eta}(x,R) = \inf \Bigg\lbrace C >0\, \Bigg \lvert\,\, 
                 \dashint_{B_r(y)}
                 \abs{\psi - \dashint_{B_r(y)} \psi}& 
                 \leq
                 Cr\dashint_{B_{\eta r}(y)}
                 \abs{d\psi} 
                 \\
                 \text{ for all }& B_r(y) \subset \subset B_{R/\eta}(x)\text{ and } \psi \in \Lip_c(B_R(x))\Bigg\rbrace.
            \end{align}
        \end{enumerate}
    \end{definition}

    \begin{remark}
        \label{remark: geometric constants are finite}
          In Lemma 2.12 of \cite{antonelli_fogagnolo_nardulli_pozzetta_positivemass}, the authors prove that the geometric constants defined above are finite for any choice of \(x \in M\) and \(R >0\) by Lipschitz-embedding a large enough ball containing \(B_R(x)\) inside of a smooth manifold, where those geometric constants are known to be locally finite.
    \end{remark}

    The Harnack-type inequality for the classical weak IMCF descends from the standard Harnack inequality for \(p\)-harmonic functions \(w_p\):
    \begin{align}
        \max_K w_p \leq C_{H,p}^{\frac{1}{p-1}} \min_K w_p.
    \end{align}
    This inequality has been thoroughly studied in \cite{Harnack_Mari_Rigoli_Setti}, where they established a sharp estimate for \(C_{H,p}\) on geodesic balls that is stable in the \(p\rightarrow 1\) limit. In order to pass the Harnack inequality to the limit, we rescale \(p\)-harmonic functions \(w_p\) into \(u_p = -(p-1) \ln w_p\) to get a sequence of functions which converge locally uniformly to the solution \(u\) to the IMCF, as shown in \cite{Moser_IMCF_via_p_harmonic}. The rescaling modifies the Harnack inequality: 
    \begin{align}
        \max_K u_p \leq \ln C_{H,p} + \min_K u_p, 
    \end{align}
    and in the limit we obtain 
    \begin{align}
         \max_K u \leq C_H + \min_K u. 
    \end{align}
    This reasoning is made rigorous in the next Lemma.
    \begin{lemma}
        \label{lemma: Harnack ineq for classical IMCF}
        Let \(\Omega\) be a bounded open set with \(\CS^{1,1}\) boundary and suppose that there exists a solution \(u \in \Lip_{\loc}(M)\) to the IMCF of \(\Omega\). For any \(x \in M \setminus \overline{\Omega}\), \(\eta > 1\) and \(R > 0\) such that \(B_{2(\eta +1)R}(x) \subset M \setminus \overline{\Omega}\) there exists a finite constant \(C^{\eta}_H(x ,R)\) such that 
        \begin{align}
        \label{formula: sharp Harnack for classical wIMCF}
            \sup_{B_R(x)} u \leq C^{\eta}_H(x, R) + \inf _{B_R(x)} u.
        \end{align}
        The constant \(C^{\eta}_H(x,R)\) does not depend on the solution \(u\) and can be chosen to depend only on the dimension \(n\) and the constants \(C_A(x, 2(\eta +1)R), C_S(x, 4R), C_{P,\eta}(x, 2\eta R)\), and to be nondecreasing in each of them.
    \end{lemma}

    \begin{proof}
        Fix \(x \in M \setminus \overline{\Omega}\), \(\eta > 1 \) and \(R > 0\) so that  \(B_{2(\eta +1)R}(x) \subset M \setminus \overline{\Omega}\) and a bounded open set \(D\) with smooth boundary such that \(\Omega \cup B_{2(\eta + 1)R}(x) \subset \subset D\). Under our hypotheses, we can apply Theorem 2.8 of \cite{BPP_monotonicity_formulas} to obtain a family \(\lbrace v_p\rbrace_{p>1}\) of \(p\)-harmonic functions on \(D \setminus \overline{\Omega}\) with the property that the rescaled \(u_p = -(p-1) \ln v_p\) converge uniformly to \(u\) on \(\overline{D \setminus {\Omega}}\) as \(p \rightarrow 1^+\). Theorem 3.4 of \cite{Harnack_Mari_Rigoli_Setti} tells us that there exists an explicit constant \(C^{\eta}_{H,p}(x, R) > 0\) such that 
        \begin{align}
        \label{formula: sharp Harnack for p harmonic}
            \sup_{B_R(x)} v_p \leq C^{\eta}_{H,p}(x,R)^{\frac{1}{p-1}} \inf_{B_R(x)} v_p. 
        \end{align}
        It was observed in the proof of Theorem 3.10 of \cite{antonelli_fogagnolo_nardulli_pozzetta_positivemass} that it is possible to find a constant \(C^{\eta}_{H}(x,R)\), with the dependencies listed in the statement of the Lemma, such that 
        \[
        C^{\eta}_{H,p}(x,R) \leq e^{C^{\eta}_H(x, R)} \quad \text{for all \(1 <p\leq 2\)}.
        \]
        To be precise, the references only treat the case \(\eta = 2\), but the proof of Theorem 3.4 of \cite{Harnack_Mari_Rigoli_Setti} can easily be modified to work with any dilation parameter \(\eta > 1\) by using an \(\eta\)-Poincaré inequality instead of the \(2\)-Poincaré inequality. After the rescaling, \eqref{formula: sharp Harnack for p harmonic} becomes
        \begin{align}
             \sup_{B_R(x)} u_p \leq C^{\eta}_{H}(x,R) + \inf_{B_R(x)} u_p, 
        \end{align}
        and the uniform convergence of the \(u_p\) to \(u\) gives us \eqref{formula: sharp Harnack for classical wIMCF}.
    \end{proof}

    Through the previous result, we can obtain a non-sharp Harnack-type inequality for the IMCF by covering any compact, connected set \(K \subset M \setminus\overline{\Omega}\) with a finite number of balls that are distant enough from \(\partial \Omega\), then iterating \eqref{formula: sharp Harnack for classical wIMCF}. 

    \begin{corollary}
        \label{corollary: Harnack inequality for classical IMCF on any set}
        Let \(\Omega\) be a bounded open set with \(\CS^{1,1}\)-boundary and suppose that there exists a solution \(u \in \Lip_{\loc}(M)\) to the IMCF of \(\Omega\). Then, for any compact, connected set \(K \subset  M \setminus \overline{\Omega}\) there exists a finite constant \(C_H(K)\), that does not depend on \(u\), such that 
        \begin{align}
            \label{formula: non sharp Harnack inequality for classical IMCF}
            \max_K u \leq C_H(K) + \min_K u.
        \end{align}
    \end{corollary}

    In order to obtain a uniform version of \Cref{corollary: Harnack inequality for classical IMCF on any set} along a sequence of uniformly close metrics, we compare the geometric constants of \Cref{definition: local geometric constants} associated to two different metrics. 

    \begin{lemma}
        \label{lemma: stability of local geometric constants}
        Let \(g, h\) be two continuous Riemannian metrics on \(M\), \(U \subset M\) an open set and \(\lambda > 0\) a constant. If \(g\) and \(h\) are \(\lambda\)-close on \(U\), then for all \(x \in U\) and \(R > 0\) such that \(B^g_{2R}(x) \cup B^h_{2R}(x)\subset U\) the following relations hold between the Ahlfors and Sobolev constants of \(g\) and \(h\):
        \begin{equation}
             \label{formula: stability of local geometric constants}
                \begin{aligned}
                &(1+\lambda)^{-2n}C^g_A(x, R/(1+\lambda))
                 \leq  
                 C^h_A(x, R)
                 \leq 
                 (1+\lambda)^{2n}C^g_A(x, (1+\lambda)R),
                 \\
                &(1+\lambda)^{-2n}C^g_S(x, R/(1+\lambda))
                \leq
                C_S^h(x, R) 
                \leq
                (1+\lambda)^{2n}C^g_S(x, (1+\lambda)R).
        \end{aligned}
        \end{equation}
        For all \(\eta > 1\), \(x \in U\) and \(R > 0\) with \(B^g_{4R}(x) \cup B^h_{4R}(x) \subset U\) the following relations hold between the \(\eta\)-Poincaré constants of \(g\) and the \((1+\lambda)^2\eta\)-Poincaré constants of \(h\): 
        \begin{align}
              C_{P, (1+\lambda)^2 \eta}^h(x, R)
              \leq
            2(1+\lambda)^{8n+2} 
            C^g_A(x,2(1+\lambda)R)^4 
            C^g_{P,\eta}(x,3(1+\lambda) R ).
        \end{align}
        By symmetry, the statements hold with \(g\) and \(h\) swapped as well.
    \end{lemma}
      \begin{proof}
        Since the metrics \(g,h\) are \(\lambda\)-close in \(U\), by \eqref{formula: inclusione palle} we have the inclusions
        \begin{equation}
        \label{proof: inclusion of balls in stability of geo constants}
            \begin{aligned}
            B^h_{r/(1+\lambda)} (y) 
            \subset 
            B^g_r(y) 
            \subset
            B^h_{(1+\lambda)r}(y) 
            \quad \text{if }B^g_{r}(y)\subset U,\\
            B^g_{r/(1+\lambda)} (y) 
            \subset
            B^h_r(y)
            \subset
            B^g_{(1+\lambda)r}(y)
            \quad \text{if }B^h_{r}(y)\subset U.
            \end{aligned}
        \end{equation}
        Fix \(x \in U\) and \(R > 0\) with \(B^g_{2R}(x) \cup B^h_{2R}(x)\subset U\), so that \eqref{proof: inclusion of balls in stability of geo constants} holds for all \(0 < r \leq 2R\) if \(y = x\).\\
        To start, we estimate the Ahlfors constant of \(B^h_R(x)\). For \(y \in B^h_R(x)\) and \(0 < r \leq R\), we have 
       \begin{align}
            B^{h}_{r}(y)\subset B^h_{2R}(x) \subset U,
       \end{align}
       and so it holds
       \begin{align}
          B^g_{r/(1+\lambda)}(y) 
          \subset  
          B^h_r(y) 
          \subset 
          B^g_{(1+\lambda)r}(y).
       \end{align}
       Then, using \eqref{formula: hausdorff measure comparison}, \(y \in B^g_{(1+\lambda)R}(x)\) and the definition of the Ahlfors constant we get the estimates
       \begin{align}
           &\abs{B^h_r(y)}_h
           \geq 
           (1+\lambda)^{-n} \abs{B^h_r(y)}_g
           \geq 
           (1+\lambda)^{-n}  \abs{B^g_{r/(1+\lambda)}(y)}_g
           \geq 
            (1+\lambda)^{-2n} C^g_A(x,(1+\lambda) R)^{-1} r^{n},
           \\
           &\abs{B^h_r(y)}_h
           \leq 
           (1+\lambda)^n \abs{B^h_r(y)}_g
           \leq 
           (1+\lambda)^n \abs{B^g_{(1+\lambda)r}(y)}_g
           \leq 
           (1+\lambda)^{2n} C^g_A(x, (1+\lambda)R)r^n,
        \end{align}
        which tell us that
        \[
            C^h_A(x, R) \leq (1+\lambda)^{2n}C^g_A(x, (1+\lambda)R).
        \] 
        By inverting the roles of \(g\) and \(h\), we can conclude that 
        \[
             (1+\lambda)^{-2n} C^g_A(x, R/(1+\lambda)) 
             \leq 
             C_A^h(x, R)
             \leq
             (1+\lambda)^{2n}C^g_A(x, (1+\lambda)R).
        \]
        For the Sobolev constant, we can fix \(\psi \in \Lip_c(B^h_R(x)) \subset \Lip_c(B^g_{(1+\lambda)R}(x))\) and estimate 
        \begin{align}
            \left(\int _{B^h_R(x)} \abs{\psi}^{\frac{n}{n-1}} d\mu_h\right)^{\frac{n-1}{n}}
            &{\leq} 
            (1+\lambda)^{n-1}\left(\int _{B^h_{R}(x)} \abs{\psi}^{\frac{n}{n-1}} d\mu_g\right)^{\frac{n-1}{n}} 
            \\
            &=
            (1+\lambda)^{n-1}  \left(\int _{B^g_{(1+\lambda)R}(x)} \abs{\psi}^{\frac{n}{n-1}} d\mu_g\right)^{\frac{n-1}{n}} 
            \\
            &\leq 
             (1+\lambda)^{n-1} C^g_S(x, (1+\lambda)R)\int_{B^g_{(1+\lambda)R}(x)} \abs{d\psi}_gd\mu_g
             \\
             &= 
             (1+\lambda)^{n-1} C^g_S(x, (1+\lambda)R)\int_{B^h_{R}(x)} \abs{d\psi}_g d\mu_g 
             \\
             &{\leq} 
             (1+\lambda)^{2n} C^g_S(x, (1+\lambda)R)\int_{B^h_{R}(x)} \abs{d \psi}_h d\mu_h.
        \end{align}
        This gives us that
        \[
            C_S^h(x, R) \leq (1+\lambda)^{2n}C^g_S(x, (1+\lambda)R),
        \] 
        and by inverting the roles of \(h\) and \(g\) we can conclude
        \[
                  (1+\lambda)^{-2n}C^g_S(x, R/(1+\lambda))
                  \leq
                  C_S^h(x, R) 
                  \leq
                  (1+\lambda)^{2n}C^g_S(x, (1+\lambda)R).
        \]
        Lastly, we need to estimate the Poincaré constant, which is the most delicate of the three.\\
        Fix \(\eta > 1\), \(\psi \in \Lip_c(B^h_R(x))\) and \(B^h_r(y) \subset \subset B^h_{R/(1+\lambda)^2\eta}(x)\), then estimate 
        \begin{align}
            \dashint_{B^h_r(y) } \abs{ \psi - \dashint_{B^h_r(y)}\psi d\mu_h} d\mu_h 
            &\leq 
            2 \dashint_{B^h_r(y) } \abs{ \psi - \dashint_{B^g_{(1+\lambda)r}(y)}\psi d\mu_g} d\mu_h\\
            &\leq 
            2(1+\lambda)^n \frac{\abs{B^g_{(1+\lambda)r}(y)}_g}{\abs{B^h_{r}(y)}_h}\dashint_{B^g_{(1+\lambda)r}(y) } \abs{ \psi - \dashint_{B^g_{(1+\lambda)r}(y)}\psi d\mu_g} d\mu_g\\
        \end{align}
        Since \(B^h_r(y) \subset \subset B^h_{R/(1+\lambda)^2\eta}(x)\), it holds that \(r \leq 2 R/(1+\lambda)^2\eta\) by the triangle inequality, so \eqref{formula: inclusione palle} shows that for all \(z \in B^g_{(1+\lambda)r}(y)\) it holds
        \begin{align}
            d_g(x,z) \leq d_g(x,y) + d_g(y,z) \leq \frac{3R}{(1+\lambda)\eta},
        \end{align}
        and we have the inclusion
        \[
        B^g_{(1+\lambda)r}(y) \subset  B^g_{3R/(1+\lambda)\eta}(x) \subset \subset B^g_{3R(1+\lambda)/\eta}(x).
        \]
        Because of this, we can apply the \(\eta\)-Poincaré inequality  to \(\psi \in \Lip_c(B^h_R(x)) \subset \Lip_c(B^g_{3(1+\lambda)R}(x))\) and find
        \begin{align}
            & \dashint_{B^h_r(y) } \abs{ \psi - \dashint_{B^h_r(y)}\psi d\mu_h} d\mu_h 
            \\
            &\leq 
            2(1+\lambda)^n \frac{\abs{B^g_{(1+\lambda)r}(y)}_g}{\abs{B^h_{r}(y)}_h}
           \left( C^g_{P,\eta}(x, 3(1+\lambda)R )(1+\lambda)r
            \dashint_{B^g_{(1+\lambda) \eta  r}(y) } \abs{ d\psi }_g d\mu_g\right)
            \\
            & \leq 
             2(1+\lambda)^{2n+2} \frac{\abs{B^g_{(1+\lambda)r}(y)}_g}{\abs{B^h_{r}(y)}_h}
              \frac{\abs{B^h_{(1+\lambda)^2 \eta r}(y)}_h}{\abs{B^g_{(1+\lambda)\eta r}(y)}_g} 
            C^g_{P,\eta}(x, 3(1+\lambda) R)r
                \dashint_{B^h_{(1+\lambda)^2\eta r}(y) } \abs{d\psi }_h d\mu_h
            \\
            & \leq 
             2(1+\lambda)^{4n+2} C^g_A(x,2R)^2 C^h_A(x,2R)^2 
            C^g_{P,\eta}(x, 3(1+\lambda) R )r
                \dashint_{B^h_{(1+\lambda)^2\eta r}(y) } \abs{d\psi }_h d\mu_h.
        \end{align}
        To conclude, we use \eqref{formula: stability of local geometric constants} and obtain 
         \begin{align}
            C_{P, (1+\lambda)^2\eta}^h(x, R) &\leq
            2(1+\lambda)^{8n+2} 
            C^g_A(x,2R)^2 
            C^g_A(x,2(1+\lambda)R)^2 
            C^g_{P,\eta}(x,3(1+\lambda) R )
            \\
            &\leq
            2(1+\lambda)^{8n+2} 
            C^g_A(x,2(1+\lambda)R)^4 
            C^g_{P,\eta}(x,3(1+\lambda) R ).
        \end{align}
    \end{proof}

   By combining \Cref{lemma: stability of local geometric constants} and \Cref{lemma: Harnack ineq for classical IMCF}, we show that along a sequence of locally uniformly close smooth metrics we can find a uniform Harnack inequality for solution to the IMCF.

    \begin{corollary}
        \label{corollary: uniform harnack estimate}
            Let \(\lbrace g_k\rbrace_{k \in \N}\) be a sequence of smooth Riemannian metrics on \(M\) that are all locally uniformly close to \(g\), and \(\Omega_k\) a sequence of equibounded open sets with \(\CS^{1,1}\) boundary. Assume there exists a solution \(u_k \in \Lip_{\loc}(M)\) to the IMCF of \(\Omega_k\) in \((M, g_k)\) for all \(k \in \N\). Then, put \(\Omega_{\infty} = \bigcup_{k \in \N} \Omega_k\), for any connected compact set \(K  \subset M \setminus \overline{\Omega}_{\infty}\) there exists a finite constant \(C_H(K)\) such that 
        \begin{align}
        \label{formula: uniform harnack}
            \max_K u_k \leq C_H(K) + \min_K u_k \quad \text{for all }k \in \N. 
        \end{align}
    \end{corollary}
    \begin{proof}
         Let \(W \subset M\) be a bounded open set for which \(\overline{\Omega}_{\infty} \cup K \subset W\) and fix a \(\lambda >0 \) for which the \(g_k\) are all \(\lambda\)-close to \(g\) on \(W\). Then, \eqref{formula: inclusione palle} tells us that
        \begin{align}
            B^k_{R/(1+\lambda)} (x) \subset B_R(x) \subset B^k_{(1+\lambda)R}(x), 
        \end{align}
        for any \(x \in W\) and \(R > 0\) such that \(B_{R}(x) \subset W\). 
        Fix a parameter \(\eta > (1+\lambda)^{2}\) and define \(\sigma = 8\eta\)        so that for all \(x \in W \setminus \overline{\Omega}_{\infty}\) and \(R > 0\) such that \(B_{(1+\lambda)\sigma R}(x) \subset W \setminus \overline{\Omega}_{\infty}\) it also holds 
        \(B^k_{\sigma R}(x) \subset W \setminus \overline{\Omega}_{\infty}\) for all \(k \in \N\).
        Then, we apply Lemma \ref{lemma: Harnack ineq for classical IMCF} for all \(k \in \N\) to find constants \(C_H^{k,\eta}(x, R)\) such that 
        \begin{align}
            \sup_{B^k_R(x)} u_k \leq C_H^{k, \eta}(x, R) +  \inf_{B^k_R(x)} u_k. 
        \end{align}
        The local geometric constants on which the \(C_H^{k,\eta}(x, R)\) depend are uniformly bounded from above and below in \(k\) by Lemma \ref{lemma: stability of local geometric constants}, because our choice of \(\sigma\) ensures that all the inclusions needed for the lemma are satisfied. Consequently, it is possible to find a constant \(C_H(x, R)>0\) for which \(C_H^{k, \eta}(x, R) \leq C_H(x, R)\) for all \(k \in \N\). Since \(B_{R/(1+\lambda)}(x) \subset B^k_{R}(x)\) for all \(k \in \N\), we have the estimate 
        \begin{align}
        \label{proof of harnack ineq: harnack on balls}
            \sup_{B_{R/(1+\lambda)}(x)} u_k 
            \leq
            C_H(x, R) +  \inf_{B_{R/(1+\lambda)}(x)} u_k. 
        \end{align}
        As \(K\subset  W \setminus\overline{\Omega}_{\infty}\) is compact, we can cover it with a finite number \(N\) of balls \(B_{R_i/(1+\lambda)}(x_i)\) satisfying \(B_{(1+\lambda)\sigma R_i}(x_{i}) \subset W \setminus\overline{\Omega}_{\infty}\). Thanks to the connectedness of \(K\), for any couple of points \(x, y \in K\) we can find a subfamily of indexes \(\lbrace i_1, \ldots, i_l\rbrace \subset \lbrace 1, \ldots , N\rbrace\) such that
        \begin{align}
            x \in B_{R_{i_1}/(1+\lambda)}(x_{i_1}),
            \quad 
            y \in B_{R_{i_l}/(1+\lambda)}(x_{i_l}),
            \quad \text{and} \quad
            B_{R_{i_{j}}/(1+\lambda)}(x_{i_{j}}) \cap B_{R_{i_{j+1}}/(1+\lambda)}(x_{i_{j+1}}) \neq \emptyset  
        \end{align}
        for all \(1 \leq j \leq l-1\). By iterating \eqref{proof of harnack ineq: harnack on balls} at most \(l\) times we obtain
        \begin{align}
            u_k(x)\leq \sum_{j = 1}^l C_H(x_{i_j}, R_{i_j}) + u_k(y) \leq \sum_{i = 1}^N C_H(x_i, R_i) + u_k(y), \quad \text{for all }k \in \N,
        \end{align}
        thus \eqref{formula: uniform harnack} is valid with \(C_H(K) = \sum_{i = 1}^N C_H(x_i, R_i)\).  
    \end{proof}
     \end{appendices}

\subsection*{Timeline of the paper and disclosure of AI use}

The authors envisioned an initial version of this work in December 2024, beginning the actual drafting process in 2025. It was originally a more modest project, intended as part of G.G.’s PhD thesis. As it is often the case in mathematics, the project evolved significantly over these two years, also due to two major breakthroughs that occurred during a working session in Pisa in December 2025 and at the national conference on the calculus of variations in Riccione in February 2026.  By April 2026, the work had reached its current form. During the final stages of manuscript preparation, tools of Artificial Intelligence (mostly the models Claude Opus 5.5 of Anthropic and ChatGPT Astra 6 of OpenAI) were used to assist with editing, checking some arguments, addressing minor technical details, and reviewing the existing literature. In one occasion, the interaction with the AI allowed us to improve significantly a result: the isoperimetric Penrose inequality. Originally, we proved this result under the assumption that the continuous metric \(g\) is approximated by a sequence of smooth metrics \(g_k\) with \(\sca^-(g_k) \to 0\) in \(L^{3/2}_{\loc}(M)\), but we believed that it should still be valid when \(g\) has nonnegative scalar curvature in the sense \Cref{definition: scalar curvature lower bounds}. After failing to prove this extension \enquote{by hands}, we asked the model ChatGPT - Astra 6 and it came up with the estimate \eqref{proof: formula misteriosa}, which is what was missing from our previous attempts.
Additionally, the counterexample in 
\Cref{remark: necessity of scalar curvature condition} is by 
     Claude - Opus 5.5.
\printbibliography

\end{document}